\documentclass[12pt]{amsart}
\usepackage[dvipsnames]{xcolor}
\usepackage{epsfig,amsmath}
\usepackage[normalem]{ulem}
\usepackage{esint,amssymb,mathrsfs,bm}
\usepackage{enumitem}
\usepackage{mathtools,comment}
\usepackage{scalerel,accents}
\usepackage{tikz}
\usepackage{hyperref}

\allowdisplaybreaks[2]

\hypersetup{
  colorlinks=true,
  citecolor=blue,
  urlcolor=blue,
  pdftitle={Scalar curvature on closed integral current spaces}
}

\numberwithin{equation}{section}
\theoremstyle{definition}
\newtheorem{Thm}[equation]{Theorem}
\newtheorem{Cor}[equation]{Corollary}
\newtheorem{Que}[equation]{Question}
\newtheorem{Lem}[equation]{Lemma}

\newtheorem{Def}[equation]{Definition}
\newtheorem{Exa}[equation]{Example}
\newtheorem{Rem}[equation]{Remark}
\newtheorem{Pro}[equation]{Proposition}

\newcommand{\vol}{{\text{vol}}}
\newcommand{\V}{{\text{V}}}

\newcommand{\HH}{{\mathcal{H}}}

\newcommand{\Scal}{{\text{Scal}}}

\newcommand{\Lip}{{\text{Lip}}}
\DeclareMathOperator{\diam}{diam}

\newcommand{\cK}{{\mathcal{K}}}

\newcommand{\N}{\ensuremath{\mathbb{N}}}

\newcommand{\R}{\ensuremath{\mathbb{R}}}

\newcommand{\Z}{\ensuremath{\mathbb{Z}}}

\newcommand{\ba}{\begin{align*}}
\newcommand{\ea}{\end{align*}}

\newcommand{\Id}{\text{Id}}

\newcommand{\dd}{\mathsf{d}}

\newcommand{\cU}{{\mathcal{U}}}

\newcommand{\cG}{{\mathcal{G}}}

\newcommand{\cL}{{\mathcal{L}}}
\newcommand{\cW}{{\mathcal{W}}}

\newcommand{\cD}{{\mathcal{D}}}
\newcommand{\cR}{{\mathcal{R}}}

\newcommand{\veps}{\varepsilon}
\newcommand{\Vol}{\text{Vol}}
\newcommand{\VF}{\text{VF}}

\newcommand{\tr}{\text{tr}}

\DeclareMathOperator{\RCD}{RCD}
\DeclareMathOperator{\Ric}{Ric}
\DeclareMathOperator{\cost}{cost}
\DeclareMathOperator{\CD}{CD}

\DeclareMathOperator{\curv}{curv}

\DeclareMathOperator{\spt}{spt}
\DeclareMathOperator{\lip}{lip}

\newcommand{\mrestr}{\mathbin{\vrule height 1.6ex depth 0pt width
  0.13ex\vrule height 0.13ex depth 0pt width 1.3ex}}

\newcommand{\ind}{\mathbf{1}}

\title[Scalar curvature on closed integral current spaces]
{Scalar curvature on closed integral current spaces}
\author{Qin Deng}
\address{\parbox{\linewidth}{Bocconi University, Department of Decision Sciences.\\
	Via Roentgen 1,
	20136 Milano -- Italy\\[-4pt]\phantom{a}}}
\email{qin.deng@unibocconi.it}
\date{}

\begin{document}
\begin{abstract}
We introduce a notion of scalar curvature bounded from below for compact metric spaces $(X,\mathsf{d})$ equipped with an integral $n$-cycle $T$ satisfying $\text{spt}(T) = X$. Our definition is inspired by Gromov's notion of extremality and is based on a quantitative form of Llarull's theorem for minimizing $\mu$-bubbles which considers maps to the sphere that are not globally defined. A key ingredient is a dimension descent argument using capillary $\mu$-bubbles that controls the error arising from cutting off regions. We show that our definition is equivalent to the classical scalar curvature lower bound on smooth closed oriented Riemannian manifolds equipped with their fundamental currents, and is stable under volume-preserving intrinsic flat convergence. In particular, lower scalar curvature bounds are preserved under volume-preserving intrinsic flat convergence of smooth closed oriented Riemannian manifolds to a smooth limit. 
\end{abstract}

\maketitle

\tableofcontents

\section{Introduction}

Lower bounds on the sectional curvature and on the Ricci curvature have been generalized to nonsmooth spaces by the theory of Alexandrov spaces \cite{BGP92} and by the theory of $\CD$ and $\RCD$ spaces \cite{S06a, S06b, LV09, G15, AGS14, EKS15, AGMR15, AMS19}, respectively. In both cases, the generalized notion is equivalent to the classical one on smooth Riemannian manifolds, and is stable under a natural notion of convergence. This is the Gromov--Hausdorff convergence in the first case and the measured Gromov--Hausdorff convergence in the second case. It is natural to ask whether there is a good notion of scalar curvature bounded from below for singular spaces with the same two properties, see for instance \cite{G14, G23, Sor23}. 

For scalar curvature, it is less clear which notion of convergence one should consider. A uniform lower bound on the scalar curvature does not give precompactness with respect to the Gromov--Hausdorff distance \cite[Example A.7]{SW11}. This is one of the motivations for the intrinsic flat convergence of Sormani and Wenger introduced in the same paper, which is defined for metric spaces equipped with an integral current in the sense of Ambrosio and Kirchheim \cite{AK00}. By Wenger's compactness theorem \cite{W11}, every sequence of closed and oriented Riemannian manifolds of a fixed dimension with uniformly bounded volume and diameter has a subsequence which converges in this sense. Another approach was developed by Lee, Naber, and Neumayer \cite{LNN23}, who introduced the notion of $d_p$-convergence for rectifiable Riemannian spaces to study limits of manifolds with lower bounds on scalar curvature and entropy. We will focus on intrinsic flat convergence in this paper. 

Lower bounds on the scalar curvature are in general not preserved under intrinsic flat convergence, even if the limit is a smooth manifold. Krandel and Sweeney \cite{KS24} constructed sequences of closed Riemannian manifolds with scalar curvature bounded from below by a positive constant which converge in the intrinsic flat sense to a sphere with a metric of negative Ricci curvature. In these examples, the volumes do not converge to the volume of the limit. A similar phenomenon occurs for uniform convergence of the distance functions \cite{LT22}. For this reason, one considers volume-preserving intrinsic flat convergence, where one requires in addition that the volume converge to the volume of the limit, see Subsection~\ref{Subsec: intrinsic flat conv}. That the convergence of the volumes may be needed was already suggested by Gromov \cite[Section 6.8]{G23}. 

In this paper, a \emph{closed integral current space of dimension $n$} is a triple $(X, \dd, T)$ where $(X, \dd)$ is a compact metric space and $T$ is an integral $n$-cycle satisfying $\spt T = X$. We introduce a notion of scalar curvature bounded from below for closed integral current spaces of dimension $n \ge 3$ by comparing minimizing $\mu$-bubbles of Gromov \cite{G96, G23} with the round sphere; see Subsection~\ref{Subsec: idea} for a detailed explanation. If $(X,\dd,T)$ has scalar curvature bounded from below by $\kappa \in \R$ in the sense of Definition~\ref{Def: scal}, then we write
\[
\Scal(X,\dd,T) \ge \kappa.
\]

Our first main result is that this notion is equivalent to the classical one for smooth Riemannian manifolds. For a closed and oriented Riemannian manifold $(M,g)$, we denote by $\dd_g$ the induced distance, $[\![M]\!]$ the fundamental current, and $R_g$ the scalar curvature. 

\begin{Thm}[Smooth compatibility]\label{Thm: intro smooth}
Let $(M^n, g)$ be a closed, connected, and oriented Riemannian manifold of dimension $n \ge 3$ and let $\kappa \in \R$. Then $\Scal(M, \dd_g, [\![M]\!]) \ge \kappa$ if and only if $R_g \ge \kappa$.
\end{Thm}

Our second main result is the stability of this definition.

\begin{Thm}[Stability]\label{Thm: intro stability}
Let $(X_i, \dd_i, T_i)_{i \in \N}$ and $(X,  \dd, T)$ be closed integral current spaces of dimension $n \ge 3$, and suppose that $(X_i, \dd_i, T_i)$ converges to $(X, \dd, T)$ in the volume-preserving intrinsic flat sense. Let $\kappa_i \to \kappa \in \R$. If $\Scal(X_i, \dd_i, T_i) \ge \kappa_i$ for every $i$, then $\Scal(X, \dd, T) \ge \kappa$. 
\end{Thm}

\begin{Rem}\label{Rem: intro compact limit}
We emphasize that the limit space in Theorem~\ref{Thm: intro stability} is assumed to be a closed integral current space. In general, the limit of closed integral current spaces in the volume-preserving intrinsic flat sense is a complete metric space $(X,\dd)$ equipped with an integral $n$-cycle $T$ satisfying $\spt T = X$. However, $X$ need not be compact, even if the diameters of $X_i$ are uniformly bounded, see \cite[Example A.11]{SW11}. In particular, $(X, \dd, T)$ need not be a closed integral current space.

We expect that our definition and results extend in a straightforward manner to triples $(X, \dd, T )$ where $X$ is complete but not necessarily compact, and $T$ has finite mass. Roughly speaking, all but an arbitrarily small part of its mass lies in a compact set, and the rest can be cut off in the same way as the thin parts which disappear in the limit, see Subsection~\ref{Subsec: idea}. Such an extension would allow us to state Theorem~\ref{Thm: intro stability} without an assumption on the limit space $(X, \dd, T)$. 

More speculatively, one may consider locally integral cycles $T$ in the sense of Lang and Wenger \cite{LW11}, which only have finite mass on bounded sets. This includes all complete and oriented Riemannian manifolds. In this case, minimizing $\mu$-bubbles need not exist in general, and one would have to localize the definition and consider pointed intrinsic flat convergence, see \cite{JPP25}. We do not pursue these extensions in this paper. 
\end{Rem}

In particular, lower scalar curvature bounds are preserved under volume-preserving intrinsic flat convergence of smooth Riemannian manifolds to a smooth limit. 

\begin{Cor}\label{Cor: intro smooth stability}
Let $(M_i^n,g_i)_{i\in\N}$ and $(M^n,g)$ be closed, connected, and oriented Riemannian manifolds of dimension $n \ge 3$. Suppose that $(M_i,\dd_{g_i},[\![M_i]\!])$ converges to $(M,\dd_g,[\![M]\!])$ in the volume-preserving intrinsic flat sense and that $R_{g_i} \ge \kappa_i$, where $\kappa_i \to \kappa$. Then $R_g \ge \kappa$.
\end{Cor}

If the metrics $g_i$ converge to $g$ in $C^0$ on a fixed manifold, then this is a theorem of Gromov \cite{G14}; see also \cite{B16} for a proof using Ricci flow and \cite{BG19} for a notion of lower scalar curvature bounds for $C^0$ metrics. 

In dimension three, Mazurowski and Yao \cite{MY26} showed that lower scalar curvature bounds pass to smooth limits if the volumes converge and if there are surjective maps $M_i \to M$ whose Lipschitz constants converge to one. As a corollary of our results, we extend their theorem to arbitrary dimension for oriented manifolds. 

\begin{Cor}\label{Cor: MY}
Let $(M_i^n , g_i)$ and $(M^n, g)$ be closed, connected, and oriented Riemannian manifolds of dimension $n \ge 3$. Suppose that there are surjective maps $F_i: M_i \to M$ with Lipschitz constants $\lambda_i \to 1$ and that $\Vol_{g_i}(M_i) \to \Vol_g(M)$. If $R_{g_i} \ge \kappa_i$ and $\kappa_i \to \kappa$, then $R_g \ge \kappa$.
\end{Cor}

In general, uniform bounds on the mass and the diameter do not give precompactness with respect to volume-preserving intrinsic flat convergence, even under a uniform lower bound on the scalar curvature. There are examples of volume loss in the limit under these assumptions, see \cite{KS24} and \cite[Section 4.4]{SW11}. If volume is preserved, then we obtain the following from Wenger's compactness theorem and Theorem~\ref{Thm: intro stability}.

\begin{Cor}\label{Cor: intro compactness}
Let $(X_i,\dd_i,T_i)_{i\in\N}$ be closed integral current spaces of dimension $n \ge 3$ with uniformly bounded mass $\mathbf M(T_i)$ and diameter. Suppose that $\Scal(X_i,\dd_i,T_i) \ge \kappa_i$ for every $i$, where $\kappa_i \to \kappa \in \R$. Then, after passing to a subsequence, $(X_i,\dd_i,T_i)$ converges in the intrinsic flat sense to a complete metric space $(X,\dd)$ equipped with an integral $n$-cycle $T$ satisfying $\spt T = X$. If the convergence is volume-preserving and $X$ is compact, then $\Scal(X,\dd,T) \ge \kappa$.
\end{Cor}

As discussed in Remark~\ref{Rem: intro compact limit}, we expect that the compactness assumption for $X$ can be dropped if the definition is extended to complete metric spaces equipped with an integral cycle $T$ of finite mass. On the other hand, the previously mentioned examples show that the assumption that the convergence is volume-preserving cannot be dropped for any notion which is equivalent to the classical one on smooth manifolds. In any potential generalization of the definition to a setting where $T$ is allowed to have infinite mass, this assumption should be replaced by pointed volume-preserving intrinsic flat convergence, where the volumes converge on balls of arbitrarily large radius around the base point, see \cite{JPP25}. 

\subsection{Idea of the definition}\label{Subsec: idea}

Our definition shares a similar philosophy with the one suggested by Gromov in \cite{G14}, namely Gromov's notion of extremality (see Section 1.6 of that paper), which exploits certain rigidity theorems for scalar curvature. Roughly, a model is extremal if no space which is \emph{more curved} than the model admits a $1$-Lipschitz map of nonzero degree to it.

In \cite{G14}, the model is the Euclidean cube, and the relevant rigidity is that of the flat torus. Namely, every Riemannian metric with nonnegative scalar curvature on the torus $\mathbb T^n$ is flat, see \cite{SY79, GL80}. It follows that a manifold with nonnegative scalar curvature does not contain a cube with strictly mean convex faces and acute dihedral angles. Otherwise, by gluing $2^n$ reflected copies of this cube and smoothing, one would obtain a metric with positive scalar curvature on $\mathbb T^n$, see \cite[Section 2.1]{G14}. Conversely, every neighborhood of a point with negative scalar curvature contains such a cube, see \cite[Section 4.9]{G14}. This leads to a characterization of nonnegative scalar curvature for smooth metrics, which requires that no small cube in the space is more curved than the Euclidean cube in this sense. 

In  our case, the model is the round sphere $S^{n-1}$, and the relevant rigidity is due to Llarull \cite{L98}. In its original form, this rigidity says that if $Y^{n-1}$ is a closed and connected spin manifold with scalar curvature at least $(n-1)(n-2)$, then every smooth $1$-Lipschitz map $Y \to S^{n-1}$ of nonzero degree is an isometry. The spin assumption was recently removed by Wang, Wang, Xie, and Zhu \cite{WWXZ}. Moreover, the theorem still holds if the scalar curvature is bounded from below by $(n-1)(n-2)$ in the spectral sense (see Definition~\ref{Def: spectral}) by a result of Liu \cite{L26}. Both generalizations are important for us, since we apply a version of this theorem to Gromov's $\mu$-bubbles \cite[Section 5.1]{G23}, which naturally have a scalar curvature lower bound in the spectral sense and need not be spin in general. Finally, the assumption that the map is $1$-Lipschitz can be weakened as well, see for instance \cite[Theorem C]{L98}, \cite{Lis10}, and \cite[Section 3.4.1]{G23}. In this paper, we will use a version with a bound on the trace norm of the differential, i.e., on the sum of its singular values, instead of the Lipschitz constant, see \cite[Lemma 4.1]{L26} and \eqref{Eq: intro comparison}.

More precisely, let $(M^n, g)$ be a closed Riemannian manifold of dimension $n \ge 3$. For $h \in C^\infty(M)$, consider the functional
\[
\mathcal A_h(E) = P_g(E) - \int_E h\, d \V_g
\]
on the sets of finite perimeter in $M$, where $P_g$ denotes the perimeter. In Theorem~\ref{Thm: smooth char}, we show that $R_g \ge \kappa$ if and only if for every $h \in C^\infty(M)$, every orientable component $\Gamma$ of a smooth minimizing boundary $\Sigma$ for $\mathcal A_h$ and every smooth map $G: \Gamma \to S^{n-1}$ of nonzero degree, there is a point in $\Gamma$ at which
\begin{equation}\label{Eq: intro comparison}
\kappa+\frac{n}{n-1}h^2-2|\nabla^Mh| \le \frac{n-2}{n-1}\|dG\|_{\tr}^2,
\end{equation}
where $\|\cdot\|_{\tr}$ denotes the trace norm. 

This result can be understood as a version of Llarull's theorem for boundaries of $\mathcal A_h$ minimizers, which we also call $\mu$-bubbles. Indeed, if $R_g \ge \kappa$, then by the second variation formula \eqref{Eq: Ah second var} for $\mathcal A_h$ minimizers and the Gauss equation, the left hand side of \eqref{Eq: intro comparison} is a lower bound for the scalar curvature of $\Gamma$ in the spectral sense. If $G$ is $1$-Lipschitz, then the right hand side of \eqref{Eq: intro comparison} is at most $(n-1)(n-2)$, which is the scalar curvature of $S^{n-1}$. It follows that there must be a point $z \in \Gamma$ where \eqref{Eq: intro comparison} holds by Llarull's theorem. In our proof of Theorem~\ref{Thm: smooth char}, one direction follows from the Gauss--Bonnet theorem if $n = 3$ and from a recent result of Liu \cite{L26} for $n \ge 4$, which builds on \cite{WWXZ}. For the other direction, we can choose $h$ such that a small geodesic ball is the unique minimizer and exploit the Taylor expansion of the exponential map.

Since every quantity in \eqref{Eq: intro comparison} has a natural counterpart on closed integral current spaces (see Section~\ref{Sec: prelim}), it is tempting to take the above characterization as  a definition. However, the resulting notion is not stable under volume-preserving intrinsic flat convergence. In Example~\ref{Exa: def 1 no stab}, we construct metrics $g_i$ on $\mathbb T^3$ with $R_{g_i} \ge -1/i$ which converge to a space that does not satisfy this condition for any $\kappa \in \R$. There are basically two issues when it comes to stability.

The first issue is that the perimeter may drop in the limit, so that a limit of minimizers need not be a minimizer. This is what happens in the previous example, where the limit is obtained from the flat torus by shrinking only the length in the hypersurface $\Sigma = \mathbb T^2 \times \{0\}$ by a constant factor. In this limit space, sets whose boundary contains a part of $\Sigma$ are then ``rewarded'' with a smaller perimeter, and hence a smaller value of $\mathcal A_h$. This creates artificial minimizers in the limit space, which are not minimizers of $\mathcal A_h$ in the flat torus. On the other hand, the approximating metrics $g_i$ differ from the flat torus only in thin tubes, and limits of minimizers for $g_i$ are still minimizers in the flat torus. Thus, the artificial minimizers are not limits of minimizers either, and so the comparison \eqref{Eq: intro comparison} is allowed to fail for them. 

To address the first issue, we notice that minimizers satisfy two inequalities, see Lemma~\ref{Lem: smooth phase pairs}, which characterize minimality in the smooth case. More precisely, let $h$ be a function on the limit space, and let $E_i$ be minimizers of $\mathcal A_{h_i}$ along the sequence, where the functions $h_i$ converge to $h$. Suppose that the sets $E_i$ converge weakly as currents to an integral region $E$ in the limit space; we note that if the limiting current $T$ has higher multiplicity, as in \cite[Example A.20]{SW11}, then $E$ is in general not a set but a subcurrent of $T$, see Definition~\ref{Def: integral region}. Passing to a subsequence, the mass measures of the boundaries $\partial E_i$ converge to a measure $\pi$ on the limit space, which may be larger than the mass measure of $\partial E$. For instance, if $\partial E$ contains a part of $\Sigma$ in the previous example, then on this part, $\pi$ is the area in the flat torus, and not the smaller area in the limit space. In this sense, $\pi$ also keeps track of the area which is lost in the limit. It is then not difficult to check that the two inequalities \eqref{Eq: two phases} still hold for $E$ if we replace the area of $\partial E$ by $\pi$. 

The last observation motivates the definition of \emph{generalized minimizers}, which are pairs $(E, \pi)$ consisting of an integral region $E$ and a measure $\pi$ which is at least the mass measure of $\partial E$, such that the two inequalities \eqref{Eq: two phases} hold with the area of $\partial E$ replaced by $\pi$, see Definition~\ref{Def: gen min}. In particular, limits of minimizers are generalized minimizers. In our definition, we only require that for every $h$, there exists a single generalized minimizer for which a suitable version of the comparison \eqref{Eq: intro comparison} holds. This allows us to ignore the artificial minimizers from the previous example. 

The second issue is that, without a uniform isoperimetric inequality, parts of the boundaries of the minimizers which have small area, for example thin tubes, may disappear in the limit.  A map to the sphere which is defined on the support of $\pi$ in the limit space then only induces maps along the sequence which are defined away from these parts. Thus, in order to obtain information from the curvature condition on the sequence, we have to allow maps $G$ which are only defined on a part of the boundary and which have nonzero degree in a suitable sense. For such a map $G$, \eqref{Eq: intro comparison} may fail even if $R_g \ge \kappa$. The idea is then to assign a \emph{cost} to cutting off the part on which $G$ is not defined, see Definition~\ref{Def: cost}. Roughly speaking, the cost is small if the cutoff function decreases gradually from $1$ to $0$ within a region of small area, for example along a long thin tube. In particular, cutting off the parts which disappear in the limit costs almost nothing. This idea is inspired by the work of Dong and Song \cite{DS25} on the stability of the positive mass theorem, where they cut off sets with small boundary area prior to taking a Gromov--Hausdorff limit.

We then allow a defect in \eqref{Eq: intro comparison}, which depends on the cost. Namely, if $\|dG\|_{\tr} \le \Lambda$ and the cost of cutting off the part on which $G$ is not defined is $t$, then we replace the right hand side by
\[
\bigg(\frac{n-2}{n-1} + \omega_n(t)\bigg)\Lambda^2.
\]
Here, the \emph{minimal profile} $\omega_n$ is the smallest nondecreasing and right-continuous function for which the comparison \eqref{Eq: intro comparison} holds with this replacement, for every $\kappa \in \R$ and on all closed, connected and oriented Riemannian manifolds with $R_g \ge \kappa$, see Definition~\ref{Def: profile}. In order to detect the scalar curvature, we need that there is no defect if nothing is cut off, i.e., $\omega_n(0) = 0$. Since $\omega_n$ is right-continuous, this amounts to showing that $\omega_n(t)$ is small when $t$ is small. For this we use the dimension descent argument of \cite{WWXZ} while keeping track of additional data coming from the smallness of the cost, see the discussion in the next subsection. Since $\omega_n$ is right-continuous, the fact that $\omega_n(0) = 0$ implies that the defect is small whenever the cost is small. This is a quantitative form of Llarull's theorem for minimizing $\mu$-bubbles, and is how we deal with the second issue. Indeed, suppose that $G$ is defined on the whole support of $\pi$ in the limit space. Along the sequence, we then only have to cut off parts like thin tubes, and the cost of this tends to zero. Therefore, if the comparison holds along the sequence with a defect which tends to zero, then it holds in the limit without any defect. 

We can now state our definition, see Subsection~\ref{Subsec: definition} for the details. Let $(X, \dd, T)$ be a closed integral current space of dimension $n \ge 3$ and let $\kappa \in \R$. A \emph{test} for a generalized minimizer $(E,\pi)$ is a triple $(\eta,G,\Lambda)$ consisting of a Lipschitz cutoff function $\eta: X \to [0,1]$, a Lipschitz map $G: D_\eta \to S^{n-1}$ which has nonzero degree in a suitable sense, where $D_\eta := \spt \pi \cap \{\eta>0\}$, and an upper bound $\Lambda>0$ for the trace norm of $G$. We say that $\Scal(X, \dd, T) \ge \kappa$ if for every Lipschitz function $h$ on $X$, there is a generalized minimizer $(E,\pi)$ for $h$ such that
\begin{equation}\label{Eq: intro def}
\inf_{D_\eta}\bigg( \kappa + \frac{n}{n-1} h^2 - 2\lip_a h \bigg) \le \bigg( \frac{n-2}{n-1} + \omega_n(t) \bigg)\Lambda^2
\end{equation}
for every test $(\eta,G,\Lambda)$ for $(E,\pi)$, where $t$ is the cost of the test. Here, the asymptotic Lipschitz constant $\lip_ah$ takes the place of $|\nabla^Mh|$, and the trace norm and the degree of $G$ are defined in terms of asymptotic Lipschitz constants and of the current $\partial E$, respectively; see Subsections~\ref{Subsec: asymp lip} and~\ref{Subsec: definition} for precise definitions. Smooth compatibility follows more or less immediately from the definition by design. 

To prove stability, suppose that $(X_i, \dd_i, T_i)$ converges to $(X, \dd, T)$ in the volume-preserving intrinsic flat sense and that $\Scal(X_i,\dd_i,T_i) \ge \kappa$. Let $h$ be a Lipschitz function on $X$. We realize the convergence in a common compact metric space, extend $h$ to this space, and pull it back to Lipschitz functions $h_i$ on $X_i$. By assumption, there are generalized minimizers $(E_i, \pi_i)$ for $h_i$ which satisfy \eqref{Eq: intro def} with $h_i$ in place of $h$. As discussed above for minimizers, they converge to a generalized minimizer $(E,\pi)$ for $h$ after passing to a subsequence. It is important for this step that the convergence is volume-preserving since otherwise the assertion is false, consider for instance the example of \cite{KS24}.

Suppose now that \eqref{Eq: intro def} fails for some test $(\eta, G, \Lambda)$ for $(E,\pi)$. We can transfer this test to $(E_i, \pi_i)$, where we additionally cut off, at almost no cost, the parts of the support of $\pi_i$ which disappear in the limit. The main point is that asymptotic Lipschitz constants are upper semicontinuous, and that they appear with the right signs. Namely, they appear with a negative sign on the left hand side of \eqref{Eq: intro def}, and with a positive sign in the trace norm of $G$ and in the cost on the right hand side. Since $\omega_n$ is nondecreasing and right-continuous, it follows that, up to small errors, the left hand side can only increase and the right hand side can only decrease when we pass from $(E,\pi)$ to $(E_i,\pi_i)$. Therefore, \eqref{Eq: intro def} also fails for $(E_i,\pi_i)$ if $i$ is sufficiently large, which is a contradiction.

\subsection{Heuristics of dimension descent}

We give some general heuristics behind the dimension descent procedure in the context of scalar curvature geometry, which we use to prove smooth compatibility of our definition, see Section~\ref{Sec: profile}. Our procedure is similar to the one in \cite{WWXZ}, which builds on the dimension descent framework developed in \cite{BW26}. Since the steps are rather technical, we will not attempt to be completely precise or rigorous in our discussions here.

Consider for simplicity a smooth minimizing $\mu$-bubble $\Sigma$ in a closed Riemannian manifold $M$. As we discussed in the previous subsection, by combining the three ingredients
\begin{enumerate}
    \item[$(1)$] a lower scalar curvature bound of $\kappa$ on $M$;
    \item[$(2)$] the second variation formula on $\Sigma$;
    \item[$(3)$] the Gauss equation,
\end{enumerate}
we obtain that the scalar curvature of $\Sigma$ is bounded from below in the spectral sense by the left hand side of \eqref{Eq: intro comparison}, which we denote by $Q$ (see Lemma~\ref{Lem: Ah spectral}). This can also be understood as a lower bound on the scalar curvature in a weighted sense (see Corollary~\ref{Cor: spectral}), i.e., there is a positive function $u \in C^\infty(\Sigma)$ such that
\[
    R_\Sigma - \frac{2\Delta_\Sigma u}{u} \ge Q \quad \text{on } \Sigma.
\]
However, if we want to apply the same argument again now to $\Sigma$, which is the case in dimension descent, we run into an issue, namely that we no longer have $(1)$ in the classical form. Nevertheless, it turns out that we can construct a weighted functional similar to $\mathcal A_h$ using the weight $u$, and consider weighted $\mu$-bubbles, i.e., boundaries of minimizers to the weighted functional. The same argument as before, with $Q$ in place of $\kappa$, then gives a weighted lower bound on the scalar curvature of the new $\mu$-bubble, where the new weight is the product of $u$ and a positive function coming from the second variation formula. In a dimension descent argument by contradiction, one would then repeat this process while keeping track of other geometric data on the weighted $\mu$-bubbles, until one arrives at a low-dimensional object, where a contradiction can be proved directly by using low-dimensional tools such as the Gauss-Bonnet theorem. 

In \cite{WWXZ}, this idea is used to prove Llarull's theorem without the spin assumption by contradiction. More precisely, let $\Sigma^{n-1}$ be a closed, connected, and oriented manifold with $R_\Sigma \ge (n-1)(n-2)$. Let $G: \Sigma \to S^{n-1}$ be a $1$-Lipschitz map of nonzero degree, and assume that $G$ is not an isometry. The additional data which we keep track of through the descent then come from the map $G$. 

As pointed out in \cite[Section 1]{WWXZ}, it is not clear how to iterate the dimension descent starting from $\Sigma$ itself. Therefore, we first pass from $ \Sigma$ to the truncated Euclidean cone over $\Sigma$. This cone has nonnegative scalar curvature away from the tip, and its boundary $\Sigma$ has mean curvature $n-1 \ge \|dG\|_{\tr}$. Since $G$ is not an isometry, the last inequality is strict at some point. By a conformal change of the metric on the cone, which sends the vertex to infinity, we are able to obtain a complete metric on $N :=  \Sigma \times (-\infty ,0]$ such that
\begin{equation}\label{Eq: inductive cond}
   R_N \ge \delta \quad \text{and} \quad H_{\partial N} \ge \|dG\|_{\tr}  + \delta 
\end{equation}
for some $\delta > 0$, where $G$ is now thought of as a map on $\partial N = \Sigma \times \{0\}$, which is conformal to $\Sigma$, but need not be isometric to it.

For $\Sigma = S^{n-1}$, the Euclidean cone over $\Sigma$ is simply the Euclidean unit ball, which now replaces the sphere as the model. Indeed, by \cite[Theorem 2.1]{WWXZ}, a complete manifold $N$ with compact boundary and a map $G: \partial N \to S^{n-1}$ of nonzero degree cannot satisfy these two inequalities for any $\delta > 0$, while the unit ball with the identity map satisfies both with equality for $\delta = 0$. 

We then start the dimension descent from $N$. Since $N$ has boundary, we consider capillary $\mu$-bubbles $Y \subset  N$, i.e., minimizing $\mu$-bubbles for which one also prescribes the angle between $Y$ and $\partial N$ in addition to the mean curvature $h$. At a point $x \in \partial N$, this angle $\theta$ is chosen to be the distance between $G(x)$ and a fixed point $e \in S^{n-1}$. The prescribed mean curvature $h$ is chosen to be zero up to some technical terms, for example to keep $Y$ in a compact part of $N$. The map for the next step of the descent is the projection $\hat G: \partial Y \to S^{n-2}$ of $G$ along the meridians to the equator orthogonal to $e$, which we identify with $S^{n-2}$. It is possible to show  that $G \ne \pm e$ on $\partial Y$, so that $\hat G$ is well defined, and that $\hat G$ has nonzero degree. 

The map $\hat G$ is in general no longer $1$-Lipschitz, because the projection stretches by a factor of up to $1/\sin \theta$. Nevertheless, since $Y$ meets $\partial N$ at the angle $\theta$, it is possible to show that a comparison between mean curvature and the trace norm can be passed on from $(G, \partial N)$ to $(\hat G, \partial Y)$, in weighted form. Moreover, as discussed previously, the second variation formula and the Gauss equation give that the weighted scalar curvature of $Y$ is again positive. Altogether, this means that a weighted version of \eqref{Eq: inductive cond} holds for $(\hat G, Y)$. 

We can now repeat the argument with $(\hat G, Y)$ in place of $(G, N)$, where one uses weighted capillary $\mu$-bubbles. In the case where the dimension is greater than four, capillary $\mu$-bubbles may have singular sets, and so there are additional technical procedures that involve removing singular sets and using a conformal change of metrics to send the points nearby to infinity, while preserving weighted versions of \eqref{Eq: inductive cond}. We note that at each step the weighted capillary $\mu$-bubble itself is compact, but subsequent removal of singular points may cause it to lose compactness. 

This is repeated until we arrive at a compact surface $Y$ with a map $\hat G: \partial Y \to S^1$ of nonzero degree, where we may assume that $Y$ is connected. If we integrate the two weighted inequalities over $Y$ and $\partial Y$, then we see that the terms with the weight cancel by the divergence theorem, up to a term with a good sign, and we obtain
\[
\frac{1}{2} \int_Y R_Y \, dA + \int_{\partial Y} k \, ds > \int_{\partial Y} \|d\hat G\|_{\tr} \, ds \ge 2\pi,
\]
where $k$ is the geodesic curvature of $\partial Y$, and the last inequality holds since $\hat G$ has nonzero degree. However, by the Gauss--Bonnet theorem, the left hand side is equal to $2\pi\chi(Y)$, which is at most $2\pi$, since $Y$ is connected and has nonempty boundary. This is a contradiction.

In the model case, where $N$ is the unit ball, $G$ is the identity, and $h  = 0$, this gives intersections of the ball with the hyperplanes orthogonal to $e$, which are again lower dimensional balls, and $\hat G$ is again the identity, up to scaling. As mentioned before, one could try to do the descent directly in $\Sigma$. In the model case $\Sigma = S^{n-1}$, one can choose $h$ such that the equator with respect to the pole $e$ is a minimizing $\mu$-bubble, for example the mean curvature of the distance spheres around $e$. For a general $\Sigma$, one would then prescribe $h \circ G$. However, for any choice of $h$, the distance $\theta = \dd_{S^{n-1}}(e,G)$ is in general not constant on the resulting $\mu$-bubble. If one defines the map $\hat G$ on this $\mu$-bubble as the projection of $G$ to the equator as before, one obtains a factor of up to $1/\sin \theta$ on the Lipschitz constant. The mean curvature which one prescribes in the next step of the descent then has to contain this factor. Therefore, the derivative of $\theta$ appears in the second variation formula, and it is not clear how to control it. This is one of the reasons why one passes from $\Sigma$ to $N$ first. 

In the arguments of this paper, $\Sigma$ is (the regular part of) a minimizing $\mu$-bubble in $M$. As discussed at the end of the previous subsection, we want to derive a contradiction if \eqref{Eq: intro comparison} fails by a fixed amount on the region where $G$ is defined, and the cost of cutting off the region where $G$ is not defined is sufficiently small. We first modify and extend $G$ to all of $\Sigma$ (Subsection~\ref{Subsec: cutting map}). In the region where we modify $G$, we lose the pointwise bound on the trace norm of $dG$, but we retain an integral bound in terms of the cost. We then construct a manifold $N = \Sigma \times I$, where $I$ is a compact interval, similar to the construction described above (Subsection~\ref{Subsec: cone}), and carry out the dimension descent starting from $N$. Here, we also have to keep track of the (smallness of the) cost in the form of an integral upper bound on some function on $N$. Since an integral bound says nothing about a single hypersurface of $N$, we consider a family of weighted capillary $\mu$-bubbles moving through $N$ in each step, and use the coarea formula to choose one of them for which the integral upper bound still holds (Subsections~\ref{Subsec: moving bubbles} and~\ref{Subsec: slicing}). As above, singular sets of the weighted capillary $\mu$-bubble are sent to infinity (Subsection~\ref{Subsec: singular}). At the end of the descent, we arrive at a surface (Subsection~\ref{Subsec: surface}), on which the integral bound serves two purposes. First, it controls the error in the scalar curvature bound which comes from the modification of $G$. Second, the surface is  contained in the manifold $N = \Sigma \times I$ from which we started the descent, and we have no scalar curvature bound at a point $(x,t)$ if $G$  was originally not defined at $x$. The integral bound then allows us to cut off this part of the surface along closed curves whose total weighted geodesic curvature is small (Subsection~\ref{Subsec: cutting surface}). On the remaining surface, the Gauss--Bonnet theorem then gives a contradiction as above (Subsection~\ref{Subsec: dim >= 4}).

\subsection{Background and open questions}\label{Subsec: open q}
In \cite{G14}, Gromov suggested developing a theory of singular spaces with scalar curvature bounded below in the spirit of Alexandrov geometry. Several notions of scalar curvature bounded from below on nonsmooth spaces have been proposed in the literature, see for instance the survey of Sormani \cite{Sor23}. It is natural to ask how they are related to our definition.

On a smooth Riemannian manifold $(M^n, g)$, the scalar curvature $R_g$ appears in the expansion
\[
\frac{\Vol_g(B_r(x))}{\Vol(B_r^{\R^n})} = 1 -\frac{R_g(x)}{6(n+2)}r^2 + O(r^4), \quad r \to 0.
\]
One can therefore attempt to define lower scalar curvature bounds on a metric measure space by comparing the volumes of small balls with those in a model space. This definition was proposed by Gromov \cite[Section 26]{G18} and studied by Deng \cite{D21}. Analogous definitions have been proposed by Veronelli \cite{Ver18} and Flaim, Hupp, and Sturm \cite{FHS26}, where the volume is replaced by the maximal average distance between $n+1$ points in the ball and by a Gaussian integral, respectively. Recently, a different definition for metric measure spaces, in terms of the entropy of the heat kernel and inspired by the resolution of Gromov's codimension-two volume growth conjecture \cite{A26, Ge26, KZ26} (see also \cite{G86}), was proposed by Han \cite{H26}. 

The definition in terms of the volume of small balls is not equivalent to ours. Indeed, Basilio, Dodziuk, and Sormani \cite[Example 6.1]{BDS18} constructed closed $3$-manifolds with positive scalar curvature which converge in the volume-preserving intrinsic flat sense to the space $X$ obtained from a round sphere $S^3$ by collapsing a closed geodesic to a point $p$. By our smooth compatibility and stability theorems, $X$ has scalar curvature bounded from below in our sense. On the other hand, the volume of the ball of radius $r$ around $p$ is of the order $r^2$ as $r \to 0$. 

All of the definitions above recover the scalar curvature lower bound on smooth closed Riemannian manifolds. On the other hand, these definitions are infinitesimal in nature, since they only involve arbitrarily small balls or, in the case of \cite{FHS26, H26}, arbitrarily small times. In particular, stability results (see for instance \cite[Theorem 2.1]{D21} or \cite[Theorem 3.7]{H26}) necessarily assume that the comparison holds up to a uniform scale. For the volumes of balls, this does not follow from a uniform lower bound on the scalar curvature, as the previous example shows. Moreover, Gromov remarked in \cite[Section 1.1]{G23} that the comparison for small balls does not integrate to a comparison for balls of a definite radius, and that no geometric argument is known which makes use of it.

As discussed in Subsection~\ref{Subsec: idea}, Gromov suggested yet another approach in \cite{G14}, which is closer to the method of comparison triangles in Alexandrov geometry. Roughly speaking, a Riemannian manifold has nonnegative scalar curvature in this sense if it does not contain a small cube with strictly mean convex faces and acute dihedral angles. For smooth metrics, we refer to \cite{L20, B24, WXY21} for comparison theorems for polyhedra and to \cite{Lot22} for a related characterization of lower scalar curvature bounds in terms of distance-decreasing maps of nonzero degree. 

The definition of \cite{G14} extends naturally to $C^0$ metrics. A different notion for these metrics was introduced by Burkhardt-Guim \cite{BG19} using Ricci flow. It is equivalent to $g$ being the uniform limit of smooth metrics $g_i$ with $R_{g_i} \ge \kappa$, and implies the condition in \cite{G14}. Whether the converse holds seems to be open, see \cite[Question 2]{BG19}. If $g$ is in $W^{1,n}(M)$, then the notion in \cite{BG19} is equivalent to the lower bound in the sense of distributions \cite{LM07, LL15}, see \cite{JSZ23} and \cite[Theorem 1.9]{LLS26}. In dimension three, Fogagnolo, Gatti, and Pluda \cite{FGP26} recently introduced another notion for $C^0$ metrics on noncompact manifolds, which is based on inverse mean curvature flow.

Let $g$ be a $C^0$ metric on a closed, connected, and oriented manifold $M$ of dimension $n \ge 3$, and define $\dd_g$ and $[\![M]\!]$ as in the smooth case. If $g$ has scalar curvature bounded from below by $\kappa$ in the sense of \cite{BG19}, then $\Scal(M,\dd_g,[\![M]\!]) \ge \kappa$. Indeed, if $g_i \to g$ uniformly, then $(M,\dd_{g_i},[\![M]\!])$ converges to $(M,\dd_g,[\![M]\!])$ in the intrinsic flat sense by \cite[Theorem 5.6]{SW11} and the volumes converge as well, so that the claim follows from Theorem~\ref{Thm: intro smooth} and Theorem~\ref{Thm: intro stability}. We do not know whether the converse holds.

\begin{Que}\label{Que: C0}
Let $g$ be a $C^0$ metric on a closed, connected, and oriented manifold $M$ of dimension $n \ge 3$ and let $\kappa \in \R$. Are the following conditions equivalent?
\begin{enumerate}
    \item[$(i)$] $\Scal(M,\dd_g,[\![M]\!]) \ge \kappa$.
    \item[$(ii)$] $g$ has scalar curvature bounded from below by $\kappa$ in the sense of \cite{BG19}.
    \item[$(iii)$] $g$ has scalar curvature bounded from below by $\kappa$ in the sense of \cite{G14}.
\end{enumerate}
\end{Que}

By the discussion above, $(ii)$ implies both $(i)$ and $(iii)$.

We are also interested in the compatibility between our definition and singular spaces with sectional and Ricci curvature bounded from below. 

Noncollapsed singular spaces with a lower Ricci curvature bound give a natural class of closed integral current spaces. In the case of noncollapsed Ricci limit spaces \cite{CC97, CC00a, CC00b}, the notion of orientability was studied through the intrinsic flat limits of the fundamental currents of closed orientable manifolds by Matveev--Portegies \cite{MP17}, and through differential forms by Honda \cite{Hon17}. 

For noncollapsed $\RCD(K,N)$ spaces without boundary \cite{DPG18, KM21}, Brena--Bru\'e--Pigati \cite{BBP26} gave yet another definition in terms of the orientability of the manifold part. In the same paper, they showed the equivalence of their formulation with Honda's analytic notion of orientability, extended to the $\RCD$ setting via Gigli's nonsmooth differential calculus \cite{Gig18}, and a current-theoretic notion of orientability. Orientability and nonorientability are stable notions for noncollapsed Ricci limit spaces under Gromov--Hausdorff convergence \cite{Hon17, BBP26}. Orientability is also stable for noncollapsed $\RCD$  spaces, but it is an open question whether nonorientability is (see \cite{DP25} for a proof in the three-dimensional case).

More recently, Cavallucci--Marti--Mondino--Perales \cite[Theorem 1.2]{CMMP26} showed that an orientation on the manifold part of a compact noncollapsed $\RCD(K,N)$ space $(X, \dd, \HH^N)$ determines a multiplicity-one integral current $[\![X]\!] \in \mathbf I_N(X)$ satisfying 
\[
\|[\![X]\!]\|=\HH^N, \quad \|\partial [\![X]\!]\|=\HH^{N-1}\mrestr\partial X.
\]
In particular, if $X$ is without boundary, then $(X, \dd, [\![X]\!])$ is a closed integral current space. 

\begin{Que}\label{Que: Ric}
Let $(X, \dd, \HH^N)$ be a compact and oriented $\RCD(K,N)$ space without boundary with $N \ge 3$. Is it true that 
\[
\Scal(X, \dd, [\![X]\!]) \ge KN?
\]
\end{Que}

We note that the answer is affirmative for noncollapsed Ricci limit spaces. 
\begin{Cor}\label{Cor: Ricci limits}
Let $(M_i^N,g_i)_{i\in\N}$ be closed, connected and oriented Riemannian manifolds of dimension $N \ge 3$ with $\Ric_{g_i} \ge K$ and $\Vol_{g_i}(M_i) \ge v >0$. Suppose that the sequence $(M_i,\dd_{g_i}, \HH^N)$ converges in the measured Gromov--Hausdorff sense to the noncollapsed $\RCD(K,N)$ space $(X, \dd, \HH^N)$. Then 
\[
\Scal(X, \dd, [\![X]\!]) \ge KN.
\]
\end{Cor}

\begin{proof}
By \cite{MP17}, after passing to a subsequence, $(M_i,\dd_{g_i},[\![M_i]\!])$ converges in the intrinsic flat sense to a closed integral current space $(X,\dd,T)$ with $\|T\|=\HH^N$. Since the boundary is continuous with respect to the weak convergence of currents and $M_i$ are closed, we have $\partial T = 0$. It follows from \cite[Remark 7.4]{CMMP26} that $X$ is orientable and that $T = \pm [\![X]\!]$.

Moreover, we have $\Vol_{g_i}(M_i) \to \HH^N(X) = \|T\|(X)$ by Colding's volume convergence theorem \cite{C97, CC97}, so that the convergence is volume-preserving. Since $R_{g_i} \ge KN$, the claim follows from Theorem~\ref{Thm: intro smooth} and Theorem~\ref{Thm: intro stability}.
\end{proof}

For closed orientable Alexandrov spaces, the existence of such a fundamental current was previously established by Jaramillo--Perales--Rajan--Searle--Siffert \cite[Theorem A]{JPRSS21}; see also \cite[Theorem 1.17]{M16}. Therefore, we can also ask the same question for Alexandrov spaces. This is a strictly easier question than Question~\ref{Que: Ric}, since Petrunin \cite{P11} (see also \cite{ZZ10}) showed that an $n$-dimensional Alexandrov space $(X, \dd)$ with $\curv \ge \kappa$ is a noncollapsed $\RCD(\kappa(n-1),n)$ space when equipped with the Hausdorff measure $\mathcal H^n$. We note that by the same argument as in the proof of Corollary~\ref{Cor: Ricci limits}, the fundamental current obtained in \cite{JPRSS21} agrees with the one from \cite{CMMP26}. 

\begin{Que}\label{Que: Alex}
Let $n \ge 3$. Let $(X, \dd)$ be an $n$-dimensional closed orientable Alexandrov space with $\curv \ge \kappa$, and let $[\![X]\!]$ be its fundamental current. Is it true that 
\[
\Scal(X, \dd, [\![X]\!]) \ge \kappa(n-1)n?
\]
\end{Que}

\begin{Rem}
Daniele Semola sent the author arguments by ChatGPT claiming to answer Question~\ref{Que: Ric} in dimension three and Question~\ref{Que: Alex} in all dimensions in the affirmative. Neither he nor the author has independently verified these arguments. 
\end{Rem}

Finally, we ask if our definition can be used to recover analogues of smooth geometric results. Some examples include:
\begin{enumerate}
    \item the torus rigidity theorem of Schoen--Yau and Gromov--Lawson \cite{SY79, GL80}, which says that every Riemannian metric with nonnegative scalar curvature on $\mathbb T^n$ is flat;
    \item Llarull's rigidity theorem \cite{L98}, see also \cite{WWXZ} (this seems particularly natural given our definition);
    \item Gromov's bandwidth rigidity \cite{G18}.
\end{enumerate}
In view of Theorem~\ref{Thm: intro stability}, such extensions would have consequences on the stability of these theorems, see \cite{Sor23} for several conjectures in this direction.  

We note that the torus rigidity theorem does not extend to our definition. Indeed, the limit space $(\mathbb T^3, \dd_\alpha, T)$ in Example~\ref{Exa: def 1 no stab} satisfies $\Scal(\mathbb T^3, \dd_\alpha, T) \ge 0$ by Theorems~\ref{Thm: intro smooth} and~\ref{Thm: intro stability}, but is not flat. Therefore, we expect that one has to restrict to a smaller class of spaces to obtain a rigidity theorem. This is not entirely surprising: the same phenomenon occurs in $\CD$ theory, where the smaller class of $\RCD$ spaces and the even smaller class of noncollapsed $\RCD$ spaces \cite{DPG18} enjoy progressively stronger geometric and regularity properties.

The problem in the example is that the distances along $\Sigma = \mathbb T^2 \times \{0\}$ are shortened without changing the volume. This is not excluded by requiring that $\|T\| = \HH^3$, which would of course be a direct analogue of the noncollapsed condition in \cite{DPG18}. A natural condition which does exclude it is \emph{Lipschitz-volume rigidity}, which says that every $1$-Lipschitz map $\Phi: Y \to X$ from a closed integral current space $(Y, \dd_Y, S)$ with $\Phi_\# S = T$
and $\mathbf M(S) = \mathbf M(T)$ is an isometry. We note that lower scalar curvature bounds in our sense always pass from $Y$ to $X$ under such a map, see Corollary~\ref{Cor: contraction}, so some assumption of this kind is needed for rigidity. Of course, this rules out only the stated counterexample, and it is possible that one needs to assume additional properties, for instance that almost all tangent spaces of $X$ are Euclidean. 

\begin{Que}\label{Que: torus}
Is there a natural restriction on the class of closed integral current spaces with $\Scal \ge 0$ on which the torus rigidity theorem of \cite{SY79, GL80} holds? What about the other results in the list?
\end{Que}

\subsection*{Acknowledgment}
The author thanks Gon\c{c}alo Oliveira for reminding him of this question during a conversation at the Bocconi geometry seminar. The author also thanks Daniele Semola for helpful conversations, and Vitali Kapovitch and Alessandro Pigati for their interest in this project. 

This research is funded by the European Research Council (ERC) through StG 101165368 ``MAGNETIC.'' Views and opinions expressed are however those of the author only and do not necessarily reflect those of the European Union or the European Research Council.

\subsection*{Disclosure on AI usage}
This paper arose in collaboration with ChatGPT Astra and Claude Opus. Both LLMs were used to test various metric definitions that the author proposed, one of which is the naive one in Subsection~\ref{Subsec: attempt}. ChatGPT was able to produce a counterexample to stability for this definition via a variant of Example~\ref{Exa: def 1 no stab}. The final definition took form after several adjustments to the proposed definitions and testing to understand the resulting theory. Both LLMs were also used for proof exploration, literature search, and editing help. The final presentation of the paper is due to the author, who has independently verified its mathematical contents. 

\section{Preliminaries}\label{Sec: prelim}

\subsection{Asymptotic Lipschitz constant and the trace norm}\label{Subsec: asymp lip}

Let $(X,\dd)$ be a metric space. Throughout this subsection, every subset $D \subseteq X$ is equipped with the restricted metric.

We begin by introducing the definition of the asymptotic Lipschitz constant (see for instance \cite[Section 1]{DGP20}). 
\begin{Def}\label{Def: asymp lip con}
Let $D \subseteq X$ and $u \in \Lip(D)$. For every $z \in D$, we define the \emph{asymptotic Lipschitz constant} of $u$ at $z$ by
\[
\lip_a u (z) := \lim_{r\downarrow0} \Lip(u|_{B_r(z)\cap D}),
\]
with the convention that $\lip_a u(z)=0$ whenever $z$ is an isolated point of $D$.
\end{Def}

Clearly, the above limit exists by monotonicity. Moreover, the function $\lip_a u$ is upper semicontinuous. Indeed, for every $r>0$ and $y \in B_{r/2}(z)\cap D$, we have
\[
B_{r/2}(y) \cap D \subseteq B_r(z)\cap D,
\]
and hence
\[
\lip_a u(y) \le \Lip(u|_{B_r(z)\cap D}).
\]
Taking the upper limit as $y\to z$ and then letting $r \downarrow 0$ gives the claim.

If $(M,g)$ is a smooth Riemannian manifold and $u \in \Lip(M)$ is $C^1$ near $z \in M$, then
\[
\lip_a u(z) = |\nabla^M u(z)|.
\]

\begin{Rem}
The asymptotic Lipschitz constant is closely related to the pointwise slope
\[
\lip u(z) := \limsup_{x \to z, \; x \neq z} \frac{|u(x) - u(z)|}{\dd(x,z)},
\]
with the convention that $\lip u(z) = 0$ for an isolated point $z \in D$. Clearly, 
\[
\lip u(z) \le \lip_a u(z).
\]
However, the inequality  can be strict even for differentiable functions, as can be seen with the example $u:[-1,1] \to \R$ defined by
\[
u(x) =
\begin{cases}
    x^2\sin(1/x), \quad & x \neq 0,\\
    0, &x=0.
\end{cases}
\]
Moreover, $\lip u$ is not upper semicontinuous in this example. This leads to the choice of the asymptotic Lipschitz constant for this paper. 
\end{Rem}

We next introduce a metric analogue of the trace norm of the differential of a smooth map. Recall that for a linear map $A: V \to W$ between finite-dimensional inner product spaces, its trace norm is given by
\[
\|A\|_{\tr} := \tr \sqrt{A^*A} = \sum_{i=1}^{\min\{\dim V,\dim W\}} \sigma_i,
\]
where $\sigma_i$ are the singular values of $A$. Equivalently,
\[
\|A\|_{\tr} = \inf \bigg\{ \sum_{j=1}^N |v_j||\alpha_j| \; \bigg| \; A = \sum_{j=1}^N v_j \otimes \alpha_j \bigg\},
\]
where the infimum is taken over all finite decompositions with $v_j \in W$ and $\alpha_j \in V^*$. Indeed, one inequality follows from the triangle inequality and the identity
$\|v \otimes \alpha\|_{\tr} = |v|\,|\alpha|$, while the reverse inequality follows from the singular value decomposition.

Motivated by this characterization, we introduce the following definition.

\begin{Def}[Metric trace norm]\label{Def: metric trace}
Let $D$ be a subset of a metric space and let $G: D \to \R^n$ be a Lipschitz map. For $z \in D$, we define
\begin{equation}\label{Eq: metric trace}
\tau_G(z) := \inf \bigg\{ \sum_{j=1}^N |v_j|\lip_a u_j(z)
\; \bigg| \;
G = v_0 + \sum_{j=1}^N v_j u_j \text{ near } z \text{ in } D
\bigg\},
\end{equation}
where the infimum is taken over all finite representations with $v_0, \dots, v_N \in \R^n$ and $u_1, \dots, u_N \in \Lip(D)$.

For a Lipschitz map $G: D \to S^{n-1}$ with $n \ge 2$, where $S^{n-1}$ is the $(n-1)$-dimensional unit round sphere, we regard $S^{n-1}$ as a subset of $\R^{n}$ and define
\[
\mathcal E_{\tr}(G)(z) := \frac{n-2}{n-1} \tau_G^2(z).
\]
\end{Def}

By considering the coordinate functions of $G$, we see that $\tau_G$ is finite. Moreover, since any representation admissible at $z$ remains admissible in a neighborhood of $z$, the upper semicontinuity of the asymptotic Lipschitz constant implies that $\tau_G$ is upper semicontinuous.

For any Lipschitz map $F:D' \to D$, it follows directly from the definition that
\[
\tau_{G \circ F}(y) \le \Lip(F) \tau_G(F(y))
\]
for every $y \in D'$. In particular, if $D' \subseteq D$, then
\[
\tau_{G|_{D'}}(z) \le \tau_G(z)
\]
for every $z \in D'$.

We now show that the metric trace norm agrees with the classical trace norm of the differential in the smooth setting.

\begin{Lem}\label{Lem: trace agreement}
Let $D$ be a smooth embedded submanifold of a Riemannian manifold $(M,g)$, equipped with the restricted ambient distance. Let $G: D \to \R^n$ be a Lipschitz map that is $C^1$ in a neighborhood of $z \in D$. Then
\[
\tau_G(z) = \|dG\|_{\tr}(z).
\]
\end{Lem}

\begin{proof}
First, observe that for any real-valued Lipschitz function $u$ on $D$ that is $C^1$ near $z$, we have
\[
\lip_a u(z) = |\nabla^D u(z)|.
\]
This follows easily by considering local coordinates that are orthonormal at $z$. 

Let $e_1, \dots, e_n$ be an orthonormal eigenbasis of $dG_z(dG_z)^*$ and set
$u_j := \langle G,e_j\rangle_{\R^n}$. Since
\[
G = \sum_{j=1}^n e_j u_j,
\]
we obtain
\[
\tau_G(z)
\le \sum_{j=1}^n \lip_a u_j(z)
= \sum_{j=1}^n |(dG_z)^*e_j|
= \|dG\|_{\tr}(z).
\]

Conversely, consider any admissible representation
\[
G = v_0 + \sum_{j=1}^N v_j u_j
\]
in a neighborhood $U$ of $z$ on which $G$ is $C^1$. By Rademacher's theorem, for almost every $y \in U$,
\[
dG_y = \sum_{j=1}^N v_j \otimes du_j|_y.
\]
It follows that
\[
\|dG\|_{\tr}(y) \le \sum_{j=1}^N |v_j||\nabla^D u_j(y)| \le \sum_{j=1}^N |v_j|\lip_a u_j(y).
\]
By the continuity of $\|dG\|_{\tr}$ and the upper semicontinuity of $\lip_a u_j$, the above inequality holds at $z$ as well. Taking the infimum over all admissible representations yields
\[
\|dG\|_{\tr}(z) \le \tau_G(z).
\]
\end{proof}

In particular, since the inclusion $S^{n-1} \hookrightarrow \R^{n}$ is a Riemannian isometric embedding, for any Lipschitz map $G: D \to S^{n-1}$ that is $C^1$ near $z$, we have
\[
\mathcal E_{\tr}(G)(z) = \frac{n-2}{n-1}\|dG\|_{\tr}^2(z).
\]

\subsection{Spectral scalar curvature lower bound}\label{Subsec: spectral}

In this subsection, we recall the definition of a spectral scalar curvature lower bound. 

\begin{Def}\label{Def: spectral}
Let $(M,g)$ be a Riemannian manifold without boundary, not necessarily complete, with scalar curvature $R_g$, and let $Q$ be a continuous function on $M$. We say that $R_g \ge Q$ \emph{in a spectral sense} if the operator $-2\Delta + R_g - Q$ is nonnegative on $C_c^\infty(M)$, i.e., if
\[
\int_M \big( 2|\nabla \varphi|^2 + R_g \varphi^2 \big) \, d\V_g \ge \int_M Q\varphi^2 \, d\V_g
\]
for every $\varphi \in C_c^\infty(M)$.
\end{Def}

Clearly, this holds if $R_g \ge Q$ pointwise. 

If $M$ is closed and $Q$ is constant, then the condition above means that the first eigenvalue of $-2\Delta + R_g$ is at least $Q$. In the case where $M$ is not closed, we will make use of the following well-known fact.

\begin{Lem}\label{Lem: spectral}
Let $(M,g)$ be as in Definition~\ref{Def: spectral} and let $V \in C^\infty(M)$. Then the operator $-\Delta + V$ is nonnegative on $C_c^\infty(M)$ if and only if there is a positive function $u \in C^\infty(M)$ with $-\Delta u + Vu \ge 0$ on $M$.
\end{Lem}

\begin{proof}
We may assume that $M$ is connected. Suppose first that the operator is nonnegative. If $M$ is compact, we can choose $u$ to be a first eigenfunction. Otherwise, by the proof of \cite[Theorem 1]{FCS80}, there exists a positive function $u \in C^\infty(M)$ with $-\Delta u + Vu = 0$.

Conversely, let $u \in C^\infty(M)$ be a positive function with $-\Delta u + Vu \ge 0$. For $\varphi \in C_c^\infty(M)$, we write $\varphi = u\zeta$ and integrate by parts to obtain
\[
\int_M \big( |\nabla\varphi|^2 + V\varphi^2 \big) \, d\V_g = \int_M \big( u^2|\nabla\zeta|^2 + ( {-\Delta u} + Vu )\,u\zeta^2 \big) \, d\V_g \ge 0. \qedhere
\]
\end{proof}

\begin{Cor}\label{Cor: spectral}
Let $(M,g)$ be as in Definition~\ref{Def: spectral} and let $Q \in C^\infty(M)$. Then $R_g \ge Q$ in a spectral sense if and only if there is a positive function $u \in C^\infty(M)$ such that
\begin{equation}\label{Eq: spectral pointwise}
R_g - \frac{2\Delta u}{u} \ge Q \quad \text{on } M.
\end{equation}
If $Q$ is only continuous, then \eqref{Eq: spectral pointwise} still implies that $R_g \ge Q$ in a spectral sense.
\end{Cor}

\begin{proof}
This follows from Lemma~\ref{Lem: spectral} with $V = \frac{1}{2} (R_g - Q)$. For the last statement, we note that the second part of its proof only uses that $V$ is continuous.
\end{proof}
\subsection{The \texorpdfstring{$\mathcal A_h$}{Ah}-functional}\label{Subsec:  Ah}

In this subsection, we recall some facts about the $\mathcal A_h$-functional (also called the $\mu$-bubble functional) \cite{M74, G96}. 

Let $(M^n,g)$ be a closed Riemannian manifold with $n \ge 3$. For $h \in C^\infty(M)$, we define the functional $\mathcal A_h$ over the collection of sets of finite perimeter by setting
\begin{equation}\label{Eq: Ah def}
\mathcal A_h(E) := P_g(E) - \int_{E} h \, d\V_g,
\end{equation}
where $P_g$ denotes the perimeter. It follows from a standard BV compactness argument with the lower semicontinuity of perimeter that at least one minimizer exists for any $\mathcal A_h$.

Throughout this paper, we identify sets of finite perimeter that agree up to a set of volume zero, and we always represent such a set $E$ by its measure-theoretic interior (i.e., the points in $M$ where $E$ has density one). Then the topological boundary $\partial E$ is the support of the perimeter measure of $E$. If $E$ is a minimizer of $\mathcal A_h$ and $\partial E$ is smooth, we call $\partial E$ a \emph{smooth minimizing boundary}. We have the following regularity theorem \cite[Theorem 2.2]{ZZ20}; see also \cite{M74, S83, M03}.

\begin{Thm}\label{Thm: Ah min reg 37}
Let $n \ge 3$. Every global minimizer of $\mathcal A_h$ admits an open representative whose boundary is a smooth embedded hypersurface away from a closed set of Hausdorff dimension at most $n-8$. In particular, the boundary is smooth if $n \le 7$.
\end{Thm}

\begin{Rem}\label{REm: Ah min no reg 8}
For $n \ge 8$, it is possible to construct a closed $M^n$ and $h \in C^\infty(M)$ for which the unique minimizer of $\mathcal A_h$ does not admit an open representative with smooth boundary. 

We give an example for $n = 8$. Consider
\[
M = S^8 = \{(x,y,t) \in \R^4 \times \R^4 \times \R \; : \; |x|^2 + |y|^2 + t^2 = 1\}
\]
and equip $M$ with a metric $g$ that is Euclidean in the coordinates $(x,y)$ near each pole $p_\pm = (0, 0, \pm 1)$. Set $a = |x|^2, b=|y|^2$, and $E = \{ a<b\}$. The boundary of $E$ is smooth away from $p_\pm$. Near each pole it coincides in these coordinates with the Simons cone \cite{S68}, which is well  known to be area minimizing \cite{BDG69}. It can be checked using the subcalibration technique of De Philippis and Paolini \cite{DP09} that there exists some $\mathcal A_h$ for which $E$ is the unique global minimizer. 
\end{Rem}

Next, we state the first and second variation formulas for $\mathcal A_h$; see \cite[Theorems 6.5, 6.6]{C21} (see also \cite{S83} and \cite[Section 1]{ZZ20}). Let $E \subset M$ be an open set with smooth boundary $\Sigma$ and outward unit normal $\nu$. We write $H = \operatorname{div}_\Sigma \nu$ for the mean curvature of $\Sigma$. 

Let $(E_t)_{|t| < \veps}$ be a smooth variation of $E$ with initial normal velocity $u \nu$, where $u\in C^\infty(\Sigma)$. Then
\begin{equation}\label{Eq: Ah first var}
\frac{d}{dt} \bigg|_{t=0}\mathcal A_h(E_t) = \int_\Sigma (H - h)u \, dA.
\end{equation}
In particular, $E$ is a critical point of $\mathcal A_h$ if and only if $H=h$ on $\Sigma$. This explains the natural role of the functional $\mathcal A_h$ in the study of prescribed mean curvature hypersurfaces. 

At a critical point, the second variation is given by
\begin{equation}\label{Eq: Ah second var}
\frac{d^2}{dt^2} \bigg|_{t=0} \mathcal A_h(E_t) =\int_\Sigma \big(
|\nabla^\Sigma u|^2 -\big(\Ric_g(\nu, \nu)+|\mathrm{II}|^2 +\partial_\nu h\big)u^2 \big) \, dA,
\end{equation}
where $\mathrm{II}$ denotes the second fundamental form of $\Sigma$. Consequently, if $E$ minimizes $\mathcal A_h$, then
\begin{equation}\label{Eq: Ah stability}
\int_\Sigma |\nabla^\Sigma u|^2 \, dA \ge \int_\Sigma \big(\Ric_g(\nu,\nu) + |\mathrm{II}|^2 + \partial_\nu h\big)u^2\,dA
\end{equation}
for every $u\in C^\infty(\Sigma)$. Combining this with the Gauss equation, we obtain the following lemma.
\begin{Lem}\label{Lem: Ah spectral}
Let $\Sigma = \partial E$ be a smooth minimizing boundary for $\mathcal A_h$. Then
\begin{equation}\label{Eq: Ah spectral}
R_\Sigma \ge R_g + h^2 + |\mathrm{II}|^2 + 2\partial_\nu h
\end{equation}
in a spectral sense. In particular, if $R_g \ge \kappa$ for some $\kappa \in \R$, then
\[
R_\Sigma \ge \kappa + \frac{n}{n-1}h^2 - 2|\nabla^M h|
\]
in a spectral sense.
\end{Lem}

\begin{proof}
Let $u \in C^\infty(\Sigma)$. We multiply \eqref{Eq: Ah stability} by $2$ and substitute the Gauss equation
\[
R_\Sigma = R_g - 2\Ric_g(\nu,\nu) + H^2 - |\mathrm{II}|^2
\]
for the Ricci term. Since $H = h$ by \eqref{Eq: Ah first var}, we obtain
\[
\int_\Sigma \big( 2|\nabla^\Sigma u|^2 + R_\Sigma u^2 \big) \, dA \ge \int_\Sigma \big( R_g + h^2 + |\mathrm{II}|^2 + 2\partial_\nu h \big) u^2 \, dA,
\]
which proves the first claim. The second claim follows from the first, since $|\mathrm{II}|^2 \ge \frac{H^2}{n-1} = \frac{h^2}{n-1}$ and $\partial_\nu h \ge -|\nabla^M h|$.
\end{proof}

\subsection{Metric currents}\label{Subsec: current}
In this subsection, we recall some basic definitions from the theory of metric currents developed by Ambrosio--Kirchheim \cite{AK00} (see also \cite{L11}). We only give the definitions and theory essential to our paper, and refer to the original paper for their motivations, proofs, and context.

Let $(X, \dd)$ be a complete separable metric space and let $k \ge 0$ be an integer. We denote by $\Lip(X)$ and $\Lip_b(X)$ the spaces of Lipschitz functions and bounded Lipschitz functions on $X$, respectively. For a function $f \in \Lip(X)$, we denote its Lipschitz constant by
\[
\Lip(f) := \sup_{x \neq y} \frac{|f(x) - f(y)|}{\dd(x,y)}.
\]

\begin{Def}[{Metric current \cite[Definition 3.1]{AK00}}]\label{Def: met current}
A \emph{$k$-dimensional metric current} on $X$ is a multilinear functional
\[
T: \Lip_b(X) \times \Lip(X)^k \to \R
\]
satisfying the following conditions.
\begin{enumerate}
    \item[$(i)$](Continuity)
    \[
    T(f, \pi_1^j, \dots, \pi_k^j) \to T(f, \pi_1, \dots, \pi_k)
    \]
    whenever $\pi_i^j \to \pi_i$ pointwise and $\sup_j \Lip(\pi_i^j) < \infty$ for every $i = 1, \dots, k$. 
    \item[$(ii)$](Locality)
    \[
    T(f, \pi_1, \dots, \pi_k) = 0
    \]
    if some $\pi_i$ is constant on a neighborhood of $\{f \neq 0\}$.
    \item[$(iii)$] (Finite mass)
    There exists a finite Borel measure $\mu$ on $X$ such that
    \[
    |T(f, \pi_1, \dots, \pi_k)| \le \prod_{i=1}^k \Lip(\pi_i) \int_X |f| \, d\mu.
    \]
\end{enumerate}

We denote the vector space of $k$-dimensional metric currents on $X$ by $\mathbf M_k(X)$. 
\end{Def}

We note that $0$-dimensional metric currents on $X$ are precisely finite signed Borel measures. 

For $T \in \mathbf M_k(X)$, there exists a unique smallest Borel measure satisfying the finite mass condition \cite[Definition 2.6]{AK00}. This measure is called the \emph{mass measure} of $T$ and denoted by $\|T\|$. We define the \emph{mass} and \emph{support} of $T$ by
\[
\mathbf M(T) := \|T\|(X), \quad \spt T := \spt \|T\|. 
\]

For fixed $\pi_1, \dots, \pi_k \in \Lip(X)$, the finite mass condition and the density of $\Lip_b(X)$ in $L^1(X, \|T\|)$, which follows since $\|T\|$ is a finite Borel measure, imply that
\[
u \longmapsto T(u, \pi_1, \dots, \pi_k)
\]
extends uniquely to a continuous linear functional on $L^1(X, \|T\|)$. In particular, for any Borel set $E \subseteq X$, we may define the \emph{restriction} of $T$ to $E$ by
\[
(T \mrestr E)(u, \pi_1, \dots, \pi_k) := T(\ind_E u, \pi_1, \dots, \pi_k). 
\]
It follows from \cite[Theorem 3.5]{AK00} that $T \mrestr E \in \mathbf M_k(X)$. Moreover,
\[
\|T \mrestr E\| = \|T\|\mrestr E. 
\]

For $k \ge 1$, the \emph{boundary} of $T$ is a multilinear functional on $\Lip_b(X) \times \Lip(X)^{k-1}$ defined by
\[
\partial T(u, \pi_1, \dots, \pi_{k-1}) := T(1, u, \pi_1, \dots, \pi_{k-1}).
\]
The boundary $\partial T$ satisfies multilinearity, continuity, and locality \cite[Theorem 3.5]{AK00}, but need not have finite mass. 

We say that $T$ is a \emph{normal current} if $\partial T \in \mathbf M_{k-1}(X)$. We denote the vector space of $k$-dimensional normal currents on $X$ by $\mathbf N_k(X)$. By convention, we set $\mathbf N_0(X) := \mathbf M_0(X)$ and $\partial T = 0$ for every $T \in \mathbf M_0(X)$.

For $T \in \mathbf N_k(X)$, locality gives $\partial(\partial T) = 0$. In particular, for $k \ge 1$, the boundary operator defines a linear map
\[
\partial: \mathbf N_k(X) \to \mathbf N_{k-1}(X).
\]
A current $T$ satisfying $\partial T = 0$ is called a \emph{cycle}. 

Let $(Y, \dd_Y)$ be another complete separable metric space and let $F: X \to Y$ be a Lipschitz map. For $T \in \mathbf M_k(X)$, we define the \emph{pushforward} of $T$ under $F$ by
\[
(F_\# T)(u, \pi_1, \dots, \pi_k) := T(u \circ F, \pi_1 \circ F, \dots, \pi_k \circ F),
\]
where $u \in \Lip_b(Y)$ and $\pi_1, \dots, \pi_k \in \Lip(Y)$. Then $F_\# T \in \mathbf M_k(Y)$ and
\begin{equation}\label{Eq: pushforward mass and spt}
\|F_\# T\| \le \Lip(F)^k F_\#\|T\|, \quad \spt(F_\# T) \subseteq \overline{F(\spt T)}. 
\end{equation}
If $F$ is an isometric embedding, then 
\[
\|F_\# T\| = F_\#\|T\|.
\]
Moreover, for $k \ge 1$, if $T \in \mathbf N_k(X)$, then $F_\# T \in \mathbf N_k(Y)$ and
\[
\partial(F_\#T) = F_\#(\partial T). 
\]

Next, we recall the notion of integer rectifiability. Let $k \ge 1$ and let $\theta \in L^1(\R^k)$. Following \cite[Example 3.2]{AK00}, we associate to $\theta$ the current $[\![\theta]\!]\in\mathbf M_k(\R^k)$ defined by
\[
[\![\theta]\!](u, \pi_1, \dots, \pi_k) :=\int_{\R^k}\theta u \det(D\pi) \, d\mathcal L^k,
\]
where $\pi=(\pi_1,\dots,\pi_k)$. Its mass measure is
given by
\[
\|[\![\theta]\!]\| = |\theta| \mathcal L^k.
\]

In the sequel, we will identify a current supported in a closed subset of a complete metric space with a current on that subset equipped with the restricted metric. 

\begin{Def}[Integral current]
A current $T\in\mathbf M_k(X)$, $k\ge1$, is called \emph{integer rectifiable} if there exist compact sets $K_i \subseteq \R^k$, bilipschitz maps $\varphi_i: K_i \to X$ with pairwise disjoint images, and integer-valued functions $\theta_i\in L^1(\R^k)$ supported in
$K_i$ such that
\[
T = \sum_{i=1}^{\infty} \varphi_{i\#} [\![\theta_i]\!], \quad \mathbf M(T)=\sum_{i=1}^{\infty} \mathbf M(\varphi_{i\#}[\![\theta_i]\!]) < \infty.
\]
A $0$-dimensional current is called integer rectifiable if it is a finite integer linear combination of Dirac measures.

An integer rectifiable normal current is called an \emph{integral current}. We denote the group of $k$-dimensional integral currents on $X$ by $\mathbf I_k(X)$.
\end{Def}

The above definition is equivalent to the original definition of Ambrosio--Kirchheim by \cite[Theorem 4.5]{AK00}. We  say that an integer rectifiable current $T$ has \emph{multiplicity one} if $|\theta_i| = 1$ almost everywhere on $\{\theta_i \neq 0\} \cap K_i$ for every $i$. 

The following fundamental result is due to Ambrosio--Kirchheim \cite[Theorem 8.6]{AK00}.

\begin{Thm}[Boundary rectifiability]
    For every $k \ge 1$ and $T \in \mathbf I_k(X)$, we have $\partial T \in \mathbf I_{k-1}(X)$. 
\end{Thm}

In particular, the boundary operator defines a group homomorphism
\[
\partial: \mathbf I_k(X) \to \mathbf I_{k-1}(X).
\]
Moreover, if $F:X \to Y$ is Lipschitz, then
\[
F_\#: \mathbf I_k(X) \to \mathbf I_k(Y)
\]
is a group homomorphism commuting with the boundary operator. 

For every $T \in \mathbf I_k(X)$ and every Borel set $E \subseteq X$, the restriction $T \mrestr E$ is integer rectifiable but may not be normal. Consequently,
\[
T\mrestr E \in \mathbf I_k(X) \quad \Longleftrightarrow\quad
\partial(T\mrestr E)\in\mathbf M_{k-1}(X).
\]

Next, we consider the weak topology on metric currents (see \cite[Definition 3.6]{AK00}). 

\begin{Def}[Weak convergence]
A sequence of currents $T_i \in \mathbf M_k(X)$ is said to \emph{converge weakly} to $T \in \mathbf M_k(X)$, denoted by $T_i \rightharpoonup T$, if 
\[
T_i(u, \pi_1, \dots, \pi_k) \longrightarrow T(u, \pi_1, \dots, \pi_k)
\]
for every $u \in \Lip_b(X)$ and $\pi_1, \dots, \pi_k \in \Lip(X)$.
\end{Def}

It follows immediately from the definition that if $T_i, T \in \mathbf N_k(X)$ and $T_i \rightharpoonup T$, then $\partial T_i \rightharpoonup \partial T$. Moreover, the mass is lower semicontinuous with respect to weak convergence (see the discussion after \cite[Definition 3.6]{AK00}). More precisely, for every open set $U \subseteq X$, 
\[
\|T\|(U) \le \liminf_{i \to \infty} \|T_i\|(U). 
\]
In particular, for every bounded nonnegative continuous function $\phi: X \to \R$, we have
\begin{equation}\label{Eq: mass lsc}
\int_X \phi \, d\|T\| \le \liminf_{i \to \infty} \int_X \phi \, d\|T_i\|.
\end{equation}

The following compactness theorem is a consequence of \cite[Theorems 5.2 and 8.5]{AK00}.

\begin{Thm}[Compactness of integral currents]\label{Thm: copactness integral currents}
Let $(X, \dd)$ be a compact metric space and let $T_i \in \mathbf I_k(X)$ be a sequence satisfying
\[
\sup_i \big(\mathbf M(T_i) + \mathbf M(\partial T_i)\big) < \infty.
\]
Then, after passing to a subsequence, there exists an integral current $T \in \mathbf I_k(X)$ such that
\[
T_{i} \rightharpoonup T. 
\]
\end{Thm}

\subsection{Integral regions and the \texorpdfstring{$\mathcal A^T_h$}{ATh}-functional}\label{Subsec: integral region}

In this subsection, we introduce the metric analogue of the $\mathcal A_h$-functional.

\begin{Rem}\label{Rem: convention}
Unless otherwise stated, throughout the remainder of this paper, we assume that $(X, \dd,  T)$ is an $n$-dimensional (usually with $n \ge 3$) closed integral current space, i.e., $(X, \dd)$ is a compact metric space and $T$ is an integral $n$-cycle satisfying $\spt T = X$. We write $\mu := \|T\|$. The same conventions apply to $(X_i,\dd_i,T_i)$ with $\mu_i  = \|T_i\|$.
\end{Rem}

We begin with the definition of integral regions. 

\begin{Def}[Integral region]\label{Def: integral region}
An \emph{integral region} of $T$ is an integral current $E \in \mathbf I_n(X)$ which is a subcurrent of $T$ (see \cite[Definition 3.1]{PS12}), i.e.,
\[
\|E\| + \|T-E\| = \|T\|. 
\]
If $E \subseteq X$ is a Borel set such that $T \mrestr E \in \mathbf I_n(X)$, then we identify $E$ with the integral region $T \mrestr E$. In this case, we have $\|E\| = \mu \mrestr E$, and $T - E$ is identified with $X \setminus E$.

For an integral region $E$ of $T$, we set
\[
C_E := \partial E, \quad B_E := \spt C_E,
\]
and define its \emph{perimeter} by
\[
P_T(E) := \mathbf M(C_E).
\]
\end{Def}

\begin{Rem}\label{Rem: sheets}
In rectifiable charts oriented by $T$, let $\theta \ge 1$ be the multiplicity of $T$ and let $a$ be the signed integer multiplicity of an integral region $E$. The condition in Definition~\ref{Def: integral region} says that $|a| + |\theta - a| = \theta$, i.e., $0 \le a \le \theta$ almost everywhere. Therefore, one should think of $T$ as consisting of  $\theta$ sheets lying on top of each other, $a$ of which belong to $E$. In particular, if $T$ has multiplicity one, then $a \in \{0,1\}$ almost everywhere and $E = T \mrestr \{a=1\}$. Hence, in this case, every integral region of $T$ is given by a Borel set. 
\end{Rem}

\begin{Rem}
The use of the boundary mass $\mathbf M (\partial( T \mrestr E))$ as a notion of perimeter in the metric setting also appears in the work of Jauregui, Perales, and Portegies \cite[Section 5]{JPP25} in the context of Huisken's isoperimetric mass.
\end{Rem}

For $h \in \Lip(X)$, we define the functional $\mathcal A_h^T$ on the collection of integral regions of $T$ by setting
\begin{equation}\label{Eq: ATh current}
\mathcal A_h^T(E) := P_T(E) - \int_X h \,d\|E\|.
\end{equation}
When the underlying current $T$ is clear from the context, we simply write $\mathcal A_h$ in place of $\mathcal A_h^T$.

\begin{Rem}\label{Rem: smooth functional}
In the case where $(M^n, g)$ is a closed oriented Riemannian manifold and $T=[\![M]\!]$ is its fundamental current, we have $\mu = \V_g$. Moreover, since $T$ has multiplicity one, integral regions of $T$ are precisely sets of finite perimeter and $P_T(E)=P_g(E)$ \cite[Lemma 42]{JL21}. Consequently,
\[
\mathcal A_h^T(E)=\mathcal A_h(E)
\]
for $h \in C^\infty(M)$.
\end{Rem}

We emphasize that, in general, we do not assume that $\mu = \HH^n_{\dd}$, nor do we identify $P_T$ with the perimeter arising from the metric theory of $BV$ functions. 

Let $E$ be an integral region of $T$. Then  its complement $T-E$ is also an integral region. Moreover, since $\partial T = 0$, we have
\[
C_{T-E} = -C_E, \quad P_T(T-E) = P_T(E).
\]
By the boundary rectifiability theorem and the identity $\partial(\partial E)=0$, the current $C_E$ is an integral $(n-1)$-cycle.

We now establish a compactness lemma for integral regions that will be useful when the underlying metric spaces vary.

\begin{Lem}[Compactness of integral regions]
\label{Lem: compactness integral regions}
Let $(X_i,\dd_i,T_i)_{i \in \N}$ and $(X,\dd,T)$ be closed integral current spaces. Write $\mu_i:=\|T_i\|$ and $\mu:=\|T\|$.

Let $(Z,\dd_Z)$ be a compact metric space containing $X$ isometrically and let $F_i: X_i \to Z$ be $1$-Lipschitz maps such that
\[
F_{i\#}T_i \rightharpoonup T, \quad F_{i\#}\mu_i \rightharpoonup \mu.
\]
Suppose that $E_i$ is an integral region of $T_i$ for
each $i$ and that
\[
\sup_i P_{T_i}(E_i)<\infty.
\]
Then, after passing to a subsequence, there exists an integral region $E$ of $T$ such that
\begin{align*}
F_{i\#}\|E_i\| & \rightharpoonup \|E\|,\\
F_{i\#}E_i & \rightharpoonup E,\\
F_{i\#}C_{E_i} & \rightharpoonup C_E,
\end{align*}
and
\[
P_T(E) \le \liminf_{i\to\infty} P_{T_i}(E_i).
\]
\end{Lem}

\begin{proof}
Passing to a subsequence, we may assume that
\[
\lim_{i\to\infty} P_{T_i}(E_i) = \liminf_{i\to\infty} P_{T_i}(E_i).
\]
Set
\[
\lambda_i := F_{i\#}\|E_i\|,\quad S_i := F_{i\#}E_i, \quad U_i := F_{i\#}(T_i-E_i).
\]
Since $F_i$ is $1$-Lipschitz, we have
\[
\|S_i\| \le \lambda_i, \quad
\|U_i\| \le F_{i\#} \mu_i - \lambda_i.
\]
Moreover,
\[
\mathbf M (\partial S_i) = \mathbf M(\partial U_i) \le P_{T_i}(E_i).
\]
Since $F_{i\#}\mu_i\rightharpoonup\mu$ and $Z$ is compact, we have $\mu_i(X_i)\to\mu(X)$. Thus, the masses and boundary masses of $S_i$ and $U_i$ are uniformly bounded.

By Theorem~\ref{Thm: copactness integral currents} and weak compactness of measures, we obtain, after passing to a further subsequence,
\[
\lambda_i\rightharpoonup\lambda,\quad S_i\rightharpoonup S,\quad U_i\rightharpoonup U
\]
for some finite Borel measure $\lambda$ and integral currents $S, U\in\mathbf I_n(Z)$.

By linearity, $S+U=T$. On the other hand, by
\eqref{Eq: mass lsc}, we have
\[
\|S\| \le \lambda,\quad \|U\|\le \mu - \lambda.
\]
Consequently,
\[
\mu = \|T\| \le \|S\| + \|U\| \le \lambda + (\mu - \lambda) = \mu.
\]
It follows that
\[
\|S\| = \lambda,\quad \|U\| = \mu - \lambda.
\]

Since $\|S\|, \|U\| \le \mu$, we may regard $S$ and $U = T-S$ as integral currents on $X$. Therefore, $E := S$ is an  integral region of $T$ with $\|E\| = \lambda$.

Finally, by weak continuity of the boundary operator,
\[
F_{i\#}C_{E_i} = \partial S_i \rightharpoonup \partial S = C_E.
\]
The lower semicontinuity of mass gives
\[
P_T(E) = \mathbf M(C_E) \le \liminf_{i\to\infty} \mathbf M(\partial S_i) \le \liminf_{i \to \infty} P_{T_i}(E_i).
\]
\end{proof}

As a corollary, we obtain the existence of minimizers for $\mathcal A^T_h$. 

\begin{Cor}\label{Cor: existence current}
Let $(X,\dd, T)$ be a closed integral current space. For every $h \in \Lip(X)$, the functional $\mathcal A_h^T$ admits a minimizer.
\end{Cor}

\begin{proof}
Since the perimeter is nonnegative, comparison with $\emptyset$ and $X$ as competitors gives
\[
-\int_X h^+ \, d\mu \le \inf_E  \mathcal A_h^T(E) \le 0. 
\]
In particular, the infimum of $\mathcal A_h^T$ is finite. Let $(E_i)$ be a minimizing sequence for $\mathcal A_h^T$. Then
\[
P_T(E_i) \le \|h\|_\infty \mu(X) + o(1).
\]
By Lemma~\ref{Lem: compactness integral regions} with $X_i = X = Z$ and $F_i = \operatorname{id}_X$, after passing to a subsequence, there exists an integral region $E$ of $T$ such that
\[
\|E_i\| \rightharpoonup \|E\|, \quad P_T(E) \le \liminf_{i\to\infty} P_T(E_i).
\]
Therefore, 
\[
\mathcal A_h^T(E) \le\liminf_{i\to\infty}\mathcal A_h^T(E_i) =\inf_{F}\mathcal A_h^T(F),
\]
and so $E$ is a minimizer.
\end{proof}

\subsection{Boundary mass estimates for minimizing regions}

In this subsection, we establish two variational inequalities for minimizing regions of $\mathcal A_h^T$. These inequalities allow us to estimate the boundary mass of a minimizing region in terms of integrals over either the region itself or its complement.

\begin{Lem}\label{Lem: phase inequalities}
Let $E$ be a minimizer of $\mathcal A_h^T$. Then for every nonnegative $\phi \in \Lip(X)$, we have
\begin{equation}\label{Eq: two phases}
\begin{split}
\int_X \phi \, d\|C_E\| &\le \int_X (\lip_a \phi + h\phi) \, d\|E\|,\\
\int_X \phi \, d\|C_E\| &\le \int_{X} (\lip_a \phi - h\phi) \, d\|T-E\|.
\end{split}
\end{equation}
\end{Lem}

\begin{Rem}
For smooth Riemannian manifolds, the two inequalities \eqref{Eq: two phases} characterize minimizers of $\mathcal A_h$, since the boundary mass agrees with the usual perimeter, see Lemmas~\ref{Lem: phase inequalities} and~\ref{Lem: smooth phase pairs}. In general, however, a region which satisfies these inequalities does not have to be a minimizer, see Example~\ref{Exa: revisited}.
\end{Rem}

To prove Lemma~\ref{Lem: phase inequalities}, we have to recall the slicing theorem of Ambrosio--Kirchheim \cite[Theorems 5.6 and 5.7]{AK00} in the case of real-valued
Lipschitz functions.

Let $T \in \mathbf I_k(X)$, $k \ge 1$, and let $\phi \in \Lip(X)$. For almost every $t \in \R$, the restriction $T \mrestr \{\phi \le t\}$ is an integral current, and the \emph{slice} of $T$ by $\phi$ at level $t$,
defined by
\begin{equation}\label{Eq: slice def}
\langle T,\phi,t\rangle := \partial(T \mrestr \{\phi \le t\}) - (\partial T) \mrestr \{\phi \le t\},
\end{equation}
belongs to $\mathbf I_{k-1}(X)$ and satisfies
\[
\spt \langle T,\phi,t \rangle \subseteq \spt T \cap \phi^{-1}(t).
\]
Moreover, for every Borel set $A \subseteq X$, we have
\begin{equation}\label{Eq: slicing mass}
\int_\R \|\langle T,\phi,t\rangle\|(A)\,dt \le \Lip(\phi)\|T\|(A).
\end{equation}

By a localization argument, we obtain the following refinement of \eqref{Eq: slicing mass}.

\begin{Lem}\label{Lem: localized slicing}
Let $X$ be a compact metric space, $T \in \mathbf I_k(X)$, $k \ge 1$, and $\phi \in \Lip(X)$.  Then for every Borel set $A \subseteq X$, we have
\begin{equation}\label{Eq: localized slicing}
\int_\R \|\langle T, \phi,t \rangle\|(A) \,dt \le \int_A \lip_a \phi \, d\|T\|.
\end{equation}
\end{Lem}

\begin{proof}
Define a finite Borel measure $\lambda$ on $X$ by
\[
\lambda(A) := \int_\R \|\langle T,\phi,t\rangle\|(A)\,dt
\]
for every Borel set $A \subseteq X$. By \eqref{Eq: slicing mass}, we have
$\lambda \ll \|T\|$.

Fix $a > 0$ and let $U \subseteq X$ be an open set such that $\Lip(\phi|_U) < a$. By McShane's extension theorem, there exists $\tilde\phi \in \Lip(X)$ such that $\tilde\phi|_U = \phi|_U$ and $\Lip(\tilde\phi) < a$. By locality and \eqref{Eq: slice def}, we have
\[
\langle T,\phi,t\rangle \mrestr U = \langle T, \tilde \phi,t \rangle \mrestr U
\]
for almost every $t \in \R$. Applying \eqref{Eq: slicing mass} to $\tilde\phi$ gives
\[
\lambda \mrestr U \le a \|T\| \mrestr U.
\]

By the definition of the asymptotic Lipschitz constant, the open set $\{\lip_a \phi < a\}$ admits a countable cover by such open sets $U$. Consequently,
\[
\frac{d\lambda}{d\|T\|} \le a \quad \|T\|\text{-a.e. on } \{\lip_a \phi < a\}.
\]
Taking all positive rational $a$, we obtain
\[
\frac{d\lambda}{d\|T\|} \le \lip_a \phi \quad \|T\|\text{-a.e. on } X,
\]
which proves \eqref{Eq: localized slicing}.
\end{proof}

We are now ready to establish the main result of this subsection.

\begin{proof}[Proof of Lemma~\ref{Lem: phase inequalities}]
For almost every $t > 0$, the slicing theorem implies that
\[
E_t := E \mrestr \{\phi \le t\}
\]
is an integral current. It is an integral region of $T$, since $\|E_t\| + \|T-E_t\| $ is equal to $\|E\| + \|T-E\| = \|T\|$ on $\{\phi \le t\}$.  By \eqref{Eq: slice def}, we have
\[
C_{E_t} = C_E \mrestr \{\phi \le t\} + \langle E, \phi,t\rangle.
\]
Therefore,
\[
P_T(E_t) \le \|C_E\|(\{\phi \le t\}) + \mathbf M(\langle E, \phi, t\rangle).
\]
On the other hand, the minimality of $E$ gives
\[
P_T(E) \le P_T(E_t) + \int_{\{\phi > t\}} h \, d\|E\|.
\]
Combining these two inequalities yields
\[
\|C_E\|(\{\phi > t\}) \le \mathbf M(\langle E,\phi,t\rangle) + \int_{\{\phi > t\}} h \, d\|E\|.
\]
Integrating over $t \in (0,\infty)$ and applying Fubini's theorem and \eqref{Eq: localized slicing}, we obtain
\begin{align*}
\int_X \phi \, d\|C_E\| &\le \int_0^\infty \mathbf M(\langle E,\phi,t\rangle)\,dt
+ \int_X h\phi \, d\|E\|\\ 
&\le \int_X \lip_a \phi \, d\|E\| + \int_X h \phi \, d\|E\|\\
&= \int_X (\lip_a \phi + h\phi) \, d\|E\|.
\end{align*}

The second inequality follows by applying the first inequality to $T- E$, which minimizes $\mathcal A_{-h}^T$, and using the fact that $C_{T - E} = -C_E$.
\end{proof}

\subsection{Intrinsic flat convergence}\label{Subsec: intrinsic flat conv}

We recall the notion of intrinsic flat convergence introduced by Sormani--Wenger \cite{SW11}. One of the original motivations for the introduction of this notion was to study sequences of Riemannian manifolds with lower scalar curvature bounds. A uniform lower bound on scalar curvature does not impose a uniform bound on the covering number, and thus the standard argument for Gromov--Hausdorff precompactness fails. Indeed, by adding increasingly many thin wells, one can construct a sequence of such manifolds with no subsequence converging in the Gromov--Hausdorff sense \cite[Example A.7]{SW11}.

Let $(X,\dd, T)$ be an $n$-dimensional closed integral current space. The \emph{canonical set} of $T$ is defined by
\[
\operatorname{set}(T) := \bigg\{x \in X \; \bigg| \; \liminf_{r \to 0} \frac{\|T\|(B_r(x))}{c_n r^n} > 0 \bigg\},
\]
where $c_n$ denotes the volume of the Euclidean unit $n$-ball. We have
\[
\overline{\operatorname{set}(T)} = \spt T = X.
\]

\begin{Def}[Flat distance]
Let $(Z,\dd_Z)$ be a complete metric space. For
$S \in \mathbf I_n(Z)$, we define the \emph{flat norm} of $S$ by
\[
\mathcal F_Z(S) := \inf \big\{\mathbf M(A) + \mathbf M(B) \;\big|\; S = A + \partial B,\; A \in \mathbf I_n(Z),\; B \in \mathbf I_{n+1}(Z) \big\}.
\]
The \emph{flat distance} between two integral currents
$S_1,S_2 \in \mathbf I_n(Z)$ is defined by
$\mathcal F_Z(S_1-S_2)$.
\end{Def}

\begin{Def}[Intrinsic flat distance]
Let $(X_i,\dd_i,T_i)$, $i=1,2$, be two $n$-dimensional closed integral current spaces. Their \emph{intrinsic flat distance}
is defined by
\[
\dd_{\mathcal F}
\big((X_1,\dd_1,T_1),(X_2,\dd_2,T_2)\big)
:= \inf_{Z,\varphi_1,\varphi_2}
\mathcal F_Z(\varphi_{1\#}T_1-\varphi_{2\#}T_2),
\]
where the infimum is taken over all complete metric spaces $Z$ and isometric embeddings $\varphi_i:X_i \to Z$.

We say that $(X_i,\dd_i,T_i)$ converges to $(X,\dd,T)$ in the \emph{intrinsic flat sense} if
\[
\dd_{\mathcal F}
\big((X_i,\dd_i,T_i),(X,\dd,T)\big) \to 0.
\]
The convergence is said to be \emph{volume-preserving}
if, in addition,
\[
\mathbf M(T_i) \to \mathbf M(T).
\]

We denote the intrinsic flat convergence (resp. the volume-preserving intrinsic flat convergence) by $\xrightarrow{\mathcal F}$ (resp. $\xrightarrow{\VF}$). 
\end{Def}

The intrinsic flat distance is defined in the same way if the spaces are only assumed to be complete. The following compactness theorem is due to Wenger \cite[Theorem 1.2]{W11} (see also \cite[Theorem 4.19]{SW11}).

\begin{Thm}[Wenger's compactness theorem]\label{Thm: Wenger}
Let $(X_i,\dd_i,T_i)_{i\in\N}$ be $n$-dimensional closed integral current spaces satisfying
\[
\sup_i \big(\mathbf M(T_i) + \diam(X_i)\big) < \infty.
\]
Then, after passing to a subsequence, $(X_i,\dd_i,T_i)$ converges in the intrinsic flat sense to a complete metric space $(X,\dd)$ equipped with an integral $n$-cycle $T$ satisfying $\spt T = X$.
\end{Thm}

In general, the limit space $X$ need not be compact (see \cite[Example A.11]{SW11}) and we only have $\mathbf M(T) \le \liminf_{i\to\infty}\mathbf M(T_i)$. In particular, the convergence need not be volume-preserving.

The following lemma allows us to apply Lemma~\ref{Lem: compactness integral regions} in the
setting of volume-preserving intrinsic flat convergence.

\begin{Lem}\label{Lem: IF compact realization}
Suppose that $(X_i,\dd_i,T_i)$ converges to $(X,\dd,T)$ in the volume-preserving intrinsic flat sense. Then there exist a compact metric space $Z$ containing $X$ isometrically and $1$-Lipschitz maps $F_i:X_i \to Z$ such that
\[
F_{i\#} T_i \rightharpoonup T, \quad F_{i\#} \mu_i \rightharpoonup \mu.
\]
\end{Lem}

\begin{proof}
By \cite[Theorem 4.2]{SW11}, there exists a complete metric space $(Y,\dd_Y)$ into which $X_i$ and $X$ embed isometrically such that, upon identifying these spaces with their images,
\[
\mathcal F_Y(T_i-T) \to 0.
\]
In particular, $T_i \rightharpoonup T$ in $Y$.

We claim that $\mu_i \rightharpoonup \mu$ in $Y$. Indeed, for every continuous function $\phi:Y\to[0,1]$, lower semicontinuity of the mass measures gives
\[
\int_Y \phi \, d\mu
\le \liminf_{i\to\infty}\int_Y \phi \, d\mu_i.
\]
Applying the same inequality to $1-\phi$ and using $\mu_i(Y)\to\mu(Y)$ yields
\[
\int_Y \phi \, d\mu \ge \limsup_{i\to\infty}\int_Y \phi \, d\mu_i,
\]
which proves the claim.

Fix $a > \diam X$ and let
\[
Z := \{u:X\to[0,a] \;| \;\Lip(u)\le 1\},
\]
equipped with the uniform distance. By the Arzel\`a--Ascoli theorem, $Z$ is compact.

Define $F:Y\to Z$ by
\[
F(y)(x) := \min\{a,\dd_Y(y,x)\}.
\]
It follows from the triangle inequality that $F$ is $1$-Lipschitz. Moreover, for every $x_1,x_2\in X$,
\begin{align*}
\dd_Z(F(x_1), F(x_2)) &= \sup_{x\in X} |\dd_Y(x_1, x) - \dd_Y(x_2,x)|\\
&= \dd_Y(x_1, x_2).
\end{align*}
Thus $F|_X$ is an isometric embedding.

Identifying $X$ with its image under $F$ and setting $F_i := F|_{X_i}$, the desired convergences follow from the weak continuity of pushforwards under a fixed Lipschitz map.
\end{proof}

\begin{Cor}\label{Cor: IF compactness regions}
Suppose that $(X_i,\dd_i,T_i)$ converges to $(X,\dd,T)$ in the volume-preserving intrinsic flat sense, with $X \neq \emptyset$. Let $E_i$ be integral regions of $T_i$ satisfying
\[
\sup_i P_{T_i}(E_i) < \infty.
\]
Let $Z$ and $F_i$ be as in Lemma~\ref{Lem: IF compact realization}.

Then, after passing to a subsequence, there exists an integral region $E$ of $T$ such that
\begin{align*}
F_{i\#} \|E_i\| &\rightharpoonup \|E\|,\\
F_{i\#} E_i &\rightharpoonup E,\\
F_{i\#} C_{E_i} &\rightharpoonup C_E,
\end{align*}
and
\[
P_T(E) \le \liminf_{i\to\infty} P_{T_i}(E_i).
\]
Moreover, if the sets $B_{E_i} = \spt C_{E_i}$ are nonempty, then, after passing to a further subsequence, there exists a compact set $K \subseteq Z$ such that
\[
F_i(B_{E_i}) \xrightarrow{\mathrm H} K, \quad B_E = \spt C_E \subseteq K,
\]
where $\xrightarrow{\mathrm H}$ denotes convergence in the Hausdorff distance.
\end{Cor}

\begin{proof}
The first assertions follow directly from Lemma~\ref{Lem: compactness integral regions} and
Lemma~\ref{Lem: IF compact realization}. The existence of a Hausdorff convergent subsequence follows from the compactness of $Z$ and the Blaschke selection theorem. Since
\[
\spt(F_{i\#} C_{E_i}) \subseteq F_i(B_{E_i}),
\]
the inclusion $B_E \subseteq K$ follows from the weak convergence of the boundary currents and the lower semicontinuity of their mass measures.
\end{proof}

\begin{Rem}\label{Rem: boundary support strict inclusion}
The inclusion $B_E \subseteq K$ may be strict, even when the underlying space is fixed. Indeed, consider the standard
flat torus $\mathbb T^n$ and the sequence of regions
\[
E_i := (0,1/i) \times \mathbb T^{n-1}, \quad i \ge 2.
\]
Then $\ind_{E_i} \to 0$ in $L^1$ and $C_{E_i} \rightharpoonup 0$, whereas
\[
B_{E_i} \xrightarrow{\mathrm H} \{0\} \times \mathbb T^{n-1}.
\]
This is a consequence of the cancellation of the two oppositely oriented boundary components in the limit.
\end{Rem}

\subsection{The degree of a map into the sphere}\label{Subsec: degrees of cycle}

Let $K$ be a compact metric space and let $C \in \mathbf I_m(K)$ be an integral $m$-cycle, where $m\ge 1$. Suppose that $D \subseteq K$ is clopen in $K$. Then $C\mrestr D$ is an integral $m$-cycle. Indeed, $\phi := \ind_{K\setminus D}$ is Lipschitz on $K$, since the two sets $D$ and $K\setminus D$ are compact and, when nonempty, at positive distance from one another. For almost every $t\in(0,1)$, the slicing theorem and \eqref{Eq: slice def} give
\[
C\mrestr D\in\mathbf I_m(K), \quad \partial(C\mrestr D) = \langle C,\phi,t\rangle = 0,
\]
where the last equality follows from
$\phi^{-1}(t) = \emptyset$.

\begin{Def}[Degree]\label{Def: current degree}
Let $C$, $K$, and $D$ be as above. For a Lipschitz map $G: D \to S^m$, we define the \emph{degree of $G$ with respect to $C$} to be the unique integer $\deg_{C,D}(G)$ satisfying
\begin{equation}\label{Eq: current degree}
G_\# (C \mrestr D) = \deg_{C,D}(G)\,[\![S^m]\!],
\end{equation}
where $S^m$ is the $m$-dimensional unit round sphere with its standard orientation.
\end{Def}

To see that the degree is well defined, we recall a special case of the constancy theorem. Let $S \in \mathbf I_m(S^m)$ satisfy $\partial S=0$. Let $\varphi:  U\to V \subseteq\R^m$ be an orientation-preserving bilipschitz coordinate chart, where $U \subset S^m$ is open and $V$ is an open ball. By \cite[Definition 4.2 and Theorem 4.5]{AK00}, there exists $\theta\in L^1(\R^m,\Z)$ vanishing outside of $V$ such that
\[
\varphi_\#(S\mrestr U)=[\![\theta]\!].
\]
Since $\partial S=0$, all distributional derivatives of $\theta$ vanish in $V$. Hence $\theta$ is constant almost everywhere on the coordinate ball. These constants agree on overlaps since the charts are oriented. By connectedness of $S^m$, we conclude that
\[
S = k[\![S^m]\!]
\]
for some $k \in \Z$. Since
\[
\partial G_\#(C \mrestr D) = G_\# \partial(C \mrestr D)=0,
\]
the above observation shows that $\deg_{C,D}(G)$ is well defined.

We conclude this subsection by establishing the following stability property of the degree.

\begin{Lem}[Persistence of the degree]\label{lem:degree}
Let $C_i, C\in\mathbf I_m(Z)$ be integral cycles in a complete metric space $Z$ such that
$C_i \rightharpoonup C$. Suppose that $K_i\subseteq Z$ are nonempty compact sets containing $\spt C_i$ and converging in Hausdorff distance to a compact set $K$. Then $\spt C\subseteq K$.

Let $D$ be a nonempty clopen subset of $K$ and let $\Phi:U\to S^m$ be a Lipschitz map defined on an open neighborhood $U$ of $D$ in $Z$. For every sufficiently small fixed $\delta>0$, the sets
\[
D_i := \{z\in K_i \; | \; \dd_Z(z,D) < \delta\}
\]
are clopen in $K_i$ for all sufficiently large $i$ and converge to $D$ in Hausdorff distance. Moreover,
\[
\deg_{C_i, D_i}(\Phi|_{D_i}) = \deg_{C, D}(\Phi|_D)
\]
for all sufficiently large $i$.
\end{Lem}

\begin{proof}
As in the proof of Corollary~\ref{Cor: IF compactness regions}, the inclusion $\spt C \subseteq K$ follows from the lower semicontinuity of the mass measures on open sets.

Since $D$ is compact and clopen in $K$, we may choose $\delta>0$ sufficiently small so that the closed $(3\delta)$-neighborhood of $D$ is contained in $U$ and disjoint from $K \setminus D$.

Set $r_i:=\dd_{\mathrm H}(K_i,K)$. For all sufficiently large $i$, we have $r_i<\delta$. Consequently, for every $z\in K_i$, either
\[
\dd_Z(z,D) \le r_i \quad\text{or}\quad \dd_Z(z,D)>2\delta.
\]
It follows that $D_i$ is clopen in $K_i$. Moreover, since every point of $D$ lies within distance $r_i$ of a point of $D_i$, we have
\[
\dd_{\mathrm H} (D_i,D) \le r_i \to 0.
\]

Let $\eta:Z\to[0,1]$ be a Lipschitz cutoff function satisfying
\[
\eta(z)=
\begin{cases}
1, & \dd_Z(z,D) \le \delta,\\
0, & \dd_Z(z,D) \ge 2\delta.
\end{cases}
\]
Then
\[
\eta|_K=\ind_D,\quad \eta|_{K_i}=\ind_{D_i}
\]
for all sufficiently large $i$.

Choose $u, \pi_1, \dots, \pi_m\in\Lip(S^m)$ such that
\[
[\![S^m]\!](u, \pi_1, \dots, \pi_m)=1.
\]
By McShane's extension theorem, extend $u \circ \Phi, \pi_1 \circ \Phi, \dots, \pi_m \circ \Phi$ from $U$ to bounded Lipschitz functions $v, \psi_1, \dots, \psi_m$ on $Z$.

By \eqref{Eq: current degree} and the weak convergence of $C_i$ to $C$, we obtain
\begin{align*}
\deg_{C_i,D_i}(\Phi|_{D_i}) &= C_i(\eta v,\psi_1,\dots,\psi_m)\\
&\rightarrow C(\eta v, \psi_1, \dots, \psi_m) = \deg_{C,D}(\Phi|_D).
\end{align*}
Since the degrees are integers, they must eventually be equal.
\end{proof}

\section{Smooth characterization}\label{Sec: smooth char}

In this section, we will prove a characterization of scalar curvature lower bounds for Riemannian manifolds. This will serve as a motivation for our definition. For simplicity, we will keep all objects under consideration smooth. 

Let $(M^n,g)$ be a closed, connected Riemannian manifold with dimension $n \ge 3$. We write $\mathrm{Rm}_g$, $\Ric_g$ and $R_g$ for the Riemannian, Ricci, and scalar curvatures respectively. 

Let $\Sigma^{n-1}$ be a closed and oriented Riemannian manifold of dimension $n-1$. For a smooth map $G: \Sigma^{n-1} \to S^{n-1}$, where $S^{n-1}$ is the round unit sphere, we define
\[
\|dG\|_{\tr} := \tr \sqrt{(dG)^*(dG)}.
\]  
The following characterization of a scalar curvature lower bound is motivated by Gromov's $\mu$-bubble method \cite[Section 5.1]{G23} and a recent spectral comparison theorem of Liu \cite[Lemma 4.1]{L26}, which builds on the work of Wang, Wang, Xie, and Zhu \cite{WWXZ}.  

\begin{Thm}\label{Thm: smooth char}
Let $\kappa \in \R$. The following conditions are equivalent.
\begin{enumerate}
    \item[$(i)$] $R_g \ge \kappa$.
    \item[$(ii)$] For every $h \in C^\infty(M)$, every orientable connected component $\Gamma$ of a smooth minimizing boundary $\Sigma = \partial E$ for $\mathcal A_h$, and every smooth $G: \Gamma \to S^{n-1}$ of nonzero degree, there exists $z \in \Gamma$ such that
    \begin{equation}\label{Eq: smooth char}
    Q_h(z) :=\kappa + \frac{n}{n-1} h(z)^2 - 2|\nabla^M h(z)| \le \frac{n-2}{n-1} \|dG\|_{\tr}^2(z) =: \mathcal E_{\tr}(G)(z).
    \end{equation}
\end{enumerate}
\end{Thm}

\begin{proof}
We first prove that $(i)$ implies $(ii)$. Assume $R_g \ge \kappa$. Let $h \in C^\infty(M)$ and assume that there exists a smooth minimizing boundary $\Sigma = \partial E$ for $\mathcal A_h$. By Lemma~\ref{Lem: Ah spectral}, we have $R_\Sigma \ge Q_h$ in a spectral sense, i.e.,
\begin{equation}\label{Eq: spec ineq}
\int_\Sigma \big(2|\nabla^\Sigma u|^2 + R_\Sigma u^2\big) \, dA \ge \int_\Sigma Q_h u^2 \, dA
\end{equation}
for every $u \in C^\infty(\Sigma)$.

Let $\Gamma$ be an orientable component of $\Sigma$ and let $G: \Gamma \to S^{n-1}$ be a smooth map of nonzero degree. Suppose that \eqref{Eq: smooth char} fails. It then follows by compactness that, for some $\delta > 0$,
\[
Q_h \ge \mathcal E_{\tr}(G) + \delta 
\]
on $\Gamma$. For $n \ge 4$, this contradicts a recent result of Liu \cite[Lemma 4.1]{L26}.

For $n = 3$, we have
\[
\mathcal E_{\mathrm{tr}}(G) = \frac{1}{2}(\sigma_1 + \sigma_2)^2 \ge 2\sigma_1\sigma_2 = 2|\operatorname{J}_G|,
\]
where $\sigma_1, \sigma_2$ are the singular values of $dG$ and $\operatorname{J}_G$ is the Jacobian. Substituting $u = \mathbf 1_\Gamma$ in \eqref{Eq: spec ineq} and applying Gauss--Bonnet, we obtain
\[
\int_{\Gamma} Q_h \, dA \le \int_\Gamma R_\Sigma \, dA = 4\pi \chi(\Gamma) \le 8\pi.
\]
On the other hand, by the degree formula,
\[
\int_{\Gamma} \mathcal E_{\tr }(G) \, dA \ge 2 \int_{\Gamma} |\operatorname{J}_G|\, dA \ge 8 \pi |\deg(G)| \ge 8\pi.
\]
These two inequalities together again contradict the assumed failure of \eqref{Eq: smooth char}. This finishes the proof of the first direction.

We now prove that $(ii)$ implies $(i)$. The idea is to fix $x \in M$ and construct, for all sufficiently small $r > 0$,
\begin{enumerate}
    \item a function $h_r \in C^\infty(M)$ for which $B_r(x)$ is the unique minimizer of $\mathcal A_{h_r}$;
    \item a degree-one map $G_r: \partial B_r(x) \to S^{n-1}$ satisfying
        \[
        Q_{h_r} - \mathcal E_{\tr}(G_r) = \kappa - R_g(x) + O(r)
        \]
        uniformly on $\partial B_r(x).$
\end{enumerate}

Let $x \in M$ and let $S_x M \subset T_x M$ denote the unit tangent sphere at $x$. For $r > 0$ sufficiently small, set
\[
B_r = B_r(x), \quad \Sigma_r = \partial B_r(x),
\]
and consider the diffeomorphism
\[
p_r: S_xM \to \Sigma_r, \quad p_r(v) = \exp_x(rv). 
\]

We first construct $h_r$ as in (1). Let $\rho = \dd_g(x, \cdot)$ and set $s = \rho -r $. Choose a smooth cutoff function $0 \le \eta \le 1 $ supported in a small annular neighborhood of $\Sigma_r$ on which $\rho$ is smooth, with $\eta \equiv 1$ near $\Sigma_r$. Set
\[
Z := \eta \nabla^M \rho,
\]
extended by zero to all of $M$ outside of the annular neighborhood. Fix $a \in C^\infty(M)$ such that the following hold:
\begin{enumerate}
    \item[(a)] $a = -s^3$ near $\Sigma_r$;
    \item[(b)] $a > 0$ in $B_r$;
    \item[(c)] $a < 0$ in $M \setminus \overline{B}_r$,
\end{enumerate}
and set
\begin{equation}\label{Eq: hr def}
h_r := a+ \operatorname{div}_M Z.
\end{equation}

For every set $F$ of finite perimeter, the Gauss--Green formula gives
\begin{equation*}
\mathcal A_{h_r}(F) \ge - \int_F a\, d\V_g = \mathcal A_{h_r}(B_r) + \int_{F \triangle B_r} |a| \, d\V_g,
\end{equation*}
where we used that $Z$ agrees with the outward unit normal along $\Sigma_r$. 

Denote by $H_r$ the mean curvature of $\Sigma_r$ with respect to the outward unit normal $\nu$. By construction, along $\Sigma_r$ we have
\[
h_r = H_r, \quad \partial_\nu h_r = \partial_r H_r,
\]
where the radial derivative is taken along radial geodesics. 

Denote by $\operatorname{J}_{p_r}(v)$ the Jacobian of the map $p_r: S_xM \to \Sigma_r$ at $v \in S_xM$. It follows by a Taylor expansion of the exponential map that
\[
\operatorname{J}_{p_r}(v) = r^{n-1}\bigg( 1 - \frac{r^2}{6} \Ric_g(v,v) + O(r^3)\bigg)
\]
and
\[
H_r(p_r(v)) = \partial_r \log \operatorname{J}_{p_r}(v) = \frac{n-1}{r}-\frac{r}{3}\Ric_g(v,v)+O(r^2),
\]
uniformly in $v$, with differentiable remainders. In particular,
\[
\partial_\nu h_r = -\frac{n-1}{r^2} - \frac{1}{3} \Ric_g(v,v) + O(r), \quad |\nabla^{\Sigma_r} h_r| = O(1).
\]
Since $\partial_\nu h_r < 0$ for sufficiently small $r$, we obtain
\[
|\nabla^M h_r| = \sqrt{(\partial_\nu h_r)^2 + |\nabla^{\Sigma_r} h_r|^2} = - \partial_\nu h_r + O(r^2).  
\]
Substituting these expansions into the definition of $Q_{h_r}$ in \eqref{Eq: smooth char}, we obtain
\begin{equation}\label{Eq: Qh expansion}
Q_{h_r}(p_r(v)) = \frac{(n-1)(n-2)}{r^2} + \kappa - \frac{2(n+1)}{3} \Ric_g(v,v)+ O (r).
\end{equation}

Let $S = ((\Ric_g)_x)^\sharp$ be the self-adjoint endomorphism of $T_x M$ associated with the Ricci tensor at $x$, and set
\[
A_r := I + \frac{r^2}{2(n-2)}S.
\]
For sufficiently small $r > 0$, $A_r$ is positive definite. Hence the map $F_r : S_xM \to S_xM$ defined by 
\[
F_r(v) := \frac{A_r v}{|A_r v|}
\]
is well-defined and homotopic to the identity. Therefore,
\[
G_r := F_r \circ p_r^{-1}
\]
has degree one. See Remark~\ref{Rem: why Gr} for a discussion of the reason behind this choice of $G_r$ instead of the more natural $p_r^{-1}$. 

A direct computation gives, for the Jacobian of $F_r$,
\[
\operatorname{J}_{F_r}(v) =\frac{\det A_r}{|A_rv|^n}  =1 + \frac{r^2}{2(n-2)} \big(R_g(x)- n\Ric_g(v, v)\big) + O(r^4).
\]

It follows that
\begin{align*}
r^{n-1} \operatorname{J}_{G_r}(p_r(v)) &= r^{n-1} \frac{\operatorname{J}_{F_r}(v)}{\operatorname{J}_{p_r}(v)}\\
&=1+r^2\bigg( \frac{\Ric_g(v, v)}{6} + \frac{R_g(x) - n\Ric_g(v,v )}{2 (n-2)}\bigg) + O(r^3).
\end{align*}

Let $\sigma_1,\ldots,\sigma_{n-1}$ denote the singular values of $dG_r$ at $p_r(v)$. Since $r\sigma_i = 1 + O(r^2)$ for every $i$, we have
\begin{align*}
r^{n-1}\operatorname{J}_{G_r}
& = \prod_{i=1}^{n-1} r\sigma_i\\
& = 1 + \sum_{i=1}^{n-1}(r\sigma_i-1) + O(r^4)\\
& = r\|dG_r\|_{\tr} - (n-2) + O(r^4).
\end{align*}
Therefore,
\[
\|dG_r\|_{\tr} =\frac{n-1}{r} + r\bigg(\frac{\Ric_g(v,v)}{6} + \frac{R_g(x) - n\Ric_{g}(v, v)}{2(n-2)} \bigg)+O(r^2).
\]
Squaring and multiplying by $(n-2)/(n-1)$, we obtain
\begin{equation}\label{Eq: trace energy expansion}
\mathcal E_{\tr}(G_r)(p_r(v)) =\frac{(n-1) (n-2)}{r^2} + R_g(x) - \frac{2(n+1)}{3}\Ric_g(v,v)+O(r).
\end{equation}

Subtracting \eqref{Eq: trace energy expansion} from \eqref{Eq: Qh expansion}, we conclude that
\[
Q_{h_r}(p_r(v))-\mathcal E_{\tr}(G_r)(p_r(v)) = \kappa - R_g(x) +O(r)
\]
uniformly for $v\in S_xM$.

By $(ii)$, for every sufficiently small $r>0$ there exists $v_r \in S_xM$ such that
\[
Q_{h_r}(p_r(v_r)) \le \mathcal E_{\tr}(G_r)(p_r(v_r)).
\]
Hence
\[
\kappa - R_g(x)\le O(r).
\]
Letting $r\to0$, we obtain $R_g(x) \ge \kappa$. Since $x \in M$ was arbitrary, this proves $(i)$.
\end{proof}

\begin{Rem}\label{Rem: why Gr}
It might seem that $p_r^{-1}$ is a more natural choice for $G_r$ in the above proof. With this choice, a calculation shows that, at the point $p_r(v)$,
\[
Q_{h_r} - \mathcal E_{\tr}(G_r) = \kappa - n\Ric_g(v,v) + O(r).
\]
However, $(ii)$ only gives us one point where this quantity is nonpositive. In particular,  we only obtain $\kappa \le n \Ric_g(v,v) + O(r)$ for some $v$ instead of the desired $\kappa \le R_g(x) + O(r)$. The map $F_r$ corrects this by moving points slightly towards the directions with larger Ricci curvature, thereby replacing $n\Ric_g(v,v)$ by its average over $S_xM$, which is $R_g(x)$.
\end{Rem}

\subsection{An attempt at a metric definition}\label{Subsec: attempt}

Given the smooth characterization obtained in Theorem~\ref{Thm: smooth char}, it is tempting to define lower scalar curvature bounds on a closed integral current space by simply replacing the quantities appearing in \eqref{Eq: smooth char} with their metric counterparts. 

More precisely, let $(X, \dd, T)$ be an $n$-dimensional closed integral current space ($n \ge 3$) and let $\kappa \in \R$. We could say that $(X, \dd, T)$ has scalar curvature bounded below by $\kappa$ if, for every $h \in \Lip(X)$, there exists a minimizer $E$ of $\mathcal A_h^T$ with the following property. For every clopen subset $D \subseteq B_E$ and every Lipschitz map $G: D\to S^{n-1}$ with $\deg_{C_E,D}(G) \neq 0$, there exists $z\in D$ such that
\begin{equation}\label{Eq: canonical comparison}
\kappa + \frac{n}{n-1}h(z)^2 - 2\lip_a h(z) \le \frac{n-2}{n-1}\tau_G(z)^2.
\end{equation}
Here we use the notation of Section~\ref{Sec: prelim}. In particular, $C_E = \partial E$, $B_E = \spt C_E$, $\mathcal A_h^T$ is as in \eqref{Eq: ATh current}, $\lip_a h$ is the asymptotic Lipschitz constant in Definition~\ref{Def: asymp lip con} with respect to $\dd$, and $\tau_G$ is the metric trace norm in Definition~\ref{Def: metric trace}. 

It is likely that one can extend the arguments of Theorem~\ref{Thm: smooth char} to prove that a closed, connected, and oriented Riemannian manifold $(M^n, g)$ satisfies $R_g \ge \kappa$ if and only if the above characterization holds for $(M, \dd_g)$ equipped with its fundamental current $[\![M]\!]$. However, as we will see in the next example, it is possible to construct a sequence of smooth manifolds with a uniform scalar curvature lower bound whose volume-preserving intrinsic flat limit does not satisfy the above definition for any $\kappa \in \R$. In particular, the above definition cannot both be compatible with the smooth notion and be stable under volume-preserving intrinsic flat convergence. This rules it out as a candidate for a \emph{good} definition. 

The key idea of the construction is as follows. Let $(M, g_0)$ be a closed manifold with scalar curvature bounded from below by $\kappa$, and let $(M, \dd)$ be a metric space which is locally isometric to $(M, \dd_{g_0})$, except on a prescribed hypersurface $\Sigma$ where the distance is shortened. By the construction of \cite{KX25} (see also \cite[Section 9]{LNN23} for related examples in dimensions $n \ge 4$), it is generally possible to obtain such a metric space $(M, \dd)$ as the volume-preserving intrinsic flat limit of a sequence $(M, g_i)$ by perturbing $g_0$ near $\Sigma$ while maintaining a scalar curvature lower bound slightly worse than $\kappa$. On $(M, \dd)$, the smaller area of $\Sigma$ can then give rise to artificial minimizers of $A^T_h$ which neither minimize $\mathcal A_h$ with respect to $g_0$ nor arise as limits of minimizers with respect to $g_i$.  In particular, the smooth characterization of scalar curvature bounded from below for $g_0$ (and for $g_i$) need not give us any information about such a minimizer. 

\begin{Exa}\label{Exa: def 1 no stab}
Let $M = (\R / \Z)^3$ be the three-torus equipped with the standard flat product metric $g_0$, where each circle has circumference one. Write $t$ for the coordinate of the last factor and set
\[
\Sigma = \mathbb T^2 \times \{0\}.
\]
Denote by $\dd_0$ and $\dd_\Sigma$ the distances on $M$ and $\Sigma$ respectively. Fix $\alpha \in (0,1)$ and let $\dd_\alpha$ be the length metric obtained by charging $\alpha$ times the usual length along $\Sigma$ and the usual length elsewhere. More precisely,
\[
\dd_\alpha(x,y) = \min\bigg\{\dd_0(x,y), \inf_{p,q \in \Sigma} \big(\dd_0(x,p)+ \alpha \dd_\Sigma(p,q) + \dd_0(q,y)\big)\bigg\}.
\]

Let $T$ be the pushforward of the fundamental current of $(M, g_0)$ under the identity map into $(M, \dd_\alpha)$. Since this map is a local isometry away from $\Sigma$ and $\Sigma$ has zero volume, we have $\| T \| = \Vol_{g_0}$. 

We use the construction of \cite[Section 5.2]{KX25}. Let $\veps_i \downarrow 0$ and choose a finite $\veps_i$-net of rational points in $\Sigma$. For each pair of distinct points in this net, extend a minimizing segment joining them to a closed geodesic in $\Sigma$. Enumerate these closed geodesics between each pair by $\gamma_1, \dots , \gamma_N$. Choose distinct numbers 
\[
t_1, \dots, t_N \in (-\veps_i/2, \veps_i/2).
\]
We replace each closed geodesic 
\[
\gamma_j(s) = (x_j(s), y_j(s), 0)
\]
by its translation to the level set $t = t_j$, 
\[
\tilde\gamma_j(s) = (x_j(s), y_j(s), t_j).
\]
Then the curves $\tilde \gamma_j$ are pairwise disjoint. Applying \cite[Theorem 2.4]{KX25} to each $\tilde \gamma_j$ with $v_0 = \log \alpha$, we obtain smooth metrics $g_i$ satisfying
\begin{equation}\label{Eq: KX metric estimate}
R_{g_i} \ge - \frac{1}{i}, \quad \alpha^2 g_0 \le g_i \le \alpha^{-2}g_0
\end{equation}
which contract lengths along the chosen geodesics by a factor of $\alpha$ and agree with $g_0$ outside a union of disjoint tubes $U_i$. Moreover, the radius of each tube may be made arbitrarily small, so that
\begin{equation}\label{Eq: tube vol estimate}
\Vol_{g_0}(U_i) + \HH^2_{g_0}(\partial U_i) \to 0. 
\end{equation}
It is not difficult to check from the stated properties of this construction that $\dd_{g_i} \to \dd_\alpha$ uniformly. 

We now claim that
\[
(M, \dd_{g_i}, [\![M]\!]) \xrightarrow{\VF} (M, \dd_{\alpha}, T), 
\]
where $\xrightarrow{\VF}$ denotes volume-preserving intrinsic flat convergence. To see this, consider the isometric embeddings $\varphi_i(x) = \dd_{g_i}(x, \cdot)$ and $\varphi_\infty(x) = \dd_{\alpha}(x, \cdot)$ into $C(M)$ equipped with the sup norm. Set $\delta_i := \| \dd_{g_i} - \dd_\alpha\|_\infty$. By the uniform bilipschitz bounds, the linear homotopy between these embeddings on $[0, \delta_i] \times (M, g_0)$ is uniformly Lipschitz. Pushing forward the fundamental current of $[0, \delta_i] \times (M, g_0)$ under this linear homotopy yields a filling of mass at most $C(\alpha)\delta_i \to 0$. Combining \eqref{Eq: tube vol estimate} with the fact that the metrics $g_i$ and $g_0$ agree outside of $U_i$ and are uniformly comparable in $U_i$, we see that $\|[\![M]\!]\|(M) \to \|T\|(M)$.

Finally, we show that $(M, \dd_{\alpha}, T)$ does not satisfy the proposed definition. The key observation is that the integral regions of $T$ are precisely the sets of finite perimeter with respect to $g_0$, and the perimeter of integral regions as determined by $T$ (see Definition~\ref{Def: integral region}) is given by
\[
P_T(F) = |D \chi_F|_{g_0}(M \setminus \Sigma) + \alpha^2|D \chi_F|_{g_0}(\Sigma). 
\]

Consider the region $E = \{0 < t < 1/2\}$. Given any $H > 0$, choose a smooth function $v$  of period $1$ satisfying
\[
|v| \le 1, \quad v(t) = -\alpha^2 + Ht \;\; \text{near $0$}, \quad v(1/2) = 1
\]
and set
\[
h(t) = v'(t) + \veps \sin^3(2\pi t), \quad \veps >0.
\]
Applying the divergence theorem to $v(t) \partial_t$ gives (recall that $\mu = \|T\|$)
\[
\int_F v'(t) \, d\mu \le P_T(F)
\]
for every integral region $F$, with equality for $F = E$. Since $\sin^3(2 \pi t)$ is  positive exactly on $E$, we have
\[
\mathcal A_h^T (F) - \mathcal A_h^T (E) \ge \veps \int_{F \triangle E} |\sin^3(2 \pi t)|\, d\mu.
\]
Therefore, $E$ is the unique minimizer of $\mathcal A_h^T$.

Clearly, $B_E = \spt(\partial (T \mrestr E))$ has exactly two connected components $\Sigma = \{t = 0\}$ and $\{t = 1/2\}$. By construction, on $\Sigma$ we have
\[
h = H, \quad \lip_a h =0. 
\]
For a smooth degree-one map $G: \Sigma \to S^2$, the proposed definition of scalar curvature $\ge \kappa$ would require some $z \in \Sigma$ satisfying 
\[
\kappa + \frac{3}{2} H^2 \le \frac{1}{2} \tau_G(z)^2 \le \frac{1}{2} \sup_\Sigma \tau_G^2.
\]
Since $G$ is independent of $H$, this is impossible for sufficiently large $H$. Thus $(M, \dd_\alpha, T)$ does not satisfy the proposed definition for any $\kappa \in \R$, but is the volume-preserving intrinsic flat limit of a sequence of manifolds with uniform lower scalar curvature bounds. 

Finally, as we will see in Example~\ref{Exa: revisited}, if $v > -1$ and $\veps$ is sufficiently small, then $E$ is neither a minimizer of $\mathcal A_h$ on $(M, g_0)$ nor an $L^1$-limit of minimizers of $\mathcal A_h$ on $(M,g_i)$.
\end{Exa}

\section{Smooth characterization with the minimal profile}\label{Sec: profile}

Example~\ref{Exa: def 1 no stab} shows that the comparison in Theorem~\ref{Thm: smooth char} does not in general pass to intrinsic flat limits. There are two issues. The first is that the perimeter may drop in the limit, so that a limit of minimizers need not be a minimizer. This has to be taken into account in the definition on closed integral current spaces if we are looking for a stable definition, but it plays no role on a fixed Riemannian manifold. The second is that parts of the minimizing boundaries of small area, for example thin tubes, may disappear in the limit. A uniform isoperimetric inequality would exclude this, but we do not want to assume one for a general theory. A map to the sphere defined on the limit then only induces maps defined away from these parts. 

In this section, we deal with the second issue on smooth manifolds. We allow maps that are defined only on a part of the minimizing boundary, and we assign a cost to cutting off the rest. We then show that an analogue of Theorem~\ref{Thm: smooth char} remains true up to an error which depends only on the cost and on $n$, and which vanishes when the cost is zero. The best possible error is a canonical function $\omega_n$, which we call the minimal profile. This function will enter our definition in Section~\ref{Sec: definition}. 

\subsection{Tests, costs, and the minimal profile}\label{Subsec: tests}

Throughout this section, $(M^n, g)$ denotes a closed, connected, and oriented Riemannian manifold of dimension $n \ge 3$, and we set
\[
m := n-1.
\]
We equip $M$ with the distance $\dd_g$ and the fundamental current $T:=[\![M]\!]$, and use the notations of Subsection~\ref{Subsec: integral region}. In particular,
\[
C_E = \partial (T \mrestr E) \quad \text{and} \quad B_E = \spt C_E
\]
for an integral region $E \subset M$ of $T$. Recall that by Remark~\ref{Rem: smooth functional}, integral regions are exactly sets of finite perimeter on $M$ in the classical sense and $\mathcal A_h^T = \mathcal A_h$.

Let $h \in C^\infty(M)$ and let $E$ be a minimizer of $\mathcal A_h$. By the regularity theory for minimizers of $\mathcal A_h$ (Theorem~\ref{Thm: Ah min reg 37}), there is a closed set $\mathcal S_E \subset B_E = \partial E$ of Hausdorff dimension at most $n-8$, which is empty if $n \le 7$, such that
\[
\Sigma_E := B_E \setminus \mathcal S_E
\]
is a smooth embedded hypersurface. We choose $\mathcal S_E$ as small as possible, i.e., it is exactly the set of all points near which $B_E$ is not a smooth embedded hypersurface. We call $\mathcal S_E$ the \emph{singular set} and $\Sigma_E$ the \emph{regular part} of $B_E$, and we will use the same terms for minimizers of other functionals. We orient $\Sigma_E$ by the outward unit normal $\nu$ of $E$. Then $\|C_E\| = \HH^m \mrestr B_E$, and $H = h$ on $\Sigma_E$ by \eqref{Eq: Ah first var}.

\begin{Def}[Test]\label{Def: test}
Let $h \in C^\infty(M)$ and let $E$ be a minimizer of $\mathcal A_h$. A \emph{test} for $E$ is a triple $(\eta,G,\Lambda)$ consisting of
\begin{enumerate}
    \item[$(i)$] a function $\eta \in \Lip(M)$ with $0 \le \eta \le 1$,
    \item[$(ii)$] a Lipschitz map $G: D_\eta \to S^m$ on the set $D_\eta := B_E \cap \{\eta>0\}$,
    \item[$(iii)$] a number $\Lambda > 0$ such that $\tau_G \le \Lambda$ on $D_\eta$,
\end{enumerate}
such that $|\deg_{E,\eta}(G)| > \frac{1}{2}$, where
\begin{equation}\label{Eq: cutoff degree}
\deg_{E,\eta}(G) := \frac{1}{|S^m|} \int_{\Sigma_E \cap \{\eta > 0\}} \eta \, G^*(\vol_{S^m}).
\end{equation}
Here, $\vol_{S^m}$ denotes the volume form of $S^m$, and $G^*$ denotes the pullback under $G$, which is defined almost everywhere on $\Sigma_E \cap \{\eta > 0\}$ by Rademacher's theorem. 
\end{Def}

The definition of a test is designed to deal with the second issue described at the beginning of this section. The function $\eta$ allows us to cut off parts of the minimizing boundary, so that the map $G$ only has to be defined on what remains. For example, we can cut off a thin tube that may disappear in a limit by letting $\eta$ go from $1$ to $0$ inside the tube, near its ends.

If $B_E$ is smooth and $\eta$ is the indicator function of a union of components of $B_E$, then $\deg_{E,\eta}(G)$ is the usual degree. In general, $\deg_{E,\eta}(G)$ is a real number. The constant $\tfrac{1}{2}$ only serves to separate degree zero from nonzero degree. In particular, whenever the degree is integer-valued, the condition is equivalent to requiring that the degree is nonzero. 

\begin{Def}[Cost and defect]\label{Def: cost}
Let $(\eta,G,\Lambda)$ be a test for $E$ and set $U_\eta := B_E \cap \{0<\eta<1\}$. The \emph{cost} of the test is defined by
\begin{equation}\label{Eq: cost}
\cost_E(\eta,\Lambda) := \Lambda^{-(n+1)} \inf_\psi \int_{U_\eta} \big( \psi^{2n} + (\lip_a \log \psi)^{2n} \big) \, d\|C_E\|,
\end{equation}
where the infimum is taken over all $\psi \in \Lip(M)$ with $\psi \ge \max\{\Lambda, \lip_a \eta\}$ on $M$. For $\kappa \in \R$, the \emph{defect} of the test is defined by
\begin{equation}\label{Eq: defect}
\cD_{h,\kappa}(\eta,\Lambda) := \bigg( \Lambda^{-2} \inf_{D_\eta} Q_{h,\kappa} - \frac{n-2}{n-1} \bigg)^+, \quad Q_{h,\kappa} := \kappa + \frac{n}{n-1}h^2 - 2|\nabla^M h|.
\end{equation}
\end{Def}

One should think of $\psi$ as a regularized upper bound for $\max\{\Lambda, \lip_a \eta\}$. This is needed since $\lip_a \eta$ is in general only upper semicontinuous, whereas our proof of stability requires control on how fast $\psi$ varies. 

We will provide some motivation for the definition of cost \eqref{Eq: cost} after Theorem~\ref{Thm: smooth profile}, see Remark~\ref{Rem: cost motivation}. For now, one should think of the cost as a quantity which describes how far we are from cutting off only a clopen subset of $B_E$. Indeed, since $\psi \ge \Lambda,$ we have
\[
\cost_E(\eta, \Lambda) \ge \Lambda^{n-1}\|C_E\|(U_\eta).
\]
As $U_\eta$ is open in $B_E = \spt C_E$, the cost is zero if and only if $U_\eta = \emptyset$, i.e., $\eta$ only takes values $0$ and $1$ on $B_E$. In this case, $D_\eta$ is a clopen subset of $B_E$. In particular, this includes the situation of  Theorem~\ref{Thm: smooth char}, where $G$ is defined on a connected component of a minimizing boundary. 

\begin{Def}[Minimal profile]\label{Def: profile}
For $s \ge 0$, let $\bar\omega_n(s)$ be the supremum of $\cD_{h,\kappa}(\eta,\Lambda)$ over all $\kappa \in \R$, all closed, connected and oriented Riemannian manifolds $(M^n,g)$ with $R_g \ge \kappa$, all $h \in C^\infty(M)$, all minimizers $E$ of $\mathcal A_h$ and all tests $(\eta,G,\Lambda)$ for $E$ with $\cost_E(\eta,\Lambda) \le s$. The \emph{minimal profile} is the function $\omega_n: [0,\infty) \to [0,\infty]$ defined by
\begin{equation}\label{Eq: profile}
\omega_n(t) := \lim_{s \downarrow t} \bar\omega_n(s).
\end{equation}
\end{Def}

The main result of this section is the following characterization.

\begin{Thm}[Smooth characterization with the minimal profile]\label{Thm: smooth profile}
Let $n \ge 3$.
\begin{enumerate}
    \item[$(a)$] The minimal profile $\omega_n$ is nondecreasing and right-continuous, and $\omega_n(0) = 0$.
    \item[$(b)$] Let $\kappa \in \R$ and let $(M^n,g)$ be a closed, connected and oriented Riemannian manifold. The following conditions are equivalent.
    \begin{enumerate}
        \item[$(i)$] $R_g \ge \kappa$.
        \item[$(ii)$] For every $h \in C^\infty(M)$, every minimizer $E$ of $\mathcal A_h$ and every test $(\eta,G,\Lambda)$ for $E$, we have
        \begin{equation}\label{Eq: profile comparison}
        \inf_{D_\eta} Q_{h,\kappa} \le \bigg( \frac{n-2}{n-1} + \omega_n\big(\cost_E(\eta,\Lambda)\big) \bigg) \Lambda^2.
        \end{equation}
    \end{enumerate}
    \item[$(c)$] Let $\omega: [0,\infty) \to [0,\infty]$ be a nondecreasing and right-continuous function such that the implication $(i) \Rightarrow (ii)$ holds with $\omega$ in place of $\omega_n$ for every $\kappa \in \R$ and every $(M^n,g)$ as in $(b)$. Then $\omega \ge \omega_n$.
\end{enumerate}
\end{Thm}

Most of the theorem follows directly from the definition of $\omega_n$. The implication $(ii) \Rightarrow (i)$ is proved similarly to Theorem~\ref{Thm: smooth char}, and the main content of the theorem is that $\omega_n(0) = 0$. Indeed, if the cost is zero, then $\eta$ takes only the values $0$ and $1$ on $B_E$. Therefore, $D_\eta$ is a clopen subset of $B_E$ and hence compact, so the infimum is attained at some $z \in D_\eta$. Inequality \eqref{Eq: profile comparison} then says that 
\[
Q_{h,\kappa}(z) \le \bigg(\frac{n-2}{n-1}+\omega_n(0)\bigg)\Lambda^2.
\]
This is a version of the comparison from Theorem~\ref{Thm: smooth char}, with an extra $\omega_n(0)$ and with $\|dG\|_{\tr}(z)$ replaced by the upper bound $\Lambda$. Thus we only recover the expected comparison which detects scalar curvature if $\omega_n(0) = 0$.

\begin{Rem}\label{Rem: cost motivation}
We give some motivations for the cost in Definition~\ref{Def: cost}. Suppose that $B_E$ is smooth and consists of a large body $B$ with a thin tube attached at both ends, and that we only have a map to the sphere, with trace norm at most $\Lambda$, on $B$ and near the ends of the tube. Let $\ell \le 1/\Lambda$, and choose $\eta$ which is equal to $1$ on $B$, goes from $1$ to $0$ on a piece of length $\ell$ at each end of the tube, and is equal to $0$ on the rest of the tube. We can arrange that $\lip_a \eta \le 1/\ell$. Let $a$ be the total area of the two pieces. 

Taking $\psi \equiv 1/\ell$ in \eqref{Eq: cost}, we obtain
\begin{equation}\label{Eq: simple cost}
\cost_E(\eta,\Lambda) \le \Lambda^{-(n+1)} \ell^{-2n}a = \frac{a}{\ell^{n-1}}\bigg( \frac{1}{\Lambda\ell} \bigg)^{n+1}.
\end{equation}
The first factor is small if the tube is thin compared to the length $\ell$ on which $\eta$ transitions from $1$ to $0$, i.e., if $a$ is small compared to $\ell^{n-1}$. The second factor is large if $\ell$ is much smaller than $1/\Lambda$. In general, we allow $\psi$ to vary, since the transition may have to happen on different scales in different places, and the second term in \eqref{Eq: cost} ensures that $\psi$ does not change too fast. 

We give two reasons for why the first factor in \eqref{Eq: simple cost} should behave in the way we described above. First, it is important for stability purposes that the cost is small if we only cut off parts that may disappear in a limit. To see this, consider a sequence of minimizers $E_i$ as in the example at the beginning of the remark, in closed Riemannian manifolds $(M_i, g_i)$ with $R_{g_i} \ge \kappa$. Suppose that the tubes become thinner and thinner, so that only the body $B$ remains in the limit, which we assume to be smooth for simplicity. Let $G: B \to S^{n-1}$ be a map of nonzero degree with $\|dG\|_{\tr} \le \Lambda$, i.e., $(1, G, \Lambda)$ is a test with zero cost in the limit. 

We can transfer this test to $M_i$ as follows. Let $\Lambda' > \Lambda$. If $\ell$ is sufficiently small, then by extending $G$ to a neighborhood of $B$, we obtain for all large $i$ a map $G_i$ with $\|dG_i\|_{\tr} \le \Lambda'$, which is defined on the body $B_i$ of $B_{E_i}$ and on the pieces of length $\ell$ at the ends of its tube. With $\eta_i$ as at the beginning of this remark, $(\eta_i, G_i, \Lambda')$ is a test for $E_i$. Since $\ell$ and $\Lambda'$ do not depend on $i$ and the total area $a_i$ of the pieces goes to zero, we have
\[
\cost_{E_i}(\eta_i, \Lambda') \le (\Lambda')^{-(n+1)}\ell^{-2n}a_i \to 0,
\]
and hence $\omega_n(\cost_{E_i}(\eta_i, \Lambda')) \to 0$ by part $(a)$ of Theorem~\ref{Thm: smooth profile}. Letting $i \to \infty$ in the comparison \eqref{Eq: profile comparison} for these tests, and then $\ell \to 0$ and $\Lambda' \to \Lambda$, we obtain the comparison for $(1, G, \Lambda)$ without an error. This is made precise in the proof of Proposition~\ref{Pro: limit gen min}.

Second, the cost has to separate the situation above from situations where the comparison \emph{does} fail by a definite amount, so that a small cost implies a small defect, i.e., $\omega_n(0) = 0$ with right continuity. The smallness of $a$ relative to $\ell$ is not enough for this, as the following example for $n = 3$ shows. Take a fine triangulation of the round sphere $S^2$ by geodesic triangles, and replace each triangle by the geodesic triangle with the same side lengths in the sphere of curvature $K > 1$. This gives a surface that is almost isometric (i.e., $(1+\delta)$-bilipschitz, as long as the sides of the triangles is sufficiently small depending on $K$ and $\delta$) to $S^2$, but has curvature $K$ away from vertices. By the Gauss--Bonnet theorem, it must have a lot of negative curvature at the vertices. We smooth the surface in a disk of radius $\ell$ around the vertices, so that the negative curvature of the vertices is distributed on these disks. It can be checked that the resulting surface is a component of $B_E$ for a minimizer $E$ in a closed $3$-manifold with $R_g \ge \kappa$, where $Q_{h, \kappa}$ is close to $2K$ away from the discs.

Let $G$ be the almost isometric map from this surface to $S^2$. Choose $\eta$ which is equal to $0$ on the discs and on the other components of $B_E$, goes from $0$ to $1$ on an annulus of width $\ell$ around each disc, and is equal to $1$ on the rest of the surface. Let $a$ be the total area of the annuli. Since the number of discs is fixed, $a$ goes to zero as $\ell \to 0$. However, the defect remains close to $\frac{K-1}{2}$, because the negative curvature is hidden in the discs which we cut off. The first factor detects this. Indeed, $a$ is comparable to $\ell^2$, so $\frac{a}{\ell^2}$ does not go to zero.

The second factor is needed for technical reasons in the proof by dimension descent, and we do not know whether it is necessary in general.  

Finally, we note that our cost is similar to the $p$-capacity for $p = 2n$. Jauregui, Perales, and Portegies \cite{JPP25} proved that the $2$-capacity is, in a suitable sense, upper semicontinuous under volume-preserving intrinsic flat convergence. We will show that our cost has a similar property, see Proposition~\ref{Pro: limit gen min}. However, we cannot use exactly this capacity as cost for our purposes. Indeed, points in a surface have zero $2$-capacity, so we would be able to cut off the vertices in the example above at an arbitrarily small cost.
\end{Rem}

\begin{Rem}
We only show that $\omega_n(t) \to 0$ as $t \to 0$. It might be insightful to understand if there is an exact formula, or even an asymptotic rate as $t \to 0$, for $\omega_n$.
\end{Rem}

Theorem~\ref{Thm: smooth profile} will follow from the next two claims.

\begin{Pro}\label{Pro: small cost}
Let $n \ge 3$. For every $\sigma \in (0,1]$ there exists $\veps = \veps(n,\sigma) > 0$ with the following property. Let $\kappa \in \R$, let $(M^n,g)$ be a closed, connected and oriented Riemannian manifold with $R_g \ge \kappa$, let $h \in C^\infty(M)$ and let $E$ be a minimizer of $\mathcal A_h$. Then every test $(\eta,G,\Lambda)$ for $E$ with $\cost_E(\eta,\Lambda) < \veps$ satisfies $\cD_{h,\kappa}(\eta,\Lambda) \le \sigma$.
\end{Pro}

\begin{Lem}\label{Lem: profile implies scal}
Let $\kappa \in \R$. Suppose that for every $h \in C^\infty(M)$ there exists a minimizer $E$ of $\mathcal A_h$ such that
\[
\inf_{D_\eta} Q_{h,\kappa} \le \frac{n-2}{n-1}\Lambda^2
\]
for every test $(\eta,G,\Lambda)$ for $E$ with zero cost. Then $R_g \ge \kappa$.
\end{Lem}

\begin{proof}[Proof of Theorem~\ref{Thm: smooth profile}, given Proposition~\ref{Pro: small cost} and Lemma~\ref{Lem: profile implies scal}]
Since the function $\bar \omega_n$ is clearly nondecreasing, we see that $\omega_n$ is well defined, nondecreasing, and right-continuous. Proposition~\ref{Pro: small cost} gives $\bar \omega_n(s) \le \sigma$ for $s < \veps(n, \sigma)$. This proves $(a)$.

Suppose that $R_g \ge \kappa$ and let $(\eta,G,\Lambda)$ be a test for a minimizer $E$ of $\mathcal A_h$ with cost $t$. Then $\cD_{h,\kappa}(\eta,\Lambda) \le \bar\omega_n(s)$ for every $s > t$ by the definition of $\bar \omega_n$, and therefore $\cD_{h,\kappa}(\eta,\Lambda) \le \omega_n(t)$, which is \eqref{Eq: profile comparison}. Conversely, $(ii)$ implies $(i)$ by Lemma~\ref{Lem: profile implies scal} and $\omega_n(0)=0$. This proves $(b)$.

Finally, let $\omega$ be as in $(c)$. Then $\cD_{h,\kappa}(\eta,\Lambda) \le \omega(\cost_E(\eta,\Lambda))$ for every test in the definition of $\bar\omega_n$. Hence $\bar\omega_n \le \omega$, and letting $s \downarrow t$ in $\bar\omega_n(s) \le \omega(s)$ gives $\omega_n(t) \le \omega(t)$.
\end{proof}

We prove Lemma~\ref{Lem: profile implies scal} in the next subsection. The rest of the section is then devoted to the proof of Proposition~\ref{Pro: small cost}. For this, we follow the dimension descent scheme by capillary $\mu$-bubbles of \cite{WWXZ}, where we have to carry the smallness of the cost through all steps of the descent. 

\subsection{Proof of \texorpdfstring{Lemma~\ref{Lem: profile implies scal}}{Profile implies scale}}\label{Subsec: profile implies scal}

\begin{proof}[Proof of Lemma~\ref{Lem: profile implies scal}]
We modify the construction in the second part of the proof of Theorem~\ref{Thm: smooth char} and use the same notation. In particular, $x \in M$, $r>0$ is sufficiently small, $B_r = B_r(x)$, $\Sigma_r = \partial B_r$, $\rho = \dd_g(x, \cdot)$, and $p_r(v) = \exp_x(rv)$ for $v \in S_x M$. 

\emph{Step 1. The function $h_r$.} We define a function $b$ on $B_{2r}(x) \setminus \{x\}$ by 
\[
b(\exp_x(tv)) := \Ric_g(v,v), \quad v \in S_xM, 0 < t < 2r.
\]
Near $\Sigma_r$, we set
\[
\phi_r := 1 + \frac{n+1}{6n} r^2 b, \quad w_r := \frac{\rho - r}{\phi_r}, \quad Z_r := \chi \,\frac{\nabla^M w_r}{|\nabla^M w_r|},
\]
where $0 \le \chi \le 1$ is a smooth cutoff function with $\chi \equiv 1$ near $\Sigma_r$, supported in a small neighborhood of $\Sigma_r$ on which $\nabla^M w_r \neq 0$. As in the proof of Theorem~\ref{Thm: smooth char}, let $a \in C^\infty(M)$ be such that $a = -(\rho-r)^3$ near $\Sigma_r$, $a > 0$ in $B_r$, and $a < 0$ in $M \setminus \overline B_r$, and define
\[
h_r := a + \operatorname{div}_M Z_r.
\]
Since $|Z_r| \le 1$ and $Z_r$ is equal to the outward unit normal $\nu$ along $\Sigma_r$, the Gauss--Green formula shows as before that $B_r$ is the unique minimizer of $\mathcal A_{h_r}$.

Let $H_r$ and $\mathrm{II}$ denote the mean curvature and the second fundamental form of $\Sigma_r$ with respect to $\nu$. Let $(\Sigma^s)_{|s|<\veps}$ be a smooth family of hypersurfaces with $\Sigma^0 = \Sigma_r$, parametrized by a smooth map $F: \Sigma_r \times (-\veps,\veps) \to M$ with
\[
F(\cdot, 0) = \operatorname{id}, \quad \partial_s F(\cdot,0) = \phi \nu.
\]
Then the mean curvature $H^s$ of $\Sigma^s$ satisfies
\[
\frac{d}{ds}\bigg|_{s=0} H^s(F(\cdot,s)) = -\Delta_{\Sigma_r}\phi - \big(|\mathrm{II}|^2 + \Ric_g(\nu,\nu) \big) \phi.
\]
We apply this to two families of hypersurfaces which contain $\Sigma_r$. The first one consists of the distance spheres at $x$ (i.e. the level sets of $\rho$). They move with velocity $1$, and so
\[
- |\mathrm{II}|^2 - \Ric_g(\nu,\nu) = \partial_r H_r = -\frac{n-1}{r^2} - \frac{1}{3} b + O(r) \quad \text{on } \Sigma_r.
\]
The second one consists of the level sets of $w_r$, whose mean curvature near $\Sigma_r$ is $\operatorname{div}_M Z_r$. Since $\nabla^M w_r = \phi_r^{-1}\nu$ on $\Sigma_r = \{w_r = 0\}$, they move with normal velocity $\phi_r$ at $\Sigma_r$, and therefore
\begin{align*}
\phi_r \, \partial_\nu (\operatorname{div}_M Z_r) &= -\Delta_{\Sigma_r} \phi_r - \big( |\mathrm{II}|^2 + \Ric_g(\nu,\nu) \big)\phi_r\\
&= -\Delta_{\Sigma_r}\phi_r + \phi_r \, \partial_r H_r
\end{align*}
on $\Sigma_r$, where we used the formula for the distance spheres in the second step. Since $h_r = a + \operatorname{div}_M Z_r$, and $a$ and $\nabla^M a$ vanish on $\Sigma_r$, dividing by $\phi_r$ gives
\[
h_r = H_r, \quad \partial_\nu h_r = \partial_\nu (\operatorname{div}_M Z_r) = \partial_r H_r - \frac{\Delta_{\Sigma_r}\phi_r}{\phi_r} \quad \text{on } \Sigma_r.
\]

Since $\Ric_g(v,v)$ is the restriction of a quadratic form with trace $R_g(x)$ to the unit sphere, its Laplacian on $S_xM$ is $2(R_g(x) - n\Ric_g(v,v))$. As $p_r^* g = r^2(g_{S_xM} + O(r^2))$, it follows that
\[
\Delta_{\Sigma_r}\phi_r = \frac{n+1}{6n}\, r^2 \Delta_{\Sigma_r} b = \frac{n+1}{3n}\big(R_g(x) - nb\big) + O(r^2)
\]
on $\Sigma_r$. Since $\phi_r = 1 + O(r^2)$, the same formula holds for $\frac{\Delta_{\Sigma_r}\phi_r}{\phi_r}$. Together with the above, we obtain
\[
\partial_\nu h_r = -\frac{n-1}{r^2} + \frac{n}{3} b - \frac{n+1}{3n}R_g(x) + O(r).
\]
As in the proof of Theorem~\ref{Thm: smooth char}, we have $|\nabla^{\Sigma_r}h_r| = O(1)$, and hence $|\nabla^M h_r| = -\partial_\nu h_r + O(r^2)$. Moreover,
\[
\frac{n}{n-1} h_r^2 = \frac{n(n-1)}{r^2} - \frac{2n}{3} b + O(r).
\]
Therefore, the terms containing $b$ cancel when we expand the definition of $Q_{h_r, \kappa}$, and we have
\begin{equation}\label{Eq: Q constant}
Q_{h_r,\kappa} = \frac{(n-1)(n-2)}{r^2} + \kappa - \frac{2(n+1)}{3n} R_g(x) + O(r) \quad \text{on } \Sigma_r.
\end{equation}

\emph{Step 2. The map $G_r$.} We now set $A_r := I + \frac{r^2}{6n}S$ and define $F_r(v) := A_rv/|A_rv|$ and $G_r := F_r \circ p_r^{-1}$. The computation in the proof of Theorem~\ref{Thm: smooth char}, with $\frac{1}{2(n-2)}$ replaced by $\frac{1}{6n}$, gives
\[
\|dG_r\|_{\tr} = \frac{n-1}{r} + r \bigg( \frac b6 + \frac{R_g(x) - nb}{6n} \bigg) + O(r^2) = \frac{n-1}{r} + \frac{r}{6n}R_g(x) + O(r^2).
\]
By Lemma~\ref{Lem: trace agreement}, the number $\Lambda_r := \sup_{\Sigma_r}\tau_{G_r} = \sup_{\Sigma_r}\|dG_r\|_{\tr}$ satisfies
\begin{equation}\label{Eq: Lambda constant}
\frac{n-2}{n-1}\Lambda_r^2 = \frac{(n-1)(n-2)}{r^2} + \frac{n-2}{3n}R_g(x) + O(r).
\end{equation}

The map $G_r$ has degree $\pm 1$. Hence, with $\eta \equiv 1$, the triple $(1, G_r,\Lambda_r)$ is a test for $B_r$. Its cost is zero, since $U_\eta = \emptyset$. As $B_r$ is the only minimizer of $\mathcal A_{h_r}$, our assumption gives
\[
\inf_{\Sigma_r}Q_{h_r,\kappa} \le \frac{n-2}{n-1}\Lambda_r^2.
\]
Since $2(n+1) + (n-2) = 3n$, subtracting \eqref{Eq: Lambda constant} from \eqref{Eq: Q constant} yields
\[
\kappa - R_g(x) \le O(r).
\]
Letting $r \to 0$ and noting that $x \in M$ was arbitrary, we conclude that $R_g \ge \kappa$.
\end{proof}

\subsection{Reduction to the minimizing boundary}\label{Subsec: reduction}

We now turn to the proof of Proposition~\ref{Pro: small cost}, which is by contradiction. For the rest of this section, we fix $\sigma \in  (0,1]$. If the proposition fails for this $\sigma$, then for any $\veps > 0$, there exist:
\begin{enumerate}
    \item a closed, connected, and oriented manifold $(M^n, g)$ with $R_g  \ge \kappa$ for some $\kappa \in \R$;
    \item a minimizer $E$ of $\mathcal A_h$ for some $h \in C^\infty(M)$;
    \item a test for $E$ with cost less than $\veps$ and defect larger than $\sigma$. 
\end{enumerate}
We will show in the next subsections that this is impossible if $\veps$ is sufficiently small, depending only on $n$ and $\sigma$. Until then, we keep $\veps$ as a parameter. 

In this subsection, we derive from (1)--(3) some properties which involve only $\Sigma_E = B_E \setminus \mathcal S_E$ and the functions on it. 

\begin{Lem}\label{Lem: reduction}
Suppose that $R_g \ge \kappa$ and let $E$ be a minimizer of $\mathcal A_h$. Let $\veps > 0$, and suppose that there is a test for $E$ with cost less than $\veps$ and defect larger than $\sigma$. Then, after replacing $g$ by a positive multiple of itself, there exist on $\Sigma := \Sigma_E$, equipped with the metric $g_\Sigma$ induced by $g$, smooth functions $\eta: \Sigma \to [0,1]$ and $\psi: \Sigma \to [n-1,\infty)$, and a smooth map $G: \{\eta>0\} \to S^{n-1}$ with the following properties.
\begin{enumerate}
    \item[$(i)$] There are a positive function $u \in C^\infty(\Sigma)$ and a bounded continuous function $Q$ on $\Sigma$ with $Q > (n-1)(n-2)+\sigma$ on $\{\eta>0\}$ and
    \begin{equation}\label{Eq: red scal}
    R_\Sigma  - Q - 2\frac{\Delta_\Sigma u}{u}  \ge 0 \quad \text{on } \Sigma.
    \end{equation}
    \item[$(ii)$] We have $|\nabla^\Sigma \eta| \le \psi$ and
    \begin{equation}\label{Eq: red cost}
    \int_{\{0<\eta<1\}} \big( \psi^{2n} + |\nabla^\Sigma \log\psi|^{2n} \big) \, dA \le 2(n-1)^{n+1}\veps.
    \end{equation}
    \item[$(iii)$] We have $\|dG\|_{\tr} \le n-1$ and
    \begin{equation}\label{Eq: red degree}
    \bigg| \int_{\{\eta>0\}} \eta \, G^*(\vol_{S^{n-1}}) \bigg| > \frac{1}{2} |S^{n-1}|.
    \end{equation}
    \item[$(iv)$] The functions $\psi$ and $|\nabla^\Sigma \log \psi|$ are bounded. The function $\eta$ extends continuously to $B_E$, and $G$ extends continuously to the set of all points of $B_E$ where this extension is greater than zero. The extension of $G$ maps $\mathcal S_E \cap \{\eta>0\}$ to a set of $\HH^{n-1}$-measure zero.
\end{enumerate}
\end{Lem}

\begin{Rem}
Lemma~\ref{Lem: reduction} is similar to the first step in the proof of Theorem~\ref{Thm: smooth  char}. Indeed, by Corollary~\ref{Cor: spectral}, property~$(i)$ implies that $R_\Sigma \ge Q$ in a spectral sense, which is the analogue of \eqref{Eq: spec ineq}. 

Indeed, if $\Sigma$ is closed and nothing is cut off, i.e., $\eta \equiv 1$, then we have $Q > (n-1)(n-2) \ge \mathcal E_{\tr}(G)$ on all of $\Sigma$, and we obtain a contradiction as in the proof of Theorem~\ref{Thm: smooth char}. In general, however, the map $G$ and the lower bound on $Q$ are only given on $\{\eta > 0\}$, so that the same argument does not apply directly. In the next subsections, we will show that we still obtain a contradiction if the cost is small. 
\end{Rem}

\begin{proof}[Proof of Lemma~\ref{Lem:  reduction}]
\emph{Step 1. Normalization.} Let $(\eta_0,G_0,\Lambda_0)$ be a test as in the statement of Lemma~\ref{Lem: reduction}. Let $\lambda > 0$ and replace $g$, $h$, and $\kappa$ by $\lambda^2g$, $\lambda^{-1}h$, and $\lambda^{-2}\kappa$. Then it is not difficult to check that the following still hold:
\begin{itemize}
    \item[-] $E$ is a minimizer of $\mathcal A_h$;
    \item[-] $R_g \ge \kappa$;
    \item[-] $(\eta_0, G_0, \lambda^{-1}  \Lambda_0)$ is a test for $E$ with the same defect and cost. 
\end{itemize}
Therefore, we may assume that $\Lambda_0 = n-1$.

Since the defect is larger than $\sigma$ and $(n-1)^2\,\frac{n-2}{n-1} = (n-1)(n-2)$, we have
\begin{equation}\label{Eq: red gap}
\inf_{D_{\eta_0}} Q_{h,\kappa} > (n-1)(n-2) + (n-1)^2\sigma.
\end{equation}
Moreover, we may choose $\psi_0 \in \Lip(M)$ with $\psi_0 \ge \max\{n-1, \lip_a  \eta_0\}$ and
\[
\int_{U_{\eta_0}} \big( \psi_0^{2n} + (\lip_a \log \psi_0)^{2n} \big) \, d\|C_E\| < (n-1)^{n+1}\veps.
\]
We claim also that
\begin{equation}\label{Eq: red trace}
\|dG_0\|_{\tr} \le n-1 \quad \text{a.e. on } \Sigma\cap\{\eta_0>0\},
\end{equation}
where $dG_0$ is the differential of $G_0$ along $\Sigma$, which exists almost everywhere by Rademacher's theorem. Let $z$ be a point of this set and let $\delta>0$. Since $\tau_{G_0}(z) \le n-1$, there is a representation $G_0 = v_0 + \sum_j v_ju_j$ near $z$ with $\sum_j|v_j|\lip_au_j(z) < n-1+\delta$. By upper semicontinuity, the same inequality holds at all points near $z$. As in the proof of Lemma~\ref{Lem: trace agreement}, it follows that $\|dG_0\|_{\tr} \le \sum_j|v_j|\lip_au_j < n-1+\delta$ almost everywhere near $z$. Since $\delta$ is arbitrary, this proves \eqref{Eq: red trace}.

\emph{Step 2. The function $u$.} Inequality \eqref{Eq: Ah spectral} also holds on $\Sigma$ in a spectral sense, by the same proof, since for functions with compact support in $\Sigma$, we can use variations of $E$ which are constant near $\mathcal S_E$. In other words, the operator
\[
L := -2\Delta_\Sigma + R_\Sigma - \big( R_g + h^2 + |\mathrm{II}|^2 + 2\partial_\nu h \big)
\]
is nonnegative on $C_c^\infty(\Sigma)$. By Lemma~\ref{Lem: spectral}, there is a positive function $u \in C^\infty(\Sigma)$ such that
\begin{equation}\label{Eq: red Q}
R_\Sigma - \frac{2\Delta_\Sigma u}{u} \ge R_g + h^2 + |\mathrm{II}|^2 + 2\partial_\nu h \ge Q_{h,\kappa},
\end{equation}
where the second inequality follows as in the proof of Lemma~\ref{Lem: Ah spectral}.

\emph{Step 3. Smoothing.} Since the lemma asserts the existence of smooth $\eta, G$, and $\psi$, we will smooth the Lipschitz functions $\eta_0$ and $\psi_0$ and the Lipschitz map $G_0$ in this step by local mollification.

For each $\delta \in (0,\frac{1}{8})$, choose a nondecreasing function $\zeta_\delta \in C^\infty(\R)$ such that 
\[
\zeta_\delta = 0 \; \; \text{on $(-\infty,\delta]$}, \quad \zeta_\delta = 1\; \; \text{on $[1-\delta,\infty)$}, \quad \zeta_\delta' \le 1+4\delta.
\]
We mollify the functions $\zeta_\delta\circ\eta_0$ and $\psi_0$ on $\Sigma$, and the map $G_0$ on $\Sigma \cap \{\eta_0 > 0\}$, in local charts of $\Sigma$ and glue by a partition of unity. 

More precisely, let $(W_l, \varphi_l)$ be a locally finite family of charts which cover $\Sigma$, and let $(\chi_l)$ be a smooth partition of unity on $\Sigma$ such that $\spt\chi_l$ is a compact subset of $W_l$ for every $l$. Let $\rho_s$ be a standard mollifier on $\R^{n-1}$ with support in the ball of radius $s$. We replace a locally Lipschitz function $f$ on $\Sigma$ by
\[
\tilde f := \sum_l\chi_lf_l, \quad \text{where } f_l := \big((f\circ\varphi_l^{-1})*\rho_{s_l}\big)\circ\varphi_l.
\]
Here, each $s_l > 0$ is chosen smaller than the distance from $\varphi_l(\spt\chi_l)$ to the boundary of $\varphi_l(W_l)$, so that $f_l$ is defined on $\spt\chi_l$. Since $\sum_l\nabla^\Sigma\chi_l = 0$, we have
\[
\nabla^\Sigma\tilde f = \sum_l\chi_l\nabla^\Sigma f_l + \sum_l(f_l-f)\nabla^\Sigma\chi_l.
\]
If each $s_l$ is chosen sufficiently small depending on $l$, then the second sum is small, and $\nabla^\Sigma f_l$ is close to an average of $\nabla^\Sigma f$ over nearby points. Thus, for any small $\delta' > 0$, we can choose $(s_l)$ such that
\begin{equation}\label{Eq: tildef bounds}
|\nabla^\Sigma\tilde f|(x) \le \operatorname*{ess\,sup}_{B_{\delta'}(x)}|\nabla^\Sigma f| + \delta', \quad \|\nabla^\Sigma \tilde f-\nabla^\Sigma f\|_{L^{2n}(\Sigma)} \le \delta'.
\end{equation}
Moreover, each $\spt\chi_l$ is a compact subset of $\Sigma$, so it has positive distance from $\mathcal S_E$. Therefore, if we choose each $s_l$ such that $|f_l-f| \le 2^{-l}\delta'$ on $\spt\chi_l$, then $|\tilde f -f | \le \delta'$, and $\tilde f-f$ tends to zero at $\mathcal S_E$. Of course, this applies to $|G-G_0|$ as well.

For the map $G_0$, we apply the same argument to its components in $\R^n$, where $\Sigma$ is replaced by the open subset $\Sigma \cap \{\eta_0>0\}$. We obtain a smooth map $\tilde G_0: \Sigma \cap \{\eta_0>0\} \to \R^n$ with $|\tilde G_0 - G_0| \le \delta'$, and define $G := \tilde G_0/|\tilde G_0|$. Since the trace norm is convex, we may assume that the first inequality in \eqref{Eq: tildef bounds} above also holds for the trace norms of $d\tilde G_0$ and $dG_0$. Since the differential of the radial projection $\R^n\setminus\{0\} \to S^{n-1}$ at $y$ has norm $1/|y|$, we obtain from \eqref{Eq: red trace} that
\begin{equation}\label{Eq: dG trace bound}
\|dG\|_{\tr} \le \frac{\|d\tilde G_0\|_{\tr}}{|\tilde G_0|} \le \frac{n-1+\delta'}{1-\delta'}.
\end{equation}

We now define $\eta := \tilde f$ for $f = \zeta_\delta  \circ \eta_0$, and $\psi := (1+5\delta)\tilde f$ for $f = \psi_0$. Since $\zeta_\delta' \le 1 + 4\delta$, we have \[
|\nabla^\Sigma (\zeta_\delta \circ \eta_0)| \le (1 + 4\delta) \lip_a \eta_0 \le (1 + 4\delta) \psi_0\]
almost everywhere on $\Sigma$. Since $\psi_0$ is Lipschitz and $\psi_0 \ge n-1$, it follows from \eqref{Eq: tildef bounds} and \eqref{Eq: dG trace bound} that if $\delta'$ is chosen sufficiently small depending on $\delta$, then
\[
|\nabla^\Sigma\eta| \le \psi, \quad \psi_0 \le \psi \le (1+10\delta)\psi_0, \quad \|dG\|_{\tr} \le (1+\delta)(n-1).
\]
Since $\zeta_\delta$ is constant near $0$ and near $1$, we may also assume that
\[
\{\eta>0\} \subseteq D_{\eta_0} = \{\eta_0>0\}, \quad \{0<\eta<1\} \subseteq U_{\eta_0} = \{0 < \eta_0 < 1\}.
\]
Moreover, $\eta - \zeta_\delta \circ \eta_0$ and $G - G_0$ tend to zero at $\mathcal S_E$, and the quantities
\[
\|\eta - \zeta_\delta\circ\eta_0\|_{L^\infty}, \quad \|\nabla^\Sigma\log\psi - \nabla^\Sigma\log\psi_0\|_{L^{2n}}, \quad \|G^*(\vol_{S^{n-1}}) - G_0^*(\vol_{S^{n-1}})\|_{L^1(\{\eta_0>0\})}
\]
converge to zero as $\delta' \to 0$. Since $|\nabla^\Sigma\log\psi_0| \le \lip_a\log\psi_0$ almost everywhere on $\Sigma$, and $\zeta_\delta\circ\eta_0 \to \eta_0$ uniformly as $\delta \to 0$, we see that \eqref{Eq: red cost}, with the factor $2$ replaced by $\frac{3}{2}$, and \eqref{Eq: red degree} hold if we first choose $\delta$ and then $\delta'$ sufficiently small.

We now multiply $g$ by $(1+\delta)^2$, and leave $u$, $\eta$, $\psi$, and $G$ unchanged. Then $\|dG\|_{\tr} \le n-1$ and $|\nabla^\Sigma\eta| \le \psi$. Both sides of \eqref{Eq: red Q} are multiplied by $(1+\delta)^{-2}$, so that \eqref{Eq: red scal} holds with 
\[
Q := (1 + \delta)^{-2}Q_{h, \kappa}.
\] 
Since the inequality in \eqref{Eq: red gap} is strict and $\{\eta>0\} \subseteq D_{\eta_0}$, we have $Q>(n-1)(n-2)+\sigma$ on $\{\eta>0\}$ if $\delta$ is sufficiently small. The integral in \eqref{Eq: red cost} is multiplied by at most $(1+\delta)^{n-1}$. Since \eqref{Eq: red cost} was satisfied with the factor $\frac{3}{2}$ instead of $2$ before, it still holds if $\delta$ is sufficiently small, while \eqref{Eq: red degree} is not affected. Property $(iv)$ follows from the construction, because $\eta_0$, $\psi_0$, and $G_0$ are Lipschitz with respect to $\dd_g$ and $\HH^{n-1}(\mathcal S_E) = 0$.
\end{proof}

\subsection{Weighted scalar curvature}\label{Subsec: weighted}

In the rest of the proof, we will want to perform dimension descent by repeatedly passing from a Riemannian manifold $N$ to a hypersurface $Y \subset N$, which is given by the boundary of a minimizer of a weighted version of $\mathcal A_h$. Roughly speaking, as for $\Sigma$ in the previous subsection, a lower bound on the scalar curvature of $N$ then only leads to a lower bound on the scalar curvature of $Y$ in a spectral sense. By Corollary~\ref{Cor: spectral}, we can think of this as a pointwise lower bound which involves a positive function on $Y$; for $\Sigma$, this was the function $u$ in Lemma~\ref{Lem: reduction}. Therefore, we will define a weighted scalar curvature using these functions.  

For $1 \le d \le n$, we set
\begin{equation}\label{Eq: ad}
a_d := \frac{1}{d+\frac{1}{n}}, \quad \text{so that} \quad \frac{1}{a_d} = \frac{1}{a_{d-1}} + 1 \quad \text{and} \quad 1-a_1 = \frac{1}{n+1}.
\end{equation}
Let $(N^d,g_N)$ be a Riemannian manifold and let $f \in C^\infty(N)$. We define the \emph{$f$-weighted scalar curvature} of $N$ by 
\begin{equation}\label{Eq: weighted scal}
\cR_N(f) := R_N - 2\Delta_Nf - (1-a_d)|\nabla^Nf|^2,
\end{equation}
where $R_N := 0$ if $d=1$. Weighted scalar curvatures of this form were used by Brendle and Wang \cite{BW26} in their proof of the positive mass theorem, and subsequently in \cite{WWXZ}. For $N = \Sigma$ and $f = \log u$, we have $\frac{2\Delta_\Sigma u}{u} = 2\Delta_\Sigma f + 2|\nabla^\Sigma f|^2$, so that \eqref{Eq: red scal} becomes $R_\Sigma - 2\Delta_\Sigma f - 2|\nabla^\Sigma f|^2 \ge Q$. In particular, we have $\cR_\Sigma(\log u) \ge Q$ since $1 - a_{n-1} < 2$. 

Similarly, let $Y \subset N$ be a smooth hypersurface with unit normal $\nu$ and mean curvature $H = \operatorname{div}_Y\nu$. We define the \emph{$f$-weighted mean curvature} of $Y$ by
\[
H+\partial_\nu f.
\]
Let $h \in C^\infty(N)$. The $f$-weighted mean curvature  plays the same role for the weighted version of $\mathcal A_h$, i.e., for the functional
\[
\Omega \longmapsto \int_{\partial\Omega}e^f\,dA-\int_\Omega e^fh\,d\V_{g_N},
\]
as the mean curvature does for $\mathcal A_h$. In particular, the regular part of the boundary of a minimizer has $f$-weighted mean curvature $h$. 

The next lemma shows how the weighted scalar curvature passes to hypersurfaces.

\begin{Lem}\label{Lem: weighted slice}
Let $2  \le d \le n$, let $(N^d,g_N)$ be a Riemannian manifold and let $f \in C^\infty(N)$. Let $Y \subset N$ be a smooth hypersurface with unit normal $\nu$, second fundamental form $\mathrm{II}$, and mean curvature $H = \operatorname{div}_Y \nu$, and let $h := H + \partial_\nu f$ be its $f$-weighted mean curvature. For a positive function $v \in C^\infty(Y)$, set
\begin{equation}\label{Eq: Lf}
L_f v := -\Delta_Y v - \langle \nabla^Y f,\nabla^Y v \rangle - \big( \Ric_N(\nu, \nu) + |\mathrm{II}|^2 - \nabla^2f(\nu,\nu) \big)v.
\end{equation}
Then
\begin{multline}\label{Eq: weighted identity}
R_Y - 2\Delta_Y(f + \log v) - |\nabla^Y(f + \log v)|^2\\
= R_N - 2\Delta_N f - |\nabla^Nf|^2 + |\nabla^Y\log v|^2 + h^2 + |\mathrm{II}|^2 + \frac{2 L_f v}{v}
\end{multline}
and
\begin{equation}\label{Eq: weighted ineq}
\cR_Y(f+\log v) \ge \cR_N(f) + \frac{h^2}{n+1} + \frac{2L_fv}{v} + (1+a_{d-1})\big|\nabla^Y\log v + a_d\nabla^Yf\big|^2.
\end{equation}
\end{Lem}

\begin{proof}
Dividing \eqref{Eq: Lf} by $v$ gives
\[
-2\Delta_Y\log v = \frac{2L_fv}{v} + 2|\nabla^Y\log v|^2 + 2\langle\nabla^Yf,\nabla^Y\log v\rangle + 2\Ric_N(\nu,\nu) + 2|\mathrm{II}|^2 - 2\nabla^2f(\nu,\nu).
\]
Inserting this into the left hand side of \eqref{Eq: weighted identity} and using
\begin{align*}
R_Y &= R_N - 2\Ric_N(\nu,\nu) - |\mathrm{II}|^2 + H^2,\\
\Delta_Nf &= \Delta_Yf + \nabla^2f(\nu,\nu) + H\partial_\nu f,\\
|\nabla^Nf|^2 &= |\nabla^Yf|^2 + (\partial_\nu f)^2,
\end{align*}
we obtain \eqref{Eq: weighted identity}.

For the inequality, we write $\zeta := \nabla^Y\log v$, $\xi := \nabla^Yf$, and $t := \partial_\nu f$. By \eqref{Eq: weighted identity}, the difference $\cR_Y(f+\log v) - \cR_N(f) - 2L_fv/v$ is equal to
\[
\big( |\zeta|^2 + a_{d-1}|\zeta + \xi|^2 - a_d|\xi|^2 \big) + \big( h^2 + |\mathrm{II}|^2 - a_dt^2 \big).
\]
Since $a_d = a_{d-1}/(1+a_{d-1})$ by \eqref{Eq: ad}, the first bracket is equal to $(1+a_{d-1})|\zeta+a_d\xi|^2$. For the second bracket, we use
\[
|\mathrm{II}|^2 \ge \frac{H^2}{d-1} = \frac{(h -  t)^2}{d-1}.
\]
Minimizing over $t \in \R$, where we note that $a_d < \frac{1}{d-1}$, we see that the second bracket is at least
\[
h^2 \bigg( 1 + \frac{1}{d-1} - \frac{1}{(d-1)(1-(d-1)a_d)} \bigg) = \frac{h^2}{n+1},
\]
where we used $1 - (d-1) a_d = (1 + \frac{1}{n})a_d$.
\end{proof}

\begin{Rem}
Lemma~\ref{Lem: weighted slice} is the analogue of Lemma~\ref{Lem: Ah spectral}, where we combined the Gauss equation with the second variation formula. Here, \eqref{Eq: weighted identity} is a weighted version of the Gauss equation involving the functions $f$ and $v$, and \eqref{Eq: weighted ineq} follows from it by using $|\mathrm{II}|^2 \ge \frac{H^2}{d-1}$ and completing squares. Later, we will apply this lemma with a lower bound on $L_f v$, which plays the role of the second variation formula \eqref{Eq: Ah second var}.
\end{Rem}

\begin{Rem}\label{Rem: L_f v derivative}
We note that $L_f v$ is the derivative of $H + \partial_\nu f$ if $Y$ moves with velocity $v \nu$. Indeed, the derivatives of $H$, $\nu$, and $\partial_\nu f = \langle\nabla f,\nu\rangle$ are then given by
\begin{align*}
\partial_tH &= -\Delta_Yv - \big( \Ric_N(\nu,\nu)+|\mathrm{II}|^2 \big)v,\\
\partial_t\nu &= -\nabla^Yv,\\
\partial_t(\partial_\nu f) &= \nabla^2f(\nu,\nu)v - \langle\nabla^Yf,\nabla^Yv\rangle.
\end{align*}
If the velocity also has a component $Z$ tangent to $Y$, then we have to add $Z(H+\partial_\nu f)$ to the derivative of $H+\partial_\nu f$.
\end{Rem}

\subsection{Families of hypersurfaces}\label{Subsec: moving bubbles}

In this subsection, we consider a family of sets $\Omega_c$, increasing in parameter $c$, in a Riemannian manifold $N$.  In later applications, the sets $\Omega_c$ will be minimizers of a weighted version of $\mathcal A_{h_c}$, where the functions $h_c$ increase with $c$. We will construct these in Subsections~\ref{Subsec: slicing} and \ref{Subsec: cutting surface}. Here, we only list the properties which we need to derive the desired consequences.  

Let $(N^d, g_N)$ be a Riemannian manifold of dimension $d \ge 2$, not necessarily complete and possibly with boundary, and let $f \in C^\infty(N)$. We write $\mathring N$ for the interior, $\bar \nu$ for the outward unit normal of $\partial N$, and $H_{\partial N}$ for the mean curvature of $\partial N$ with respect to $\bar \nu$. Let $I \subset \R$ be an open interval and let $I_0 \subseteq I$ be a subset of full measure. For $c \in I_0$, let $\Omega_c \subseteq N$ be an open set. Assume that all these sets are contained in a common compact subset of $N$. Let $Y_c$ be the closure of $\partial \Omega_c \cap \mathring N$, and let $\mathcal S_c \subset Y_c$ be a closed set of $\HH^{d-2}$-measure zero. We make the following assumptions.
\begin{enumerate}[label=(B\arabic*)]
    \item\label{B1} For every $c \in  I_0$, the set $Y_c^{\mathrm{reg}} := Y_c \setminus \mathcal S_c$ is a smooth embedded hypersurface with (possibly empty) boundary $\partial Y_c^{\mathrm{reg}} = Y_c^{\mathrm{reg}} \cap \partial N$, and $\Omega_c$ lies locally on one side of it. We denote by $\nu$ its unit normal pointing out of $\Omega_c$, and by $H$ its mean curvature with respect to $\nu$.
    \item\label{B2} There are
    \begin{itemize}
        \item[-] a smooth function $h: U \to \R$, $(c,x) \mapsto h_c(x)$, on an open subset $U \subseteq I \times N$ which contains all points $(c,x)$ with $c \in I_0$ and $x \in Y_c$, such that $q_c := \partial_c  h_c > 0$ on $U$;
        \item[-] a smooth function $\theta: U' \to (0,\pi)$ on an open subset $U' \subseteq \partial N$ which contains all sets $Y_c \cap \partial N$.
    \end{itemize}
    Moreover, for every $c \in I_0$, we have
    \begin{align}\label{Eq: cap prescribe}
    \begin{split}
    H + \partial_\nu f = h_c \quad &\text{on } Y_c^{\mathrm{reg}},\\
    \langle\nu,\bar\nu\rangle = -\cos\theta \quad &\text{on } \partial Y_c^{\mathrm{reg}}.
    \end{split}
    \end{align}
    \item\label{B3} If $c<c'$, then $\Omega_c \subseteq \Omega_{c'}$.
    \item\label{B4} If $c_i \downarrow c$ in $I_0$ and the volume of $\Omega_{c_i} \setminus \Omega_c$ tends to zero, then, near every compact subset of $Y_c^{\mathrm{reg}}$ and for large $i$, the set $Y_{c_i}$ is a smooth graph over $Y_c^{\mathrm{reg}}$, and these graphs converge smoothly to $Y_c^{\mathrm{reg}}$.
\end{enumerate}

\begin{Lem}\label{Lem: moving bubbles}
In this situation, let $\varrho \ge 0$ be a continuous function on $N$ and set $V_\varrho(c) := \int_{\Omega_c}\varrho \, d\V_{g_N}$. For almost every $c \in I_0$, there is a positive function $v \in C^\infty(Y)$ on $Y := Y_c^{\mathrm{reg}}$ with the following properties.
\begin{enumerate}
    \item[$(i)$] We have $L_f v = (\partial_\nu h_c)v + q_c$ on $Y$, where $L_f$ is as in \eqref{Eq: Lf}.
    \item[$(ii)$] Let $\nu_{\partial Y}$ be the outward unit normal of $\partial Y$ in $Y$ and $\bar n$ the unit normal of $\partial Y$ in $\partial N$ with $\langle\bar n,\nu\rangle>0$. Then the mean curvature $H_{\partial Y}$ of $\partial Y$ in $Y$ with respect to $\nu_{\partial Y}$ satisfies
    \begin{equation}\label{Eq: boundary identity}
    H_{\partial Y} + \partial_{\nu_{\partial Y}}(f+\log v) = \frac{H_{\partial N} + \partial_{\bar\nu}f + h_c\cos\theta - \langle\nabla^{\partial N}\theta,\bar n\rangle}{\sin\theta}.
    \end{equation}
    \item[$(iii)$] The function $V_\varrho$ is differentiable at $c$ and $\int_Y \varrho v \, dA \le V_\varrho'(c)$. 
\end{enumerate}
\end{Lem}

\begin{Rem}
Roughly speaking, $v$ is the speed at which the hypersurfaces $Y_c$ move in the direction of $\nu$ as $c$ increases. If $(Y_c)$ is a smooth family, then $(i)$ and $(ii)$ follow by differentiating the two equations in \ref{B2} with respect to $c$, and $(iii)$ holds with equality. In general, $Y_c$ need not depend smoothly on $c$, so we will obtain $v$ as a limit of difference quotients for almost every $c$.
\end{Rem}

\begin{proof}
The functions $V_\varrho$ and $V_1$ are nondecreasing by \ref{B3}, and hence differentiable at almost every point of $I_0$. Let $c \in I_0$ be a point at which both are differentiable, let $c_i \downarrow c$ in $I_0$ and set $s_i := c_i-c$. In particular, $V_1$ is continuous at $c$, so that the volume of $\Omega_{c_i} \setminus \Omega_c$ tends to zero. Choose any smooth vector field $X$ on a neighborhood of $Y$ which is tangent to $\partial N$ along $\partial N$ and satisfies 
\[
\langle X, \nu \rangle > 0 \; \; \text{on $Y$}, \quad X = \bar n \; \; \text{on $\partial Y$},
\]
and let $(\Phi_t)$ be its flow. Let $\mathcal C \subset Y$ be compact. By \ref{B4}, there is a neighborhood of $\mathcal C$ in $N$ in which, for large $i$, the set $Y_{c_i}$ consists of the points $\Phi_{w_i(x)}(x)$, where $w_i$ is a smooth function on a neighborhood of $\mathcal C$ in $Y$, and $w_i \to 0$ in $C^j(\mathcal C)$ for every $j$. Since $c_i>c$, we have $\Omega_c \subseteq \Omega_{c_i}$ by \ref{B3}, so that $Y_{c_i}$ is disjoint from $\Omega_c$. As $X$ points out of $\Omega_c$ along $Y$, it follows that $w_i \ge 0$.

Near $\mathcal C$ for large $i$, the set $Y_{c_i}$ is smooth by (B4), even at the points of $\mathcal S_{c_i}$. Since $\HH^{d-2}(\mathcal S_{c_i})=0$, the two equations in \ref{B2} for $Y_{c_i}$ hold on the whole graph by continuity. In terms of $w_i$, these equations become
\begin{align*}
-a^{jk}(x, w_i, \nabla w_i)\nabla^2_{j k}w_i + b(x, w_i, \nabla w_i) = h_{c_i}(\Phi_{w_i(x)}(x)) \quad &\text{on } \mathcal C,\\
B(x, w_i, \nabla w_i) = 0 \quad &\text{on } \mathcal C \cap \partial Y,
\end{align*}
where $a^{jk}$, $b$, and $B$ are smooth and do not depend on $i$, and $(a^{jk})$ is positive definite. The function $w=0$ satisfies the same equations with $h_c$ in place of $h_{c_i}$. Taking the difference and dividing by $s_i$, we obtain linear equations for $w_i/s_i$, namely
\begin{align}\label{Eq: ws equation}
\begin{split}
-a_i^{jk}\nabla^2_{jk}\frac{w_i}{s_i} + b_i^j \nabla_j \frac{w_i}{s_i} + e_i\frac{w_i}{s_i} = \frac{h_{c_i} - h_c}{s_i}(\Phi_{w_i(x)}(x)) \quad &\text{on } \mathcal C,\\
\beta_i^j\nabla_j\frac{w_i}{s_i} + \alpha_i\frac{w_i}{s_i} = 0 \quad &\text{on } \mathcal C \cap \partial Y.
\end{split}
\end{align}
Here, we have $a_i^{jk}(x) = a^{jk}(x,w_i,\nabla w_i)$, and the other coefficients are obtained by writing the differences as integrals, for example
\begin{align*}
&b(x,w_i,\nabla w_i)-b(x,0,0) = \int_0^1 \frac{d}{d\tau}\, b(x,\tau w_i,\tau\nabla w_i) \, d\tau\\
&\quad = \bigg( \int_0^1 \frac{\partial b}{\partial p_j}(x,\tau w_i,\tau  \nabla w_i) \, d\tau \bigg) \nabla_jw_i + \bigg( \int_0^1 \frac{\partial b}{\partial z}(x,  \tau w_i, \tau\nabla w_i) \, d\tau \bigg) w_i.
\end{align*}
Since $w_i \to 0$ smoothly, all coefficients converge smoothly, and the right hand side converges smoothly to $q_c$. Moreover, $(\beta_i^j)$ converges to a nonzero multiple of $\nu_{\partial Y}$, so that this is an elliptic equation with an oblique boundary condition for large $i$. 

For large $i$, the region
\begin{equation}\label{Eq: Ri}
R_i := \{ \Phi_t(x) : x \in \mathcal C, \, 0<t<w_i(x) \}
\end{equation}
between $\mathcal C$ and the graph of $w_i$ is contained in $\Omega_{c_i} \setminus \Omega_c$, except possibly for points in $\partial N$. The map $(x,t) \mapsto \Phi_t(x)$ is injective for $x \in \mathcal C$ and small $t$, and its Jacobian at $t=0$ is $\langle X,\nu \rangle$. As $w_i \to 0$, the volume of $R_i$ is thus $(1+o(1))\int_{\mathcal C} w_i\langle X, \nu \rangle \, dA$. Therefore,
\[
\int_{\mathcal C} \frac{w_i}{s_i}\langle X,\nu\rangle \, dA \le (1+o(1))\frac{V_1(c_i)-V_1(c)}{s_i},
\]
where the right hand side converges to $V_1'(c)$. Since $w_i \ge 0$ and $\langle X, \nu \rangle$ is bounded from below by a positive constant on $\mathcal C$, the functions $w_i/s_i$ are uniformly bounded in $L^1(\mathcal C)$. 

We will apply estimates of \cite{ADN59} to the equations for $w_i/s_i$. For this, we will need the following on every compact subset of $Y$ for large $i$, with bounds independent of $i$. 
\begin{enumerate}
    \item[(1)] The functions $w_i/s_i$ are smooth up to $\partial Y$ and uniformly bounded.
    \item[(2)] All coefficients and the right hand side of the first equation are uniformly bounded, together with all their derivatives.
    \item[(3)] The first equation is uniformly elliptic.
    \item[(4)] The boundary condition is uniformly oblique, i.e., $|\langle\beta_i, \nu_{\partial Y}\rangle|$ is bounded from below by a positive constant on $\partial Y$. 
\end{enumerate}
Here, (2) follows from smooth convergence. Moreover, the second order part of the first equation converges to $- \langle X, \nu \rangle \Delta_Y$, and $\beta_i$ converges to $-\langle X, \nu \rangle \sin \theta\,\nu_{\partial Y}$. Since $\langle X,\nu \rangle>0$ and $\theta \in (0,\pi)$, this implies (3) and (4). Finally, by the local maximum estimates for subsolutions, see \cite[Theorem~9.20]{GT01} for the interior and \cite[Theorem~3.3]{L87}  near $\partial Y$, the $L^1$-bound above and (2)--(4) imply (1). The interior and boundary Schauder estimates of \cite{ADN59} now imply that the functions $w_i/s_i$ are bounded in $C^j$ on compact subsets of $Y$ for every $j$. By a diagonal argument, after passing to a subsequence, they converge smoothly on compact subsets of $Y$ to a smooth function $w \ge 0$ on $Y$. 

Set $v := w \langle X, \nu \rangle$. To prove $(i)$, we use the first equation in \ref{B2} for $Y_{c_i}$ and for $Y$. For $x \in Y$ and large $i$, we have
\[
\frac{(H+\partial_\nu f)(\Phi_{w_i(x)}(x)) - (H+\partial_\nu f)(x)}{s_i} = \frac{h_{c_i}(\Phi_{w_i(x)}(x)) - h_c(x)}{s_i},
\]
where $H$ and $\nu$ are those of $Y_{c_i}$ at the point $\Phi_{w_i(x)}(x)$ and those of $Y$ at $x$. Let $X^\top$ be the component of $X$ tangent to $Y$. Since $w_i/s_i \to w$ smoothly, the left hand side converges to the derivative of $H+\partial_\nu f$ under the variation of $Y$ with variation field $wX$, which is $L_fv + wX^\top(H+\partial_\nu f)$ by Remark~\ref{Rem: L_f v derivative}. The right hand side converges to
\[
q_c + wX(h_c) = q_c + (\partial_\nu h_c)v + wX^\top(h_c).
\]
Since $H+\partial_\nu f = h_c$ on $Y$, the terms with $X^\top$ are equal, and $(i)$ follows.

To prove $(iii)$, let $\mathcal C \subset Y$ be compact and let $R_i$ be as in \eqref{Eq: Ri}. Since $\varrho \ge 0$ is continuous and $w_i/s_i \to w$, we have
\[
\int_{\mathcal C}\varrho v \, dA = \lim_{i\to\infty}\frac{1}{s_i} \int_{R_i} \varrho \, d\V_{g_N} \le \lim_{i\to\infty}\frac{V_\varrho(c_i)-V_\varrho(c)}{s_i} = V_\varrho'(c),
\]
and $(iii)$ follows by exhausting $Y$.

Next, we linearize the angle condition. At a point of $\partial Y$, the pairs $\nu, \nu_{\partial Y}$ and $\bar \nu, \bar n$ are orthonormal bases of the plane orthogonal to $\partial Y$, and by \ref{B2} we have
\begin{equation}\label{Eq: frames}
\bar\nu = -\cos\theta\,\nu + \sin\theta\,\nu_{\partial Y}, \quad \bar n = \sin\theta\,\nu + \cos\theta\,\nu_{\partial Y}.
\end{equation}
The function $\langle\nu, \bar\nu \rangle + \cos \theta$ vanishes on $\partial Y_{c_i}$ and on $\partial Y$, and so its derivative under the variation of $Y$ with variation field $wX$ is zero. On $\partial Y$, we have $X = \bar n$ and hence $v = w \sin\theta$ by \eqref{Eq: frames}, so that
\[
wX = \frac{v}{\sin\theta}\,\bar n = v\nu + v\cot\theta\,\nu_{\partial Y}.
\]
Thus, the derivatives of $\nu$, $\bar\nu$, and $\cos\theta$ under this variation are given by
\begin{align*}
\partial_t\nu &= -\nabla^Yv + v\cot\theta\,\nabla_{\nu_{\partial Y}}\nu,\\
\partial_t\bar\nu &= \frac{v}{\sin\theta}\,\nabla_{\bar n}\bar\nu,\\
\partial_t\cos\theta &= -v\,\langle\nabla^{\partial N}\theta,\bar n\rangle.
\end{align*}
We write $\mathrm{II}_Y(a,b) = \langle\nabla_a\nu,b\rangle$ and $\mathrm{II}_{\partial N}(a,b) = \langle\nabla_a\bar\nu,b\rangle$. By \eqref{Eq: frames}, the component of $\bar\nu$ tangent to $Y$ is $\sin\theta\,\nu_{\partial Y}$, and the component of $\nu$ tangent to $\partial N$ is $\sin\theta\,\bar n$. Therefore, we have
\begin{align*}
\langle\partial_t \nu, \bar\nu\rangle &= -\sin \theta\, \partial_{\nu_{\partial Y}} v + v \cos \theta\,\mathrm{II}_Y(\nu_{\partial Y}, \nu_{\partial Y}),\\
\langle\nu, \partial_t \bar \nu \rangle &= v\, \mathrm{II}_{\partial N}(\bar n, \bar n).
\end{align*}
Since $\partial_t(\langle\nu, \bar\nu \rangle + \cos\theta) = 0$, we obtain
\begin{equation}\label{Eq: linearized angle}
\sin \theta\, \partial_{\nu_{\partial Y}}v = v\cos\theta\, \mathrm{II}_Y(\nu_{\partial Y},\nu_{\partial Y}) + v\,\mathrm{II}_{\partial N}(\bar n,\bar n) - v\,\langle \nabla^{\partial N}\theta,\bar n \rangle.
\end{equation}
In particular, we have $\partial_{\nu_{\partial Y} } v = \gamma v$ on $\partial Y$ for some smooth function $\gamma$.

We can now show that $v$ is positive. Suppose that $v(x)=0$ for some $x \in Y$. Since $v \ge 0$, we have $\nabla^Yv(x) = 0$. If $x \in \partial Y$, this uses that $\partial_{\nu_{\partial Y}}v(x) = \gamma(x)v(x) = 0$. Hence, the Hessian of $v$ at $x$ is nonnegative, so that $L_fv(x) = -\Delta_Yv(x) \le 0$. On the other hand, $L_fv(x) = q_c(x) > 0$ by $(i)$, which is a contradiction.

It remains to prove $(ii)$. By \eqref{Eq: frames}, we have $\sin \theta\, \nu_{\partial Y} = \bar \nu+ \cos\theta\,\nu$. Taking the divergence along $\partial Y$ gives
\[
\sin\theta\, H_{\partial Y} = H_{\partial N} - \mathrm{II}_{\partial N}(\bar n,\bar n) + \cos\theta\big( H - \mathrm{II}_Y(\nu_{\partial Y}, \nu_{\partial Y}) \big),
\]
and we also have $\sin\theta\,\partial_{\nu_{\partial Y}}f = \partial_{\bar\nu}f + \cos \theta\, \partial_\nu f$. We add these two equations and \eqref{Eq: linearized angle} divided by $v$. The terms with $\mathrm{II}_Y$ and $\mathrm{II}_{\partial N}$ cancel, and since $H+\partial_\nu f = h_c$, we obtain \eqref{Eq: boundary identity}.
\end{proof}

\subsection{Passing to a globally defined map}\label{Subsec: cutting map}

In Subsections~\ref{Subsec: cutting map}--\ref{Subsec: surface}, we perform the dimension descent from $\Sigma$ to a surface. For the rest of this section, we suppose as in Lemma~\ref{Lem: reduction} that $R_g \ge \kappa$ and that there is a test with cost less than $\veps$ and defect larger than $\sigma$, and we let $\Sigma$, $u$, $Q$, $\eta$, $\psi$, and $G$ be as in the conclusion of this lemma. We write $\nabla = \nabla^\Sigma$ for brevity. 

In this subsection, we replace $G: \{\eta > 0\} \to S^{n-1}$ by a map $F$ which is  defined on all of $\Sigma$ and which is constant when $\eta$ is small. We will do so by choosing a level $a \in (0,1)$ and a point $p \in S^{n-1}$, and moving the values of $G$ along the meridians towards $-p$ in a transition region contained in $\{\eta < a\}$. Outside of the transition region, the map $F$ agrees with $G$ on $\{\eta \ge a\}$ and the constant map $-p$ on $\{\eta < a\}$.  The differential of $F$ may then be very large near the points of $\{\eta < a\}$ where $G$ is close to $p$. By averaging over all $a$ and $p$, we will see that we can choose $a$ and $p$ such that $\|dF\|_{\tr}$ is controlled in an integral sense by $\veps$.

\begin{Lem}\label{Lem: cut map}
Fix a smooth function $\chi: [0,1] \to [0,1]$  with $\chi=1$ on $[\frac{5}{16},\frac{13}{16}]$ and $\chi=0$ outside $[\frac{1}{4},\frac{7}{8}]$. There are constants $\veps_0 \in (0,1)$ and $C \ge 1$ depending only on $n$ such that the following holds if $\veps \le \veps_0$. There are a point $p \in S^{n-1}$, a smooth map $F: \Sigma \to S^{n-1}$, and a smooth function $\beta: \Sigma \to [1,\infty)$ with the following properties.
\begin{enumerate}
    \item[$(i)$] We have $F=-p$ on $\{\eta \le \frac{7}{16}\}$. The point $p$ is a regular value of $F$, the set $F^{-1}(p)$ is finite, and the number of points in $F^{-1}(p)$, counted with sign, is not zero. The distance of $F$ to $p$ is bounded from below by a positive constant near $\mathcal S_E$.
    \item[$(ii)$] We have $\|dF\|_{\tr} \le (n-1)\beta$ on $\Sigma$, and $\beta=1$ on $\{\eta \le \frac{5}{16}\} \cup \{\eta \ge \frac{13}{16}\}$.
    \item[$(iii)$] The functions $\beta$ and $|\nabla \log \beta|$ are bounded, and
    \begin{equation}\label{Eq: Xi}
    \int_\Sigma\bigg( \frac{\Xi}{\beta} \bigg)^{n-1} dA \le C\veps, \quad \text{where } \Xi := \chi(\eta)\big( \beta^2+|\nabla \log \beta|^2 \big).
    \end{equation}
\end{enumerate}
\end{Lem}

\begin{Rem}
The previous lemma says that although we can no longer bound the trace norm  pointwise by $n-1$ for the replacement map $F$, this bound still holds outside of the transition region $\{\frac{5}{16} < \eta < \frac{13}{16}\}$. In this region, $\|dF\|_{\tr}$ may be large, but it is still controlled in an integral sense. Namely, since $\Xi \ge \beta^2$ there, $(ii)$ and $(iii)$ give
\[
\int_{\{\frac{5}{16}<\eta<\frac{13}{16}\}}\|dF\|_{\tr}^{n-1} \, dA \le C\veps.
\]
Moreover, $(iii)$ also controls the derivative of $\beta$. This will be important in the next subsection. 
\end{Rem}

\begin{proof}
In this proof, $C$ and $c>0$ denote constants depending only on $n$. We write $\Sigma_a := \{\eta>a\}$ and $U := \{0<\eta<1\}$. Since $\psi \ge 1$, we have $\psi^k \le \psi^{2n}$ for $0 \le k \le 2n$, and \eqref{Eq: red cost} gives
\begin{equation}\label{Eq: area U}
\int_U \psi^k \, dA \le C \veps \quad \text{for } 0 \le k \le 2n.
\end{equation}
By the arithmetic--geometric mean inequality, $\|dG\|_{\tr} \le n-1$ implies that the Jacobian of $G$ is at most $1$.

\emph{Step 1. Choice of a level and a point.} For $a \in (0,1)$ and almost every $y \in S^{n-1}$, let $N_a(y)$ be the number of points in $G^{-1}(y)\cap\Sigma_a$, counted with sign. By Sard's theorem and the area formula, this number is well defined and finite for almost every $y$, since $\Sigma$ has finite area and the Jacobian of $G$ is at most $1$. Moreover,
\[
\int_{S^{n-1}}N_a\,d\V = \int_{\Sigma_a}G^*(\vol_{S^{n-1}}), \quad \bigg| \int_{\Sigma_a}G^*(\vol_{S^{n-1}}) - \int_{\{\eta>0\}}\eta\,G^*(\vol_{S^{n-1}}) \bigg| \le |U| \le C\veps,
\]
where we used that $\ind_{\Sigma_a}$ and $\eta$  only differ on $U$, that the Jacobian of $G$ is at most $1$, and \eqref{Eq: area U} for $k=0$. 

By Sard's theorem, almost every $a \in (0,1)$ is a regular value of $\eta$. Moreover, since $|\nabla\eta| \le \psi$, the coarea formula and \eqref{Eq: area U} for $k=1$ give
\begin{equation}\label{Eq: level area}
\int_0^1 \HH^{n-2}(\{\eta=a\}) \, da = \int_U |\nabla\eta| \, dA \le \int_U \psi \, dA \le C\veps.
\end{equation}
In particular, $\HH^{n-2}(\{\eta=a\}) < \infty$ for almost every $a \in (0,1)$.

Let $a$ be a regular value of $\eta$ with $\HH^{n-2}(\{\eta=a\}) < \infty$, and let $X$ be a smooth vector field on $S^{n-1}$ with $|X|\le1$. By Stokes' theorem (recall that $B_E$ has no boundary and $\Sigma$ is the smooth part of $B_E$),
\[
\int_{S^{n-1}}N_a\operatorname{div} X\,d \V = \int_{\{\eta=a\}}G^*(\iota_X \vol_{S^{n-1}}) \le C \HH^{n-2}(\{\eta=a\}).
\]
In the case where $\mathcal S_E \neq \emptyset$, so that $\Sigma$ is not closed, we may justify this by a cutoff argument, since $\HH^{n-2}(\mathcal S_E)=0$ and the area of $\Sigma$ in balls of radius $r$ is at most a constant times $r^{n-1}$; the latter claim follows from a standard argument comparing $E$ with the competitor $E \setminus B_r(x)$. Thus, $N_a$ is an integer-valued function of bounded variation with $|DN_a|(S^{n-1}) \le C\HH^{n-2}(\{\eta=a\})$, and \eqref{Eq: level area} gives
\[
\int_0^1|DN_a|(S^{n-1}) \, da \le C\veps.
\]

Let $\vartheta = \vartheta(n)>0$ be a small constant. It follows that away from a set of $a \in (0,1)$ of measure at most $C\veps/ \vartheta$, we have $|DN_a|(S^{n-1}) \le \vartheta$. For such $a$, let $\bar N_a$ be the average of $N_a$ on $S^{n-1}$, and let $d_a$ be an integer closest to $\bar N_a$. Since $N_a$ has integer values, we have $|d_a-\bar N_a| \le |N_a-\bar N_a|$ almost everywhere. Hence, the Poincar\'e inequality gives
\[
\int_{S^{n-1}} |N_a-d_a| \, d\V \le 2 \int_{S^{n-1}}|N_a-\bar N_a|\,d\V \le C|DN_a|(S^{n-1}) \le C \vartheta,
\]
where $C$ depends only on $n$.

Together with \eqref{Eq: red degree}, it follows that by taking $\vartheta$ and $\veps_0$ sufficiently small, we have
\[
|d_a| > \frac{1}{2} -  C(\veps + \vartheta) > 0.
\]
In particular, $d_a \neq 0$. Moreover, $N_a(p) = d_a$ for all $p$ outside a set of measure at most $C\vartheta$. We conclude that the set of all pairs $(a,p) \in (\frac{9}{16},\frac{11}{16})\times S^{n-1}$ with $N_a(p) \neq 0$ has measure at least $c$, where $c$ depends only on $n$. 

Moreover, for almost all pairs $(a,p) \in (\frac{9}{16},\frac{11}{16})\times S^{n-1}$, the following holds:
\begin{equation}\label{Eq: ap}
\begin{gathered}
\text{$p$ is a regular value of $G$ and } p \notin G(\{\eta=a\}),\\
\text{$|G-p|$ is bounded from below by a positive constant on $\{\eta \ge \tfrac{1}{4}\}$ near $\mathcal S_E$.}
\end{gathered}
\end{equation}
For the second line, we use Lemma~\ref{Lem: reduction}~$(iv)$. Namely, the continuous extension of $G$ maps $\mathcal S_E \cap \{\eta \ge \frac{1}{4}\}$ to a compact set of measure zero, and the second line holds for every $p$ outside of this set. For such a pair, we consider the function
\begin{equation}\label{Eq: bhat}
\hat b := \big( |G - p|^2 + (\eta - a)^2 \big)^{\frac{1}{2}} \quad \text{on } \{\tfrac{1}{4} \le \eta \le \tfrac{7}{8}\},
\end{equation}
where $|G - p|$ is the distance in $\R^n$. For all $y \in S^{n-1}$ and $t \in [0,1]$, we have
\[
\int_{9/16}^{11/16}\int_{S^{n-1}}\big( |y-p|^2+(t-a)^2 \big)^{-\frac{n-1}{2}} \, dp \, da \le C,
\]
because the singularity is of order $n-1$ and the domain has dimension $n$. Taking $y = G(x)$, $t = \eta(x)$, and integrating over $(a, p) \in (\tfrac{9}{16}, \tfrac{11}{16}) \times S^{n-1}$, we obtain
\begin{align*}
&\int_{9/16}^{11/16} \int_{S^{n-1}} \int_{\{\frac{1}{4} \le \eta \le\frac{7}{8}\}}\bigg( \frac{\psi}{\hat b} \bigg)^{n-1} dA \, dp \, da\\
& \quad = \int_{\{\frac{1}{4} \le \eta \le \frac{7}{8}\}} \psi^{n-1}\bigg( \int_{9/16}^{11/16}\int_{S^{n-1}}\big( |G-p|^2 + (\eta - a)^2 \big)^{-\frac{n-1}{2}} \, dp \, da \bigg) \, dA\\
& \quad \le C \int_U \psi^{n-1} \, dA \le C \veps
\end{align*}
by Fubini's theorem and \eqref{Eq: area U}. 

Since the set of all pairs with $N_a(p) \neq 0$ has measure at least $c$, we can therefore fix a pair $(a,p)$ which satisfies $N_a(p) \neq 0$, \eqref{Eq: ap}, and
\begin{equation}\label{Eq: psi bhat}
\int_{\{\frac{1}{4} \le \eta \le \frac{7}{8}\}}\bigg( \frac{\psi}{\hat b} \bigg)^{n-1} dA \le C\veps.
\end{equation}
By \eqref{Eq: ap}, $\hat b$ is bounded from below by a positive constant. Indeed, if $\hat b(x_j) \to 0$ for a sequence $x_j$, then $\eta(x_j) \to a$ and $G(x_j) \to p$. By the second line of \eqref{Eq: ap}, the points $x_j$ stay away from $\mathcal S_E$. Thus, after passing to a subsequence, they converge to a point of $\Sigma$ at which $\eta=a$ and $G=p$, which contradicts the first line. 

\emph{Step 2. The map $F$.} From now on, $(a,p) \in (\frac{9}{16},\frac{11}{16})\times S^{n-1}$ is the pair fixed from the previous step. For $s \in [0,1]$ and $y \in S^{n-1}\setminus\{p\}$, set
\begin{equation}\label{Eq: Theta}
\Theta_s(y) := \exp_{-p}\big( (1-s)\exp_{-p}^{-1}(y) \big).
\end{equation}
Thus $\Theta_0 = \Id$, $\Theta_1 \equiv -p$, and $\Theta_s(y)$ moves $y$ to $-p$ along its meridian. We have
\begin{equation}\label{Eq: Theta bounds}
|\partial_s\Theta_s(y)| \le \pi, \quad |d_y\Theta_s| \le \frac{C}{|y-p|}, \quad \dd_{S^{n-1}}(p,\Theta_s(y)) \ge \dd_{S^{n-1}}(p,y).
\end{equation}

Let $\chi_1: \R \to [0,1]$ be a smooth nondecreasing function with $\chi_1=0$ on $(-\infty, \frac{1}{4}]$ and $\chi_1 = 1$ on $[\frac{3}{4}, \infty)$. We set $b := \frac{1}{16}|G-p| \le \frac{1}{8}$ and
\[
F := \Theta_s(G), \quad s := \chi_1\bigg( \frac{a-\eta}{b} \bigg) \quad \text{on } \{\eta > \tfrac{1}{4}\} \cap \{G\neq p\}.
\]
We extend $F$ and $s$ to the rest of $\Sigma$ as follows:
\begin{enumerate}
    \item For $x \in \{\eta > \tfrac{1}{4}\} \cap \{G = p\}$, we set $F(x) := p$ and $s(x) := 0$ if $\eta(x) > a$ and $F(x) := -p$ and $s(x) := 1$ if $\eta(x) < a$; note that $G(x) \neq p$ if $\eta(x) = a$ by \eqref{Eq: ap}.
    \item For $x \in \{\eta \le \tfrac{1}{4}\}$, we set $F(x) := -p$ and $s(x) := 1$. 
\end{enumerate}

It is not difficult to check that $F$ is smooth. We now check $(i)$. 
\begin{itemize}
    \item[-] On $\{\tfrac{1}{4} <\eta \le \tfrac{7}{16}\}$, we have $a-\eta\ge \frac{1}{8} \ge b$, and so $s=1$. Hence, $F = -p$ on $\{\eta \le \tfrac{7}{16}\}$.
    \item[-] On $\{\eta\ge a\}$, we have $s=0$ and $F=G$. Since $\Theta_s$ does not take the value $p$, it follows that
    \[
    F^{-1}(p) = G^{-1}(p)\cap\{\eta\ge a\} = G^{-1}(p)\cap\Sigma_a,
    \]
    where the last equality holds by \eqref{Eq: ap}. In particular, we have $F=G$ near this set. By \eqref{Eq: ap}, this set also stays away from $\mathcal S_E$. Therefore, it is compact, and since $p$ is a regular value of $G$, it is finite. Hence, $p$ is a regular value of $F$, and the number of points in $F^{-1}(p)$, counted with sign, is equal to $N_a(p) \neq 0$.
    \item[-] By \eqref{Eq: ap} and the last inequality in \eqref{Eq: Theta bounds}, the distance of $F$ to $p$ is bounded from below near $\mathcal S_E$.
\end{itemize}

We estimate $dF$. In regions where $s$ is locally equal to $0$ or $1$, we have $F = G$ or $F = -p$, and so $\|dF\|_{\tr}\le n-1$. All other points are contained in $\{0 < a - \eta < b\}$. In this region,  we have
\[
|\nabla s| \le C\bigg( \frac{\psi}{b}+\frac{(a-\eta)|\nabla b|}{b^2} \bigg) \le \frac{C\psi}{b}, 
\]
since $|\nabla \eta| \le \psi$, $|\nabla b|\le n-1$, and $\psi \ge 1$. Since $|G-p|=16b$, the chain rule and \eqref{Eq: Theta bounds} give
\[
\|dF\|_{\tr} \le (n-1)\big( |\partial_s\Theta_s|\,|\nabla s|+|d_y\Theta_s|\,|dG| \big) \le C\bigg( \frac{\psi}{b}+\frac{1}{|G-p|} \bigg) \le \frac{C\psi}{b}.
\]
Since $\hat  b \le 17 b$ in this region, we have shown that either
\begin{equation}\label{Eq: dF}
\|dF\|_{\tr} \le n-1 \quad  \quad \text{or} \quad \quad \|dF\|_{\tr} \le \frac{(n-1)C_1\psi}{\hat b} \; \; \text{and} \; \; \frac{7}{16}<\eta<\frac{11}{16}
\end{equation}
holds at every point of $\Sigma$, for some constant $C_1$ depending only on $n$.

\emph{Step 3. The function $\beta$.} Let $\chi_0: [0,1] \to [0,1]$ be a fixed smooth function with $\chi_0=1$ on $[\frac{7}{16}, \frac{3}{4}]$ and $\chi_0=0$ outside $[\frac{5}{16},\frac{13}{16}]$, and set
\begin{equation}\label{Eq: beta}
\beta := 1 + C_1\chi_0(\eta)^{n-1} \, \frac{\psi}{\hat b}.
\end{equation}
Then $(ii)$ follows from \eqref{Eq: dF}. Since $\hat b$ is bounded from below and $\psi$ and $|\nabla\log\psi|$ are bounded, $\beta$ and $|\nabla\log\beta|$ are bounded. We claim that
\begin{equation}\label{Eq: grad beta}
|\nabla\log\beta| \le C\big( \beta+\psi^{1+\frac{1}{n-1}}+|\nabla\log\psi| \big) \quad \text{on } \{\tfrac{5}{16} \le \eta\le\tfrac{13}{16}\}.
\end{equation}
Since $|\nabla\hat b| \le |dG|+|\nabla\eta| \le 2\psi$, differentiating \eqref{Eq: beta} gives
\[
|\nabla\log\beta| = \bigg|\frac{\nabla \beta}{\beta}\bigg| \le |\nabla\log\psi| + \frac{2\psi}{\hat b} + \frac{C\chi_0^{n-2}|\chi_0'|\psi^2}{\beta\hat b},
\]
where $\chi_0$ and $\chi_0'$ are evaluated at $\eta$. At points with $\chi_0(\eta)=1$, the second term is at most $C\beta$, and the third term vanishes. At points with $\chi_0(\eta)<1$, we have $\eta \notin [\frac{7}{16}, \frac{3}{4}]$, and hence $\hat b\ge|\eta-a|\ge\frac{1}{16}$. Therefore, the second term is at most $C\psi$. As $\hat b\le3$, we have $\beta\ge1+c\,\chi_0^{n-1}\psi$, and the third term is at most
\[
\frac{C\chi_0^{n-2}\psi^2}{1+c\chi_0^{n-1}\psi} = C\psi^{1+\frac{1}{n-1}}\,\frac{(\chi_0^{n-1}\psi)^{\frac{n-2}{n-1}}}{1+c\chi_0^{n-1}\psi} \le C\psi^{1+\frac{1}{n-1}}.
\]
This proves \eqref{Eq: grad beta}.

If $\eta\notin[\frac{5}{16},\frac{13}{16}]$, then $\beta=1$ and $\nabla\beta=0$ and so \eqref{Eq: grad beta} also holds automatically. Therefore, since $\beta\ge1$, we obtain
\[
\frac{\Xi}{\beta} \le \beta+\frac{|\nabla\log\beta|^2}{\beta} \le C\big( \beta+\psi^{\frac{2n}{n-1}}+|\nabla\log\psi|^2 \big)
\]
on $\{\frac{1}{4} \le \eta \le \frac{7}{8}\}$. Since $\beta^{n-1} \le C(1+(\psi/\hat b)^{n-1})$ by definition and $\psi\ge1$, it follows that
\[
\bigg( \frac{\Xi}{\beta} \bigg)^{n-1} \le C\big( \beta^{n-1}+\psi^{2n}+|\nabla\log\psi|^{2n-2} \big) \le C\bigg( \Big(\frac{\psi}{\hat b}\Big)^{n-1}+\psi^{2n}+|\nabla\log\psi|^{2n} \bigg)
\]
on this set. As $\Xi=0$ outside of it, \eqref{Eq: Xi} follows from \eqref{Eq: psi bhat} and \eqref{Eq: red cost}.
\end{proof}

From now on, we assume that $\veps \le \veps_0$ and fix $p$, $F$, and $\beta$ as in Lemma~\ref{Lem: cut map}. If $\Sigma$ is not connected, we replace it by a component on which the number of points in $F^{-1}(p)$, counted with sign, is not zero. In the dimension descent, we will use that $\veps$ is small only through the integral of the function
\begin{equation}\label{Eq: rho Sigma}
\varrho_\Sigma := \hat\chi(\eta)\,\psi^{-2}\big( \psi^2+|\nabla\log\psi|^2 \big)^n + \bigg( \frac{\Xi}{\beta} \bigg)^{n-1}
\end{equation}
on $\Sigma$, where $\hat\chi: [0,1] \to [0,1]$ is a fixed smooth function with $\hat\chi=1$ on $[\frac{1}{16},\frac{3}{16}]$ and $\hat\chi=0$ outside $[\frac{1}{32},\frac{7}{32}]$. Since $\psi \ge 1$, \eqref{Eq: red cost} and \eqref{Eq: Xi} give
\begin{equation}\label{Eq: rho small}
\int_\Sigma\varrho_\Sigma \, dA \le C\veps
\end{equation}
with a constant $C$ depending only on $n$.

\subsection{The manifold at the start of  dimension descent}\label{Subsec: cone}
In Subsections~\ref{Subsec: cone}--\ref{Subsec: surface}, $C  \ge 1$ and $c \in (0,1)$ denote constants that depend only on $n$ and $\sigma$ and may change from line to line. Recall that $\Sigma$, $u$, $Q$, and $\eta$ are given by Lemma~\ref{Lem: reduction}. From the previous subsection, we will use the map $F$, the point $p$, and the function $\beta$ in Lemma~\ref{Lem: cut map}. The map $G$ will not be used anymore in the dimension descent.

In this subsection, we define the $n$-dimensional manifold $N_0$ from which the dimension descent will start. Following \cite{WWXZ}, we set $N_0 := \Sigma\times[-\ell_0, 0]$ for some $\ell_0>0$. Near $\Sigma \times \{0\}$, its metric will be similar to the metric $dr^2 + r^2g_\Sigma$ of the Euclidean cone over $\Sigma$ near $\{r=1\}$. In the model case $\Sigma = S^{n-1}$, the set $\{r \le 1\}$ in this cone is the unit ball in $\R^n$, which is flat and whose boundary has mean curvature $n-1$.

In general, the Euclidean cone over $\Sigma$ has nonnegative scalar curvature if $R_\Sigma \ge (n-1)(n-2)$. By the discussion before Lemma~\ref{Lem: weighted slice}, we only have such a bound for the weighted scalar curvature of $\Sigma$, namely $\cR_\Sigma(\log u) \ge Q$, where $Q > (n-1)(n-2) + \sigma$ on $\{\eta>0\}$. Therefore, it is reasonable to expect that we can also obtain a lower bound on the weighted scalar curvature on $N_0$ by using $\log u$ to define a weight on $N_0$.

Set $\sigma_1 := \frac{\sigma}{16 (n-1)^2} \le 1$ and let $y$ be the solution of
\begin{equation}\label{Eq: ode}
2(n-1)y'+(n-1)(n-2)y^2 = (n-1)(n-2)+ \frac{\sigma}{2}, \quad y(0) = 1 + \sigma_1.
\end{equation}
As long as $|y| \le  1 + \sigma_1$, we have
\[(n - 1)(n - 2)(y^2 - 1) \le 3 (n-1)^2 \sigma_1 = \frac{3 \sigma}{16},\] and thus, by \eqref{Eq: ode}, 
\[y' \ge \frac{5 \sigma}{32 (n-1)}.\] 
Therefore, there is a number $\ell_0>0$ depending only on $n$ and $\sigma$ such that $y$ is defined on $[-\ell_0,0]$ and increases from $y(-\ell_0) = -\sigma_1$ to $y(0) = 1+\sigma_1$. Let
\[
\varpi: [-\ell_0,0] \to (0,\infty), \quad \varpi(t) := \exp\bigg( \int_0^ty(s) \, ds \bigg).
\]
Then $\varpi' = y\varpi$, $\varpi(0)=1$, and $c\le\varpi\le C$.
\begin{Lem}\label{Lem: cone}
Let $g_1$ be a Riemannian metric on $\Sigma$ and let $f_1 \in C^\infty(\Sigma)$. On $N_0 := \Sigma\times[-\ell_0,0]$, consider
\[
g_0 := \varpi(t)^2\big( \beta^{-2}dt^2+g_1 \big), \quad f_0 := f_1+\log\beta,
\]
where we identify functions on $\Sigma$ with their pullbacks to $N_0$ under the projection $N_0 \to \Sigma$. Then
\begin{multline}\label{Eq: cone scal}
R_{N_0} - 2\Delta_{N_0}f_0 - |\nabla^{N_0}f_0|^2\\
= \varpi^{-2}\bigg( R_{g_1} - 2\Delta_{g_1}f_1 - |\nabla f_1|_{g_1}^2 - |\nabla\log\beta|_{g_1}^2 - \Big( (n-1)(n-2)+\frac\sigma2 \Big)\beta^2 \bigg).
\end{multline}
Moreover, for the outward unit normal $\nu$ of $\partial N_0$, we have 
\begin{equation}\label{Eq: cone mean}
H_{\partial N_0}+\partial_\nu f_0 =
\begin{cases}
(n-1)( 1+ \sigma_1)\beta & \text{on } \Sigma\times\{0\},\\
(n-1) \sigma_1 \varpi(-\ell_0)^{-1}\beta & \text{on } \Sigma\times\{-\ell_0\}.
\end{cases}
\end{equation}
\end{Lem}

\begin{proof}
We will apply \eqref{Eq: weighted identity} to each slice $Y = \Sigma\times\{t\}$ in $N_0$ with the unit normal $\nu = \beta\varpi^{-1}\partial_t$ and with $f = f_0$ and $v = \varpi \beta^{-1}$. 

As $t$ increases, the slices move with velocity $\partial_t = v\nu$, so that $L_{f_0} v = \partial_t h$ by Remark~\ref{Rem: L_f v derivative}, where $h = H + \partial_\nu f_0$ as in Lemma~\ref{Lem: weighted slice}.

The metric of $Y$ is $g_Y = \varpi(t)^2 g_1$, and its second fundamental form is
\[
\mathrm{II} = \frac{\beta}{2\varpi}\,\partial_t(\varpi^2g_1) = \beta\varpi'g_1 = \frac{\beta y}{\varpi}\,g_Y.
\]
Since $\partial_\nu f_0=0$, we obtain
\[
h = H = \frac{(n-1)\beta y}{\varpi}, \quad |\mathrm{II}|^2 = \frac{(n-1)\beta^2y^2}{\varpi^2}, \quad \frac{L_{f_0}v}{v} = \frac{\partial_th}{v} = \frac{(n-1)\beta^2(y'-y^2)}{\varpi^2}.
\]
On each $Y$, the function $f_0 + \log v = f_1 + \log\varpi(t)$ differs from $f_1$ by a constant. Therefore, \eqref{Eq: weighted identity} gives
\begin{multline*}
\varpi^{-2}\big( R_{g_1}-2\Delta_{g_1}f_1-|\nabla f_1|_{g_1}^2 \big) = R_{N_0}-2\Delta_{N_0}f_0-|\nabla^{N_0}f_0|^2\\
+ \varpi^{-2}\big( |\nabla\log\beta|_{g_1}^2+(2(n-1)y'+(n-1)(n-2)y^2)\beta^2 \big).
\end{multline*}
In particular, \eqref{Eq: cone scal} follows from \eqref{Eq: ode}. Since the outward unit normal of $\partial N_0$ is $\nu$ on $\Sigma\times\{0\}$ and $-\nu$ on $\Sigma\times\{-\ell_0\}$, we also obtain \eqref{Eq: cone mean} from the identities above. 
\end{proof} 

\subsection{One step of the dimension descent}\label{Subsec: slicing}

In this subsection, for $3 \le d \le n$, we describe how to pass from a manifold $N^d$ with boundary to a hypersurface $Y^{d-1} \subset N$ with boundary $\partial Y \subset \partial N$ in each step of the dimension descent. 

The full descent itself will be carried out in Subsection~\ref{Subsec: surface}, and  will start from the $n$-dimensional manifold $N_0$ constructed in Lemma~\ref{Lem: cone} with $g_1 = g_{\Sigma}$ and $f_1 = \log u$ (at least in the case where $\mathcal S_E = \emptyset$), where $u$ is as in Lemma~\ref{Lem: reduction}~$(i)$, and end in a surface. Roughly speaking, although we have not put this together yet, we have already established three properties for $N_0$:
\begin{enumerate}
    \item a lower bound for a weighted scalar curvature and for a weighted mean curvature, by combining Lemma~\ref{Lem: cone} with Lemma~\ref{Lem: reduction}~$(i)$ and Lemma~\ref{Lem: cut map}~$(ii)$;
    \item the existence of a map of nonzero degree from the boundary $\partial N_0$ to a sphere, by taking the map $F$ on $\Sigma \times \{0\}$ and the point map $-p$ on $\Sigma \times \{-\ell_0\}$, where $F$ and $p$ are from Lemma~\ref{Lem: cut map};
    \item an integral bound for the function $\varrho_\Sigma$ in terms of the small cost of the original test, by \eqref{Eq: rho small}.
\end{enumerate}
These are the three properties that we want to pass from $N$ to $Y$ in each stage of the descent, in a form to be made precise in the next lemma. As in \cite{WWXZ}, $Y$ will be given by the boundary of a minimizer of a weighted version of $\mathcal A_h$ with an additional boundary term, which prescribes the angle between $Y$ and $\partial N$, see \eqref{Eq: capillary functional}. Such hypersurfaces are called capillary $\mu$-bubbles after \cite{G23}. In contrast to \cite{WWXZ}, we will have to construct a whole family of minimizers as in Subsection~\ref{Subsec: moving bubbles}. This allows us to choose $Y$ such that 
an integral bound as in (3), i.e., a version of \eqref{Eq: rho small}, continues to hold on $Y$.

In general, the capillary $\mu$-bubble $Y$ may have a singular set, which will be removed before $Y$ becomes the ambient manifold $N$ in the next step of the dimension descent. Therefore, we allow $N$ to be noncompact. However, $N$ will always be complete, since we will change the metric of $Y$ so that points near the singular set are sent to infinity, see Subsection~\ref{Subsec: singular}. This is important, since completeness is needed for the existence of capillary $\mu$-bubbles. In Subsection~\ref{Subsec: singular}, we will see that this change of the metric also preserves the properties we wanted to pass to $Y$, up to constants.

For $e \in S^{d-1}$, we identify the equator of $S^{d-1}$ orthogonal to $e$ with $S^{d-2}$ and denote by
\[
\mathrm{pr}_e: S^{d-1}\setminus\{\pm e\} \to S^{d-2}, \quad \mathrm{pr}_e(y) := \frac{y-\langle y,e\rangle e}{|y-\langle y,e\rangle e|}
\]
the projection along the meridians through $\pm e$.

\begin{Lem}[Slicing]\label{Lem: slicing}
Let $3\le d\le n$ and let $(N^d,g_N)$ be a complete oriented Riemannian manifold with nonempty boundary. We denote by $\bar \nu$ the outward unit normal of $\partial N$ and by $H_{\partial N}$ the mean curvature of $\partial N$ with respect to $\bar \nu$. Let $f,q \in C^\infty(N)$ with $q>0$, let $F: \partial N \to S^{d-1}$ be a smooth map, let $\lambda > 1$, and let $\varsigma: \partial N \to \R$ be a continuous function such that the $f$-weighted mean curvature of $\partial N$ satisfies
\begin{equation}\label{Eq: slicing mean}
H_{\partial N} + \partial_{\bar\nu} f \ge \lambda\|dF\|_{\tr}+\varsigma, \quad \varsigma>q \quad \text{on } \partial N.
\end{equation}
Suppose that there are a point $e \in S^{d-1}$ and a compact set $\cK \subseteq N$ such that $F=-e$ on $\partial N\setminus\cK$. Then the degree of $F$, i.e., the number of points in $F^{-1}(y)$, counted with sign, for a regular value $y\neq-e$, is well defined, and we suppose that $\deg F\neq0$. Let $\varrho\ge0$ be a continuous function with compact support on $N$ and let $1 \le \lambda' <\lambda$.

Then there are a compact set $Y\subset N$, a closed subset $\mathcal S\subset Y$, and a positive function $v$ on $Y^{\mathrm{reg}} := Y \setminus \mathcal S$ with the following properties.
\begin{enumerate}
    \item[$(i)$] The set $Y^{\mathrm{reg}}$ is a smooth oriented hypersurface with boundary $\partial Y^{\mathrm{reg}} = Y^{\mathrm{reg}} \cap \partial N$, $\mathcal S$ is the smallest closed set with this property, and $v \in C^\infty(Y^{\mathrm{reg}})$. If $d\le 4$, then $\mathcal S = \emptyset$. If $d\ge5$, then the Hausdorff dimension of $\mathcal S$ is at most $d-5$.
    \item[$(ii)$] On $Y^{\mathrm{reg}}$, we have
    \begin{align}\label{Eq: slicing scal}
    \begin{split}
    \cR_Y(f+\log v) \ge \cR_N(f)-\ind_{N\setminus\cK}-q^2-&2|\nabla^Nq|+\frac{2q}{v}\\
    &+(1+a_{d-1})\big| \nabla^Y\log v+a_d\nabla^Yf \big|^2.
    \end{split}
    \end{align}
    \item[$(iii)$] We have $F\neq\pm e$ on $Y\cap\partial N$, and $\hat F := \mathrm{pr}_e \circ F: \partial Y^{\mathrm{reg}} \to S^{d-2}$ satisfies
    \begin{equation}\label{Eq: slicing boundary}
    H_{\partial Y}+\partial_{\nu_{\partial Y}}(f+\log v) \ge \lambda'\|d\hat F\|_{\tr}+\varsigma-q \quad \text{on } \partial Y^{\mathrm{reg}},
    \end{equation}
    where $\nu_{\partial Y}$ is the outward unit normal of $\partial Y^{\mathrm{reg}}$ in $Y^{\mathrm{reg}}$, and $H_{\partial Y}$ is the mean curvature of $\partial Y^{\mathrm{reg}}$ in $Y^{\mathrm{reg}}$ with respect to $\nu_{\partial Y}$.
    \item[$(iv)$] We have $\int_{Y^{\mathrm{reg}}}\varrho v\,dA \le 2\int_N\varrho\, d\V_{g_N}$.
    \item[$(v)$] For almost every $y \in S^{d-2}$, the number of points in $\hat F^{-1}(y)$, counted with sign, is equal to $\deg F$ up to a sign that does not depend on $y$.
    \item[$(vi)$] The set $Y$ is a weighted capillary $\mu$-bubble. More precisely, $Y$ is the closure of $\partial\Omega \cap \mathring N$, where $\Omega$ is a minimizer of a functional of the form \eqref{Eq: capillary functional} such that $h_c$ and $\theta$ are smooth near $Y$ and $0< \theta <\pi$ on $Y \cap \partial N$.
\end{enumerate}
\end{Lem}

\begin{Rem}
In the next step of the dimension descent, $Y^{\mathrm{reg}}$, $f+\log v$, $\hat F$, $\varrho v$ will play the roles of $N$, $f$, $F$, $\varrho$ respectively, after we have changed the metric near $\mathcal S$. Roughly speaking, $\varrho$ should be thought of as the function $\varrho_\Sigma$ in \eqref{Eq: rho Sigma} keeping track of the (small) cost at the present level of the descent.
\end{Rem}

\begin{proof}
We first explain how $Y$ is constructed. For every $c \in (0,1)$, we will find a set $\Omega_c \subseteq N$ that minimizes the functional in \eqref{Eq: capillary functional} below. We will show that this family of hypersurfaces satisfies the assumptions \ref{B1}--\ref{B4} of Subsection~\ref{Subsec: moving bubbles} and choose $Y$ to be one of the hypersurfaces $Y_c$. The functional allows us to prescribe the two functions in  \eqref{Eq: cap prescribe} of \ref{B2} in this construction, namely $h_c$, which is equal to $H + \partial_\nu f$ on $Y_c$, and $\theta$, which is the angle between $Y_c$ and $\partial N$. We choose $\theta$ in Step~1 and $h_c$ in Steps~2 and 3. 

\emph{Step 1. The prescribed angle on the boundary.} As in \cite[Section 4.1]{WWXZ}, we would like to choose $\theta$ to be the distance of $F$ to $e$, i.e., the function $\theta_F := \dd_{S^{d-1}}(e, F): \partial N \to [0, \pi]$. However, $\theta_F$ is in general not smooth at the points where $F = \pm e$. 

Choose a small $0 < r_0 \ll \pi/2$ such that $r_0$ and $\pi-r_0$ are regular values of $\theta_F$. Since $\lambda' < \lambda$, there is a smooth nondecreasing function $\vartheta: [0,\pi] \to [0,\pi]$ with
\begin{gather*}
\vartheta=0 \text{ on } [0,r_0], \quad \vartheta>0 \text{ on } (r_0,  \pi], \quad \vartheta(\pi-s) = \pi - \vartheta(s),\\
\vartheta(s) \le s \text{ for } s \le \tfrac{\pi}{2}, \quad \vartheta'\le\tfrac{\lambda}{\lambda'},
\end{gather*}
for $r_0$ sufficiently small. Let $\Upsilon: S^{d-1} \to S^{d-1}$ be the map that moves every point along its meridian from distance $s$ to distance $\vartheta(s)$ from $e$. It is smooth and homotopic to the identity. It stretches the meridians by $\vartheta'(s)  \le \frac{\lambda}{\lambda'}$ and the orthogonal directions by $\frac{\sin \vartheta(s)}{\sin s}\le1$. Therefore, the map $\tilde F := \Upsilon \circ F$ satisfies
\begin{equation}\label{Eq: collapsed F}
\lambda\|dF\|_{\tr} \ge \lambda'\|d\tilde F\|_{\tr}, \quad \deg\tilde F = \deg F, \quad \mathrm{pr}_e\circ\tilde F = \mathrm{pr}_e\circ F \text{ where } \tilde F\neq\pm e.
\end{equation}
Let $\theta := \dd_{S^{d-1}}(e,\tilde F) = \vartheta(\theta_F)$. This is a smooth function on $\partial N$. The sets
\begin{equation}\label{Eq: A0Api}
A_0 := \{\theta=0\} = \{\theta_F \le r_0\}, \quad A_\pi := \{\theta=\pi\} = \{\theta_F \ge \pi-r_0\}
\end{equation}
satisfy $A_0 \subseteq \cK$ and $\partial N\setminus\cK \subseteq A_\pi$ by our assumption on $\cK$.

\emph{Step 2. The potential.} The prescribed weighted mean curvature $h_c$ will be of the form $cq + \Psi$, where $\Psi \le 0$ does not depend on $c$. If $N$ is compact, we set $\mathcal O := N$ and $\Psi := 0$. Otherwise, we choose a nontrivial $\Psi$ to keep the sets $\Omega_c$ in a common compact subset of $N$. More precisely, we will choose a relatively compact open set $\mathcal O \subset N$ such that $\Psi$ tends to $-\infty$ on its boundary. The minimization of our functional will then be carried out over $\mathcal O.$ The same idea underlies the shielding principle of Lesourd, Unger, and Yau \cite{LUY24}, see also \cite{BW26}.

Since $N$ is complete, there exists a smooth proper function $\mathsf r: N \to [0, \infty)$ with $|\nabla^N \mathsf r| \le 1$, see \cite[Lemma 4.1]{WWXZ}. By the proof of \cite[Lemma 4.2]{WWXZ}, there exist $t_1 > 0$ and a smooth nondecreasing $\Phi_1: (-\infty, t_1) \to [0, \infty)$ such that 
\[
\Phi_1 = 0 \; \; \text{on $(-\infty,0]$}, \quad \quad \Phi_1(t) \to \infty \; \; \text{as $t \to t_1$,} \quad \quad 2\Phi_1' \le \frac{\Phi_1^2}{2(n+1)}+1.
\]
Let $t_0$ be such that $\cK \subset \{\mathsf r < t_0\}$ and $t_0 + t_1$ is a regular value of $\mathsf r$, and set
\[
\mathcal O := \{\mathsf r<t_0+t_1\}, \quad \Psi := -\Phi_1(\mathsf r-t_0).
\]
Then $\mathcal O$ is relatively compact, and $\Psi$ is smooth on $\mathcal O$, vanishes near $\cK$, and tends to $-\infty$ at $\partial \mathcal O$. Moreover, we have
\begin{equation}\label{Eq: Psi}
2|\nabla^N\Psi| \le \frac{\Psi^2}{2(n+1)}+1.
\end{equation}

\emph{Step 3. The functional $\mathcal B_c$.} For $c \in (0,1)$, let \[
h_c := cq+\Psi \quad \text{on $\mathcal O$}.\] For sets $\Omega \subseteq \mathcal O$ of finite perimeter, we denote by $\partial^* \Omega$ the reduced boundary of $\Omega$ and $\nu$ its outward unit normal.  We take the reduced boundary $\partial^* \Omega$ in a slightly larger manifold containing $N$, so that $\partial^* \Omega$ may also contain points of $\partial N$.

Consider the weighted functional
\begin{equation}\label{Eq: capillary functional}
\mathcal B_c(\Omega) := \int_{\partial^* \Omega \cap  \mathring N} e^f \,d\HH^{d-1} - \int_\Omega e^f h_c \, d\V_{g_N} - \int_{\partial^*\Omega \cap\partial N}e^f\cos\theta\,d\HH^{d-1}.
\end{equation}
Since $h_c \le q$ and $\overline{\mathcal O}$ is compact, we have
\[
\mathcal B_c(\Omega) \ge \int_{\partial^*\Omega\cap\mathring N}e^f\,d\HH^{d-1} - \int_{\mathcal O}e^fq\,d\V_{g_N} - \int_{\partial N\cap\overline{\mathcal O}}e^f\,d\HH^{d-1},
\]
where the last two integrals are finite and do not depend on $\Omega$. In particular, $\mathcal B_c$ is bounded from below. Moreover, since $\mathcal B_c(\emptyset) = 0$ and $e^f$ is bounded from below by a positive constant on $\overline{\mathcal O}$, the area of $\partial^*\Omega \cap \mathring N$ is bounded along a minimizing sequence. The area of $\partial^*\Omega \cap \partial N$ is at most the area of $\partial N \cap \overline{\mathcal O}$. Hence, by  BV compactness, a subsequence converges in $L^1$ to a set $\Omega_c$ of finite perimeter. 

We claim $\Omega_c$ is a minimizer of $\mathcal B_c$. It remains to show that $\mathcal B_c$ is lower semicontinuous. We note that the third term is not by itself lower semicontinuous, but its sum with the first term is. To see this, let $X$ be a smooth vector field on $N$ with $|X| \le 1$ and $X = \cos\theta\, \bar\nu$ on $\partial N\cap\overline{\mathcal O}$. By the divergence theorem,
\[
\mathcal B_c(\Omega) = \int_{\partial^*\Omega\cap\mathring N}e^f(1+\langle X,\nu\rangle)\,d\HH^{d-1} - \int_\Omega\big( e^fh_c+\operatorname{div}(e^fX) \big)\,d\V_{g_N},
\]
where $\bar \nu$ is the outward unit normal of $\partial N$. Since $1+\langle X, \nu\rangle \ge0$, the first term is lower semicontinuous with respect to $L^1$-convergence by Reshetnyak's theorem. The second term is lower semicontinuous by Fatou's lemma. Therefore, $\mathcal B_c$ has a minimizer $\Omega_c$.

\emph{Step 4. Barriers.} Let $Y_c$ be the closure of $\partial \Omega_c \cap \mathring N$. To apply Lemma~\ref{Lem: moving bubbles} to $Y_c$, we need to verify that $\theta$ takes values in $(0, \pi)$ on $Y_c \cap \partial N$ and that $h_c$ is smooth near $Y_c$, as required by \ref{B2}. Therefore, we need the hypersurfaces $Y_c$ to stay away from the points such that $\theta \in \{0, \pi\}$, as well as from $\partial \mathcal O$. 

More precisely, let $A_0 = \{\theta = 0\}$ and $A_\pi = \{\theta = \pi\}$ as in \eqref{Eq:  A0Api}. We claim that there are a compact subset of $\mathcal O$ and neighborhoods $\cU_0$ of $A_0$ and $\cU_\pi$ of $A_\pi \cap \overline{\mathcal O}$ in $N$, all independent of $c$, such that every $\Omega_c$ is contained in the compact set, contains $\cU_0$, and is disjoint from $\cU_\pi$.

For a smooth vector field $Z$ on an open subset of $N$, define the $f$-weighted divergence by 
\[\operatorname{div}_fZ := e^{-f} \operatorname{div}(e^f Z) = \operatorname{div}(Z) + \langle \nabla f, Z \rangle.\]

We first consider $A_0$. Since $r_0$ chosen in Step 1 is a regular value of $\theta_F$ and $A_0 = \{\theta_F \le r_0\}$ is compact, there exist $C_1, s_0 > 0$ such that 
\[
C_1 |\nabla^{\partial N} \theta_F| \ge 2 \; \; \text{on $\{r_0 \le \theta_F \le r_0 + s_0\}$}.
\]
For $s \in (0,s_0),$ define the function $\zeta_s: \{\theta_F < r_0 + s_0\} \to \R$ by 
\[
\zeta_s := C_1 \int_{\theta_F}^{r_0 + s} \vartheta(r)\,dr,
\]
where $\vartheta$ is as in Step 1. 

This function is smooth, constant on $A_0$, positive on $\{\theta_F < r_0+s\}$ and zero on $\{\theta_F = r_0+s\}$. On $\{\theta_F \le r_0 +s\}$, the norm of its gradient satisfies
\begin{equation}\label{Eq: barrier slope}
|\nabla^{\partial N}\zeta_s| = C_1\vartheta(\theta_F)|\nabla^{\partial N}\theta_F| \ge 2\theta \ge \tan\theta
\end{equation}
for small $s$. Moreover, since $\vartheta$ is smooth and vanishes on $[0,r_0]$, the $C^2$-norm of $\zeta_s$ on $\{\theta_F < r_0 + s\}$ tends to zero as $s \to 0$.

Let $t := \dd_N(\cdot, \partial N)$ and let $\delta_0 > 0$ be small. Using the normal coordinates of $\partial N$, we may identify a collar neighborhood of $\{\theta_F < r_0 + s_0\}$ in $N$ with $\{\theta_F < r_0 + s_0\} \times [0, \delta_0)$, where $t$ is the second coordinate. We now extend each $\zeta_s$ to this neighborhood using this identification, via pullback, and define the unit vector field 
\[
Z_s := \frac{\nabla(\zeta_s-t)}{|\nabla(\zeta_s-t)|}
\]
on this collar neighborhood. For small  $s$, we consider
\[
\cU_s := \{t < \zeta_s\}, 
\]
which is a neighborhood of $A_0$ whose closure $\{t \le \zeta_s\}$ is contained in the collar neighborhood.  

On $\partial N$, we have $\bar\nu = -\nabla t$. Since  $\langle \nabla \zeta_s, \nabla t \rangle = 0$ by construction, it follows from \eqref{Eq: barrier slope} that
\[\langle Z_s,\bar\nu\rangle = (1+|\nabla^{\partial N}\zeta_s|^2)^{-\frac{1}{2}} \le \cos \theta \quad \text{on $\overline{\cU}_s \cap \partial N$}.\]

On $\partial\cU_s \cap \mathring N = \{t = \zeta_s\}$, the outward unit normal of $\cU_s$ is $-Z_s$. As $s \to 0$, the $C^1$-norm of $Z_s+\nabla t$ on $\cU_s$ tends to zero, and therefore $\operatorname{div}_fZ_s + \operatorname{div}_f\nabla t$ tends to zero uniformly on $\cU_s$. 

On $A_0$, we have $-\operatorname{div}_f\nabla t = H_{\partial N}+\partial_{\bar\nu}f > 0$ by \eqref{Eq: slicing mean}. Moreover, since $A_0 \subseteq \cK$ and $\Psi$ vanishes near $\cK$, we have $h_c = cq \ge 0$ near $A_0$. Since $\cU_s$ shrinks to $A_0$ as $s \to 0$, we may therefore fix $s$ independently of $c$ such that
\[
\operatorname{div}_f Z_s  + h_c > 0 \quad \text{ on $\cU_s$}.
\]

Let $D := \cU_s\setminus\Omega_c$. The divergence theorem for $e^fZ_s$ on $D$ gives
\begin{multline*}
\int_{\partial^*D\cap\partial\cU_s\cap\mathring N}e^f\,d\HH^{d-1} \le \int_{\partial^*\Omega_c\cap\cU_s\cap\mathring N}e^f\,d\HH^{d-1}\\
+ \int_{\partial^*D\cap\partial N}e^f\langle Z_s,\bar\nu\rangle\,d\HH^{d-1} - \int_De^f\operatorname{div}_fZ_s\,d\V_{g_N}.
\end{multline*}
Inserting this into the definition of $\mathcal B_c$, we obtain
\[
\mathcal B_c(\Omega_c\cup\cU_s)-\mathcal B_c(\Omega_c) \le \int_{\partial^*D\cap\partial N}e^f\big( \langle Z_s,\bar\nu\rangle-\cos\theta \big)\,d\HH^{d-1} - \int_De^f\big( \operatorname{div}_fZ_s+h_c \big)\,d\V_{g_N}.
\]
The first integral is nonpositive and the integrand of the second is positive. Since $\Omega_c$ is a minimizer, it follows that $D$ is null. This proves the claim for $A_0$.

The claim for $A_\pi$ is proved in the same way, by comparing $\Omega_c$ with $\Omega_c\setminus\cU_s$. Here $\theta$ is replaced by $\pi-\theta$ and $h_c$ by $-h_c$, and we use that $H_{\partial N}+  \partial_{\bar\nu}f-h_c \ge \varsigma-q>0$ on $A_\pi\cap\overline{\mathcal O}$ and that $h_c \le q$ on $\mathcal O$. 

Finally, if $N$ is not compact, let $\mathcal O_s := \{\mathsf r<t_0+t_1-s\}$ and let $X_1 := \nabla\mathsf r/|\nabla\mathsf r|$ near $\partial\mathcal O$. Since $\cos\theta=-1$ on $\partial N$ near $\partial\mathcal O$, the divergence theorem for $e^fX_1$ on $D' := \Omega_c\setminus\mathcal O_s$ gives in the same way
\[
\mathcal B_c(\Omega_c\cap\mathcal O_s)-\mathcal B_c(\Omega_c) \le \int_{D'}e^f\big( h_c-\operatorname{div}_fX_1 \big)\,d\V_{g_N}.
\]
Since $h_c\le q+\Psi$ tends to $-\infty$ at $\partial\mathcal O$, the integrand is negative if $s$ is sufficiently small, independently of $c$. Hence, $D'$ is a null set and $\Omega_c\subseteq\mathcal O_s$.

\emph{Step 5. Regularity and choice of $c$.} We verify the assumptions of Subsection~\ref{Subsec: moving bubbles} with $I=I_0=(0,1)$. By Step 4, all sets $\Omega_c$ are contained in one compact subset of $\mathcal O$, and we have $0<\theta<\pi$ on $Y_c\cap\partial N$. 

With respect to the metric $e^{2f/(d-1)}g_N$, \eqref{Eq: capillary functional} is the unweighted capillary functional with a smooth prescribed function. By the interior regularity as in Theorem~\ref{Thm: Ah min reg 37} and the boundary regularity of De Philippis--Maggi \cite{DPM15} and Chodosh--Edelen--Li \cite{CEL25}, there exists a closed set $\mathcal S_c\subset Y_c$, which is empty if $d - 1 \le 3$ and of Hausdorff dimension at most $(d-1)-4$ in general, such that $Y_c \setminus \mathcal S_c$ is a smooth hypersurface with boundary in $\partial N$, and $\Omega_c$ is open and lies locally on one side of it, see also \cite[Lemma 4.4]{WWXZ}. We choose $\mathcal S_c$ as small as possible. This gives \ref{B1}. As before, let $\nu$ be the unit normal of $Y_c\setminus\mathcal S_c$ pointing out of $\Omega_c$. The first variation formula gives
\[
H + \partial_\nu f = h_c \text{ on } Y_c\setminus\mathcal S_c, \quad \langle\nu,\bar\nu\rangle = -\cos\theta \text{ on } \partial(Y_c\setminus\mathcal S_c),
\]
which is \ref{B2} with $q_c = q$.

For \ref{B3}, let $c<c'$. We compare $\Omega_c$ with $\Omega_c\cap\Omega_{c'}$, and $\Omega_{c'}$ with $\Omega_c\cup\Omega_{c'}$. The sum of the perimeters of the two new sets is at most the sum of the perimeters of $\Omega_c$ and $\Omega_{c'}$, and the integrals over $\partial N$ cancel. Therefore, the minimality of $\Omega_c$ and $\Omega_{c'}$ gives
\[
(c'-c)\int_{\Omega_c\setminus\Omega_{c'}}e^fq\,d\V_{g_N} \le 0,
\]
and so $\Omega_c \subseteq \Omega_{c'}$. Finally, \ref{B4} holds because, by the same regularity theory, $L^1$-convergence of minimizers implies smooth convergence near compact subsets of the regular part.

We now choose $c$. The function $V_\varrho(c) = \int_{\Omega_c}\varrho\,d\V_{g_N}$ is nondecreasing with values in $[0,\int_N\varrho\,d\V_{g_N}]$, so that its derivative is at most $2\int_N \varrho\, d\V_{g_N}$ on a subset of $(0,1)$ of positive measure. By Lemma~\ref{Lem: moving bubbles}, we can choose $c$ in this subset such that there is a positive function $v \in C^\infty(Y_c\setminus\mathcal S_c)$ with the properties in this lemma. We fix $c$ and $v$ and set $\Omega := \Omega_c$, $Y := Y_c$, and $\mathcal S := \mathcal S_c$. This proves $(i)$, $(iv)$, and $(vi)$.

\emph{Step 6. Scalar curvature.} By Lemma~\ref{Lem: moving bubbles}~$(i)$, we have $L_fv = (\partial_\nu h_c)v+q$. Thus, \eqref{Eq: weighted ineq} gives
\[
\cR_Y(f+\log v) \ge \cR_N(f)+\frac{h_c^2}{n+1}+2\partial_\nu h_c+\frac{2q}{v}+(1+a_{d-1})\big| \nabla^Y\log v+a_d\nabla^Yf \big|^2.
\]
Since $h_c^2 = (cq+\Psi)^2 \ge \frac{1}{2} \Psi^2 - q^2$ and $\Psi=0$ near $\cK$, \eqref{Eq: Psi} implies
\[
\frac{h_c^2}{n+1}+2\partial_\nu h_c \ge \frac{\Psi^2}{2(n+1)}-q^2-2|\nabla^Nq|-2|\nabla^N\Psi| \ge -q^2-2|\nabla^Nq|-\ind_{N\setminus\cK}.
\]
This proves $(ii)$.

\emph{Step 7. Boundary.} We have $0< \theta < \pi$ on $Y\cap\partial N$ so $F \neq \pm e$ on this set. Let $x \in \partial Y^{\mathrm{reg}}$, let $e'$ be the unit tangent vector of the meridian at $\tilde F(x)$ pointing away from $e$, and let $\bar n$ be as in Lemma~\ref{Lem: moving bubbles}~$(ii)$. We claim that
\begin{equation}\label{Eq: trace projection}
\|d\tilde F\|_{\tr} \ge |\langle\nabla^{\partial N}\theta,\bar n\rangle| + \sin\theta\,\|d \hat F\|_{\tr} \quad \text{at } x.
\end{equation}
Indeed, $d\,\mathrm{pr}_e$ vanishes on $e'$ and is $\frac{1}{\sin\theta}$ times an isometry on the orthogonal complement of $e'$. Hence, there are orthonormal bases $w_1,\dots,w_{d-2}$ of $T_x\partial Y$ and $w_1',\dots,w_{d-2}'$ of this complement such that
\[
\sin\theta\,\|d\hat F\|_{\tr} = \sum_{i=1}^{d-2}\langle d\tilde F(w_i),w_i'\rangle.
\]
Moreover, we have $\langle d\tilde F(\bar n),e'\rangle = \langle\nabla^{\partial N}\theta,\bar n\rangle$. Since the trace norm of a linear map $A$ is at least $\sum_i\langle Az_i,z_i'\rangle$ for any orthonormal bases $(z_i)$ and $(z_i')$, \eqref{Eq: trace projection} follows by adding $\pm\bar n$ and $e'$ to these bases.

By \eqref{Eq: slicing mean}, \eqref{Eq: collapsed F}, and \eqref{Eq: trace projection}, we have
\[
H_{\partial N}+\partial_{\bar\nu}f-\langle\nabla^{\partial N}\theta,\bar n\rangle \ge \lambda'\sin\theta\,\|d\hat F\|_{\tr}+\varsigma.
\]
As $\theta=\pi$ on $\partial N\setminus\cK$, we have $Y\cap\partial N\subseteq\cK$, and hence $h_c\cos\theta = cq\cos\theta\ge-q$ on $\partial Y^{\mathrm{reg}}$. Now \eqref{Eq: boundary identity} gives
\[
H_{\partial Y} + \partial_{\nu_{\partial Y}}(f+\log v) \ge \lambda' \|d\hat F\|_{\tr} + \frac{\varsigma-q}{\sin\theta},
\]
and $(iii)$ follows since $\varsigma>q$.

\emph{Step 8. Degree.} Let $\cW := \Omega\cap\partial N$. By Step 4, $\cW$ contains a neighborhood of $A_0 = \tilde F^{-1}(e)$ in $\partial N$, and its closure is compact and disjoint from $A_\pi = \tilde F^{-1}(-e)$. Away from $\mathcal S$, the boundary of $\cW$ in $\partial N$ is $\partial Y^{\mathrm{reg}}$. Let $U$ be a small ball around $e$ whose preimage $\tilde F^{-1}(U)$ is relatively compact in $\cW$, and let $\omega$ be a $(d-1)$-form on $S^{d-1}$ with support in $U$ and $\int_{S^{d-1}}\omega=1$. There is a smooth form $\alpha$ on $S^{d-1}\setminus\{-e\}$ with $d\alpha=\omega$. It is closed outside of $U$, and its integral over the equator is $\pm1$. Hence, for every $(d-2)$-form $\omega'$ on $S^{d-2}$ with integral $1$, there is a form $\alpha'$ such that $\alpha = \pm\mathrm{pr}_e^*\omega'+d\alpha'$ on $S^{d-1}\setminus(\{-e\}\cup U)$. By Stokes' theorem,
\begin{equation}\label{Eq: degree slice}
\deg F = \deg\tilde F = \int_{\cW}\tilde F^*\omega = \pm\int_{\partial Y^{\mathrm{reg}}}\tilde F^*\alpha = \pm\int_{\partial Y^{\mathrm{reg}}}\hat F^*\omega'.
\end{equation}
If $\mathcal S\cap\partial N\neq\emptyset$, this is justified by a cutoff argument, because $\mathcal S$ has dimension at most $d-5$ and the $(d-2)$-dimensional area of $\partial Y^{\mathrm{reg}}$ in balls of radius $r$ is at most a constant times $r^{d-2}$, see the proof of \cite[Corollary 5.6]{WWXZ}. Since $\omega'$ was arbitrary, $(v)$ follows from the area formula.
\end{proof}

\subsection{Removing singular sets}\label{Subsec: singular}

In this subsection, we remove the singular sets which may occur in the dimension descent. There are two types:
\begin{enumerate}
    \item the singular set $\mathcal S_E$ of the minimizing $\mu$-bubble $B_E$, which may be nonempty if $n \ge 8$. In this case, we have to change the metric of $\Sigma$ before we construct the manifold $N_0$ in Lemma~\ref{Lem: cone};
    \item the singular set $\mathcal S$ of the weighted capillary $\mu$-bubble $Y$ in Lemma~\ref{Lem: slicing}, which may be nonempty if $d \ge 5$. In this case, we have to change the metric of $Y^{\mathrm{reg}}$ before we can apply Lemma~\ref{Lem: slicing} to it in the next step of the descent.
\end{enumerate}
If there are no singular sets, for example if $d \le 4$, then nothing has to be changed, and the results of this subsection are trivial.

As in \cite{WWXZ}, we multiply the metric by a conformal factor which tends to infinity at the singular set, see also \cite{BHHSZ26, BW26} for earlier versions of this argument. If the conformal factor grows sufficiently fast, then the singular set is sent to infinity, i.e., the regular part is complete with respect to the new metric. Moreover, we will choose the conformal factor such that the weighted scalar curvature and the weighted mean curvature of the boundary become large near the singular set. This allows us to make the maps to the sphere constant near the singular set, as required in Lemma~\ref{Lem: slicing}. In the next subsection, we will only use Lemma~\ref{Lem: blow up Sigma} and Lemma~\ref{Lem: blow up slice}.

In this subsection, the constants $C \ge 1$ and $c \in (0,1)$ may also depend on $\Sigma$, $Y$, and the given functions and maps on them, but not on the parameters $\zeta$ and $\delta$ below.

We first compute how the weighted curvatures change under a conformal change of the metric, if we adjust the weight accordingly.

\begin{Lem}\label{Lem: conformal}
Let $(Y^k,g)$ be a Riemannian manifold, possibly with boundary, let $f,w \in C^\infty(Y)$ with $w>0$, and let $a \in \R$ and $\alpha>0$. Set
\[
\tilde g := w^{2\alpha}g, \quad \tilde f := f-(k-2)\alpha\log w.
\]
Then
\begin{multline}\label{Eq: conformal scal}
w^{2\alpha}\big( R_{\tilde g}-2\Delta_{\tilde g}\tilde f-(1-a)|\nabla\tilde f|_{\tilde g}^2 \big) = R_g-2\Delta_gf-(1-a)|\nabla f|_g^2-2 \alpha \frac{\Delta_gw}{w}\\
-2a\alpha(k-2) \langle \nabla f,\nabla\log w \rangle_g + \alpha^2\bigg( \frac{2}{\alpha} - (k-2) + a(k-2)^2 \bigg) |\nabla\log w|_g^2.
\end{multline}
Moreover, the mean curvatures and the outward unit normals $\nu$ and $\tilde\nu$ of $\partial Y$ with respect to $g$ and $\tilde g$ satisfy
\begin{equation}\label{Eq: conformal mean}
w^\alpha\big( H_{\tilde g}+\partial_{\tilde\nu}\tilde f \big) = H_g+\partial_\nu f+\alpha\frac{\partial_\nu w}{w}.
\end{equation}
\end{Lem}

\begin{proof}
Set $\phi := \alpha\log w$, so that $\tilde g = e^{2\phi}g$ and $\tilde f = f-(k-2)\phi$. By the standard formulas for conformal changes, we have
\begin{align*}
e^{2\phi}R_{\tilde g} &= R_g-2(k-1)\Delta_g\phi-(k-1)(k-2)|\nabla\phi|_g^2,\\
e^{2\phi}\Delta_{\tilde g}\tilde f &= \Delta_g\tilde f+(k-2)\langle\nabla\phi,\nabla\tilde f\rangle_g,\\
e^\phi H_{\tilde g} &= H_g+(k-1)\partial_\nu\phi.
\end{align*}
Since $e^\phi\partial_{\tilde\nu}\tilde f = \partial_\nu f-(k-2)\partial_\nu\phi$, the last formula gives \eqref{Eq: conformal mean}. Inserting $\tilde f = f-(k-2)\phi$ into the first two formulas, we see that the left hand side of \eqref{Eq: conformal scal} is equal to
\begin{multline*}
R_g-2\Delta_gf-(1-a)|\nabla f|_g^2-2\Delta_g\phi\\
-2a(k-2)\langle\nabla f,\nabla\phi\rangle_g+\big( a(k-2)^2-(k-2) \big)|\nabla\phi|_g^2,
\end{multline*}
and \eqref{Eq: conformal scal} follows from $\Delta_g\phi = \alpha\big( \frac{\Delta_gw}{w}-|\nabla\log w|_g^2 \big)$.
\end{proof}

We apply this to $\Sigma$ with the weight $\log u$, where $u$ is as in Lemma~\ref{Lem: reduction}, and to the hypersurface $Y$ in Lemma~\ref{Lem: slicing} with the weight $f+\log v$.

\begin{Cor}\label{Cor: conformal}
The following inequalities hold.
\begin{enumerate}
    \item[$(i)$] Let $w_0 \in C^\infty(\Sigma)$ be positive, and set
    \begin{equation}\label{Eq: g1 f1}
    g_1 := w_0^{\frac{4}{5}}g_\Sigma, \quad f_1 := \log u - \tfrac{2}{5}(n-3)\log w_0.
    \end{equation}
    Then
    \begin{equation}\label{Eq: blow up scal Sigma}
    R_{g_1} - 2\Delta_{g_1} f_1 - \bigg( 1 - \frac{1}{n+1} \bigg)|\nabla f_1|_{g_1}^2 \ge w_0^{-\frac{4}{5}}\bigg( Q - \frac{4\Delta_\Sigma w_0}{5w_0} \bigg).
    \end{equation}
    \item[$(ii)$] In the situation of Lemma~\ref{Lem: slicing}, let $w \in C^\infty(Y^{\mathrm{reg}})$ be positive, and set
    \begin{equation}\label{Eq: tilde gY}
    \tilde g_Y := w^{\frac{4}{3}}g_Y, \quad \tilde f_Y := f + \log v - \tfrac{2}{3}(d-3)\log w,
    \end{equation}
    where $g_Y$ is the metric induced by $g_N$. Then the weighted scalar curvature of $(Y^{\mathrm{reg}},\tilde g_Y)$ satisfies
    \begin{equation}\label{Eq: blow up scal}
    w^{\frac{4}{3}} \cR_{\tilde g_Y}(\tilde f_Y) \ge \cR_N(f)-\ind_{N\setminus\cK}-q^2-2|\nabla^Nq|+\frac{2q}{v}+\frac{4\cL w}{3w},
    \end{equation}
    where
    \begin{equation}\label{Eq: operator L}
    \cL w := -\Delta_Yw-a_d(d-3)\langle\nabla^Yf,\nabla^Yw\rangle.
    \end{equation}
    Moreover, the mean curvature $\tilde H_{\partial Y}$ and the outward unit normal $\tilde\nu_{\partial Y}$ of $\partial Y^{\mathrm{reg}}$ with respect to $\tilde g_Y$ satisfy
    \begin{equation}\label{Eq: blow up mean}
    w^{\frac{2}{3}}\big( \tilde H_{\partial Y} + \partial_{\tilde\nu_{\partial Y}}\tilde f_Y \big) \ge \lambda'\|d\hat F\|_{\tr}+\varsigma-q+\frac{2\,\partial_{\nu_{\partial Y}}w}{3w},
    \end{equation}
    where the terms on the right hand side are taken with respect to $g_Y$.
\end{enumerate}
\end{Cor}

The number $\frac{1}{n+1}$ in $(i)$ is slightly smaller than the number $a_n$ in the definition of $\cR_{N_0}(f_0)$. We need this room, because the weight $f_0$ in Lemma~\ref{Lem: cone} also contains the function $\log\beta$.

\begin{proof}
To prove $(i)$, we set $a := \frac{1}{n+1}$, $\xi := \nabla^\Sigma\log u$, and $\xi' := \nabla^\Sigma\log w_0$. By \eqref{Eq: red scal}, we have $R_\Sigma-2\Delta_\Sigma\log u-2|\xi|^2 \ge Q$. Therefore, Lemma~\ref{Lem: conformal} with $k=n-1$, $\alpha = \frac{2}{5}$, and the weight $\log u$ shows that $w_0^{4/5}$ times the left hand side of \eqref{Eq: blow up scal Sigma} is at least
\[
Q-\frac{4\Delta_\Sigma w_0}{5w_0}+(1+a)|\xi|^2 - \tfrac{4}{5} a(n-3)\langle\xi,\xi'\rangle+\tfrac{4}{25}\big( 5-(n-3)+a(n-3)^2 \big)|\xi'|^2.
\]
By completing the square, we see that the sum of the last three terms is at least
\[
\tfrac{4}{25}\bigg( 5-(n-3)+\frac{a}{1+a}(n-3)^2 \bigg)|\xi'|^2 = \frac{4}{n+2}|\xi'|^2 \ge 0,
\]
because $\frac{a}{1+a} = \frac{1}{n+2}$. This proves $(i)$. We note that this argument would not work with $w_0^{4/3}$ instead of $w_0^{4/5}$ if $n \ge 11$.

To prove $(ii)$, we set $\xi := \nabla^Y\log v+a_d\nabla^Yf$ and $\xi' := \nabla^Y\log w$. By \eqref{Eq: ad}, we have $a_{d-1}(1-a_d) = a_d$, and hence
\[
a_{d-1}\nabla^Y(f+\log v) = a_{d-1}\xi+a_d\nabla^Yf.
\]
Therefore, Lemma~\ref{Lem: conformal} with $k = d-1$, $\alpha = \frac{2}{3}$, $a=a_{d-1}$, and the weight $f + \log v$, together with \eqref{Eq: slicing scal}, shows that the left hand side of \eqref{Eq: blow up scal} is at least the right hand side plus
\[
(1+a_{d-1})|\xi|^2 - \tfrac{4}{3} a_{d-1}(d-3) \langle \xi, \xi' \rangle + \tfrac{4}{9} \big( 3-(d-3)+a_{d-1}(d-3)^2 \big)|\xi'|^2.
\]
As before, we complete the square. Since $\frac{a_{d-1}}{1+a_{d-1}} = a_d$ by \eqref{Eq: ad}, this is at least
\[
\tfrac{4}{9} \big( 3-(d-3) + a_d(d-3)^2 \big)|\xi'|^2 = \tfrac{4}{9} a_d\bigg( 9-\frac{d-6}{n} \bigg)|\xi'|^2,
\]
which is nonnegative because $d \le n$. Finally, \eqref{Eq: blow up mean} follows from \eqref{Eq: conformal mean} and \eqref{Eq: slicing boundary}.
\end{proof}

Therefore, we want to choose functions $w_0$ and $w$ which tend to infinity at the singular sets, and for which $-\frac{\Delta_\Sigma w_0}{w_0}$, $\frac{\cL w}{w}$, and $\frac{\partial_{\nu_{\partial Y}}w}{w}$ are large near the singular sets. To see that this is possible, suppose that $\mathcal S$ is a linear subspace of codimension $k>2$ in a Euclidean space, and let $r$ be the distance to $\mathcal S$. Then we have
\[
-\Delta r^{-b} = b(k-2-b)r^{-2}\,r^{-b},
\]
and this is positive for $0<b<k-2$. In general, there are functions which behave like $r^{-b}$, provided that the singular set has sufficiently large codimension.

\begin{Lem}[cf.\ {\cite[Lemma 4.10]{WWXZ}}]\label{Lem: u0}
Suppose that one of the following two cases holds.
\begin{enumerate}
    \item[$(i)$] $Y = B_E$, $\mathcal S = \mathcal S_E \neq \emptyset$, $\cL := -\Delta_{\Sigma_E}$, and $b := \frac{5}{2}$.
    \item[$(ii)$] $Y$ is the hypersurface in Lemma~\ref{Lem: slicing}, $\mathcal S \neq \emptyset$, $\cL$ is as in \eqref{Eq: operator L}, and $b := \frac{3}{2}$.
\end{enumerate}
Let $r$ be the intrinsic distance to $\mathcal S$ in $Y$. Then $\{r\ge t\}$ is a compact subset of $Y^{\mathrm{reg}} := Y\setminus\mathcal S$ for every $t>0$. Moreover, there are a nonnegative function $\varphi \in C^\infty(Y^{\mathrm{reg}})$ and constants $r_0,c_0 \in (0,1)$ such that
\begin{equation}\label{Eq: u0}
c_0r^{-b} \le \varphi \le c_0^{-1}r^{-b}, \quad \cL\varphi \ge c_0r^{-2}\varphi \quad \text{on } Y^{\mathrm{reg}}\cap\{r<r_0\},
\end{equation}
and in case $(ii)$, we also have $\partial_{\nu_{\partial Y}}\varphi \ge c_0r^{-1}\varphi$ on $\partial Y^{\mathrm{reg}}\cap\{r<r_0\}$.
\end{Lem}

\begin{proof}
In case $(ii)$, Lemma~\ref{Lem: slicing}~$(vi)$ tells us that $Y$ is compact and that it is given by the boundary of a minimizer of the functional \eqref{Eq: capillary functional}, where $f$, $h_c$, and $\theta$ are smooth near $Y$ and $0<\theta<\pi$ on $Y\cap\partial N$. Let $m := \dim Y$. By \cite[Section 5]{WWXZ}, such a hypersurface has the following properties.
\begin{itemize}
    \item[-] The Sobolev inequality \cite[(5.4)]{WWXZ} holds on $Y$.
    \item[-] If $t>0$ is small, then the area of an intrinsic ball of radius $t$ in $Y$ is between $ct^m$ and $Ct^m$, and the $(m-1)$-dimensional area of its intersection with $\partial Y$ is at most $Ct^{m-1}$.
    \item[-] The set $\{r\ge t\}$ is compact for every $t>0$.
    \item[-] The Assouad dimension of $\mathcal S$ is at most $m-4$. Here, the Assouad dimension is the infimum of all $\gamma\ge0$ for which there is a constant $C$ such that, for all $0<t<R\le1$, every ball of radius $R$ in $\mathcal S$ can be covered by at most $C(\frac Rt)^\gamma$ balls of radius $t$.
\end{itemize}
In case $(i)$, the same properties hold by the same arguments, where $\partial Y=\emptyset$. In this case, the Assouad dimension of $\mathcal S_E$ is even at most $m-7$. This follows from the area bounds above and the interior estimate \cite[(5.13)]{WWXZ}, which is based on the quantitative stratification of \cite{ChN13, NV20}.

We have $\cL\varphi = -\omega^{-1}\operatorname{div}_Y(\omega\nabla^Y\varphi)$, where $\omega := 1$ in case $(i)$ and $\omega := e^{a_d(d-3)f}$ in case $(ii)$. In both cases, $\omega$ is bounded between two positive constants. The proof of \cite[Lemma 4.10]{WWXZ} only uses the properties above. If the Assouad dimension of $\mathcal S$ is at most $m-k$ for some $k>2$, then it gives a function $\varphi$ as in the statement for every exponent $b \in (0,k-2)$. We use this with $k=5$ in case $(i)$ and with $k=4$ in case $(ii)$.

Roughly speaking, $\varphi$ is constructed as the solution of
\[
\cL\varphi+\varphi = r^{-b-2} \quad \text{on } Y^{\mathrm{reg}}, \quad \partial_{\nu_{\partial Y}}\varphi = r^{-b-1} \quad \text{on } \partial Y^{\mathrm{reg}},
\]
where $r$ is replaced by a smooth function which is comparable to it. Using the Green function of $\cL+1$, one shows that $\varphi$ is comparable to $r^{-b}$ near $\mathcal S$, and the other inequalities follow. For this, one has to estimate the integral of $r^{-b-2}$ over balls of every radius. Therefore, a bound on the Hausdorff dimension of $\mathcal S$ would not be enough.
\end{proof}

Next, we explain how to make a map to the sphere constant near the singular set.

\begin{Lem}\label{Lem: log cutoff}
Let $Y$, $\mathcal S$, and $r$ be as in Lemma~\ref{Lem: u0}, let $Y'$ be a union of components of $Y^{\mathrm{reg}}$ or of $\partial Y^{\mathrm{reg}}$, and let $\hat F: Y' \to S^j$ be a smooth map with bounded differential. Suppose that there is a point $\hat e \in S^j$ such that the distance of $\hat F$ to $\hat e$ is bounded from below by a positive constant near $\mathcal S$. Then for every sufficiently small $\delta>0$, there is a smooth map $\hat F_\delta: Y' \to S^j$ with the following properties.
\begin{enumerate}
    \item[$(i)$] We have $\hat F_\delta=-\hat e$ near $\mathcal S$ and at all points where $\hat F=-\hat e$, and $\hat F_\delta=\hat F$ on $\{r\ge2\delta\}$.
    \item[$(ii)$] We have $\|d\hat F_\delta\|_{\tr} \le C\delta r^{-1}$ on $\{r<2\delta\}$.
    \item[$(iii)$] There is a neighborhood of $\hat e$ in $S^j$ in which every point has the same preimages under $\hat F$ and $\hat F_\delta$, and the two maps coincide near these preimages.
\end{enumerate}
\end{Lem}

The factor $\delta$ in $(ii)$ is important, because the conformal factor will only allow us to compensate for a term of the form $cr^{-1}$, where $c>0$ may be small. Therefore, we use a logarithmic cutoff function in the proof.

\begin{proof}
Let $r_1>0$ be such that the distance of $\hat F$ to $\hat e$ is bounded from below by a positive constant on $Y'\cap\{r<r_1\}$, and let $\delta<\frac{r_1}{4}$. Let $\tilde r$ be a smooth function on $Y^{\mathrm{reg}}\cap\{r<r_1\}$ with $\tfrac{1}{2} r \le \tilde r \le 2r$ and $|\nabla^Y\tilde r| \le 2$, and let $\chi_2: \R \to [0,1]$ be a smooth nondecreasing function with $\chi_2=0$ on $(-\infty,0]$ and $\chi_2=1$ on $[1,\infty)$. We set
\begin{equation}\label{Eq: log cutoff}
\hat F_\delta := \Theta_s(\hat F), \quad s := \chi_2\bigg( \delta\log\frac{\delta}{\tilde r} \bigg) \quad \text{on } Y'\cap\{r<r_1\},
\end{equation}
where $\Theta_s$ is the map in \eqref{Eq: Theta} with $S^j$ and $\hat e$ in place of $S^{n-1}$ and $p$. If $r \ge 2\delta$, then we have $\tilde r \ge \delta$, and hence $s=0$ and $\hat F_\delta=\hat F$. Therefore, we can extend $\hat F_\delta$ smoothly to $Y'$ by setting $\hat F_\delta := \hat F$ on $\{r\ge2\delta\}$. If $\tilde r \le \delta e^{-1/\delta}$, then we have $s=1$ and $\hat F_\delta=-\hat e$. Since $\Theta_s(-\hat e)=-\hat e$, this proves $(i)$.

Since $|\nabla^Ys| \le C\delta\,\frac{|\nabla^Y\tilde r|}{\tilde r} \le C\delta r^{-1}$ and the differential of $\hat F$ is bounded, \eqref{Eq: Theta bounds} gives
\[
\|d\hat F_\delta\|_{\tr} \le C\delta r^{-1}+C \le C\delta r^{-1} \quad \text{on } \{r<2\delta\},
\]
which is $(ii)$. By the last inequality in \eqref{Eq: Theta bounds}, the distance of $\hat F_\delta$ to $\hat e$ is at least the distance of $\hat F$ to $\hat e$ on $\{r<r_1\}$. Hence, all points close to $\hat e$ have no preimages in $\{r<r_1\}$ under $\hat F$ and $\hat F_\delta$. Since the two maps coincide on $\{r\ge2\delta\}$, which contains a neighborhood of $\{r\ge r_1\}$, this proves $(iii)$.
\end{proof}

We can now remove the singular set of $B_E$. Recall that $\Sigma$ is a component of $\Sigma_E = B_E\setminus\mathcal S_E$, that $\eta$ and $Q$ are as in Lemma~\ref{Lem: reduction}, and that $p$, $F$, and $\beta$ are as in Lemma~\ref{Lem: cut map}.

\begin{Lem}\label{Lem: blow up Sigma}
Let $K'\ge1$. There are a smooth function $w_0: \Sigma \to [1,\infty)$ and a smooth map $F_0: \Sigma \to S^{n-1}$ with the following properties, where $g_1$ and $f_1$ are as in \eqref{Eq: g1 f1}.
\begin{enumerate}
    \item[$(i)$] The manifold $(\Sigma,g_1)$ is complete, and the set $\{w_0\le2\}$ is compact. We have $F_0=-p$ on $\{\eta\le\frac{7}{16}\}$ and outside a compact subset of $\Sigma$, $\deg F_0\neq0$, and $\|dF_0\|_{\tr} \le (n-1)\beta$ with respect to $g_1$.
    \item[$(ii)$] There is a function $Q_1$ on $\Sigma$ with
    \[
    R_{g_1}-2\Delta_{g_1}f_1-\bigg( 1-\frac{1}{n+1} \bigg)|\nabla f_1|_{g_1}^2 \ge Q_1
    \]
    such that $Q_1 \ge (n-1)(n-2) + \frac{3}{4} \sigma$ on $\{\eta>0\}\cap\{w_0 \le \frac{3}{2}\}$ and $Q_1\ge K'$ on $\{w_0 > \frac{3}{2}\}$.
\end{enumerate}
\end{Lem}

\begin{proof}
If $\Sigma$ is compact, then $w_0 := 1$, $F_0 := F$, and $Q_1 := Q$ have these properties by Lemma~\ref{Lem: reduction} and Lemma~\ref{Lem: cut map}. Suppose that $\Sigma$ is not compact. Then we have $\mathcal S_E\neq\emptyset$. We first construct $w_0$ and prove $(ii)$, and then we choose $F_0$.

\emph{Step 1. The conformal factor.} Let $\varphi$, $r$, $r_0$, and $c_0$ be as in Lemma~\ref{Lem: u0}~$(i)$. After decreasing $r_0$, we may assume that $r_0^2\sup_\Sigma|Q| \le c_0$. Let $\chi_3$ be a smooth function on $\Sigma$ with values in $[0,1]$ such that $\chi_3=1$ on $\{r<\frac{r_0}{2}\}$ and $\chi_3=0$ on $\{r>\frac{3r_0}{4}\}$. For $\zeta \in (0,1)$, we set
\[
w_0 := 1+\zeta\chi_3\varphi.
\]
By Lemma~\ref{Lem: u0}, $w_0$ tends to infinity at $\mathcal S_E$ and its sublevel sets are compact. Moreover, we have $w_0^{2/5} \ge c\,\zeta^{2/5}r^{-1}$ near $\mathcal S_E$, so that $\log r$ is Lipschitz with respect to $g_1$ near $\mathcal S_E$. Since the sets $\{r\ge t\}$ are compact for all $t>0$, it follows that every curve in $\Sigma$ that leaves every compact set has infinite length with respect to $g_1$. Hence, $g_1$ is complete.

\emph{Step 2. The lower bound.} By \eqref{Eq: blow up scal Sigma}, the inequality in $(ii)$ holds with
\[
Q_1 := w_0^{-\frac{4}{5}} \bigg( Q-\frac{4 \Delta_\Sigma w_0}{5w_0} \bigg).
\]
On $\{r<\frac{r_0}{2}\}$, we have $w_0=1+\zeta\varphi$, and \eqref{Eq: u0} gives
\begin{equation}\label{Eq: w0 superharmonic}
-\Delta_\Sigma w_0 \ge c_0r^{-2}\zeta\varphi = c_0r^{-2}(w_0-1).
\end{equation}
On $\{r\ge\frac{r_0}{2}\}$, we have $w_0-1 \le C\zeta$ and $|\Delta_\Sigma w_0| \le C\zeta$, since this set is compact.

We first consider the set $\{w_0 \le \frac{3}{2}\}$. If $r < \frac{r_0}{2}$, then \eqref{Eq: w0 superharmonic} gives
\[
Q_1 \ge Q - (w_0-1)|Q| + \frac{c_0}{3r^2}(w_0 -1) \ge Q,
\]
where we used that $1\le w_0 \le \frac{3}{2}$ in the first inequality and $r_0^2 |Q| \le c_0$ in the second one. If $r\ge\frac{r_0}{2}$, then $Q_1 \ge Q - C\zeta$. Since $Q > (n-1)(n-2) + \sigma$ on $\{\eta>0\}$, this proves the first bound in $(ii)$ if $\zeta$ is sufficiently small.

Now consider the set $\{w_0 > \frac{3}{2}\}$. If $\zeta$ is sufficiently small, then $r<\frac{r_0}{2}$ on this set. Hence, we have $\zeta \varphi >\frac{1}{2}$ and $w_0\le3\zeta\varphi$, and \eqref{Eq: u0} and \eqref{Eq: w0 superharmonic} give
\begin{equation}\label{Eq: w0 large}
r^{\frac{5}{2}} \le C\zeta, \quad w_0 \le C\zeta r^{-\frac{5}{2}}, \quad -\frac{\Delta_\Sigma w_0}{w_0} \ge cr^{-2}.
\end{equation}
Since $Q$ is bounded, it follows that
\[
Q_1 \ge w_0^{-\frac{4}{5}}(cr^{-2} - C) \ge c\,\zeta^{-\frac{4}{5}}r^2 (cr^{-2} - C) \ge c\,\zeta^{-\frac{4}{5}} \ge K'
\]
if $\zeta$ is sufficiently small. This proves $(ii)$. From now on, $\zeta$ is fixed.

\emph{Step 3. The map.} By Lemma~\ref{Lem: cut map}, the differential of $F$ is bounded, and the distance of $F$ to $p$ is bounded from below near $\mathcal S_E$. Let $F_0 := \hat F_\delta$ be the map in Lemma~\ref{Lem: log cutoff} for $\hat F=F$ and $\hat e=p$. Then $F_0=-p$ on $\{\eta\le\frac{7}{16}\}$ and near $\mathcal S_E$. Moreover, the points in $F_0^{-1}(p) = F^{-1}(p)$ are counted with the same signs for $F_0$ and $F$, so that $\deg F_0\neq0$.

It remains to estimate $dF_0$. The trace norm with respect to $g_1$ is $w_0^{-2/5}$ times the trace norm with respect to $g_\Sigma$. On $\{r\ge2\delta\}$, we have $F_0=F$, and the estimate in $(i)$ follows from Lemma~\ref{Lem: cut map}~$(ii)$. On $\{r<2\delta\}$, we have $w_0^{-2/5} \le C\zeta^{-2/5}r$. Hence, by Lemma~\ref{Lem: log cutoff}~$(ii)$, the trace norm of $dF_0$ with respect to $g_1$ is at most $C\zeta^{-2/5}\delta$, which is less than $n-1$ if $\delta$ is sufficiently small, depending on $\zeta$. Since $\beta\ge1$, this proves $(i)$.
\end{proof}

The next lemma does the same for the hypersurface $Y$ in Lemma~\ref{Lem: slicing}. Here, we also have to consider the boundary.

\begin{Lem}\label{Lem: blow up slice}
In the situation of Lemma~\ref{Lem: slicing}, let $\delta_1>0$ and $K' \ge 1$. There are a smooth function $w: Y^{\mathrm{reg}} \to [1,\infty)$, a smooth map $\tilde F_Y: \partial Y^{\mathrm{reg}} \to S^{d-2}$, and a point $\tilde e \in S^{d-2}$ with the following properties, where $\tilde g_Y$ and $\tilde f_Y$ are as in \eqref{Eq: tilde gY}.
\begin{enumerate}
    \item[$(i)$] The manifold $(Y^{\mathrm{reg}},\tilde g_Y)$ is complete, and the set $\{w\le2\}$ is compact. We have $\tilde F_Y=-\tilde e$ outside a compact subset of $\partial Y^{\mathrm{reg}}$, and $\deg\tilde F_Y = \pm\deg F$.
    \item[$(ii)$] We have
    \begin{align*}
    w^{\frac{4}{3}} \cR_{\tilde g_Y}(\tilde f_Y) & \ge \cR_N(f)-\ind_{N\setminus\cK}-q^2-2|\nabla^Nq|+\frac{2q}{v}-\delta_1 & &\text{on } \{w\le\tfrac{3}{2}\},\\
    \cR_{\tilde g_Y}(\tilde f_Y) &\ge K' & &\text{on } \{w>\tfrac32\}.
    \end{align*}
    \item[$(iii)$] We have $\tilde H_{\partial Y}+\partial_{\tilde \nu_{\partial Y}}\tilde f_Y \ge \lambda'\|d\tilde F_Y\|_{\tr} + \frac{1}{2}(\varsigma - q)$ on $\partial Y^{\mathrm{reg}}$, where all terms are taken with respect to $\tilde g_Y$.
\end{enumerate}
\end{Lem}

\begin{proof}
If $\mathcal S=\emptyset$, then $w := 1$ and $\tilde F_Y := \hat F$ have these properties by Lemma~\ref{Lem: slicing}, where $\tilde e$ is arbitrary. Suppose that $\mathcal S\neq\emptyset$. We proceed as in the previous proof.

\emph{Step 1. The conformal factor.} Let $\varphi$, $r$, and $r_0$ be as in Lemma~\ref{Lem: u0}~$(ii)$, let $\chi_3$ be a cutoff function on $Y^{\mathrm{reg}}$ as in the previous proof, and set $w := 1+\zeta\chi_3\varphi$ for $\zeta \in (0,1)$. As before, the sublevel sets of $w$ are compact, and $\tilde g_Y$ is complete, since $w^{2/3} \ge c\,\zeta^{2/3}r^{-1}$ near $\mathcal S$. By Lemma~\ref{Lem: u0}, we have
\begin{equation}\label{Eq: w small}
\cL w \ge -C\zeta \quad \text{on } Y^{\mathrm{reg}}, \quad \partial_{\nu_{\partial Y}}w \ge -C\zeta \quad \text{on } \partial Y^{\mathrm{reg}}.
\end{equation}
Indeed, both are nonnegative on $\{r<\frac{r_0}{2}\}$, and the set $\{r\ge\frac{r_0}{2}\}$ is compact. If $\zeta$ is sufficiently small, then we obtain as in \eqref{Eq: w0 large} that
\begin{equation}\label{Eq: w large}
r^{\frac{3}{2}} \le C\zeta, \quad w \le C\zeta r^{-\frac{3}{2}}, \quad \frac{\cL w}{w} \ge cr^{-2}, \quad \frac{\partial_{\nu_{\partial Y}}w}{w} \ge cr^{-1} \quad \text{on } \{w>\tfrac32\},
\end{equation}
where the last inequality holds on $\partial Y^{\mathrm{reg}}\cap\{w > \frac{3}{2}\}$.

\emph{Step 2. Scalar curvature.} On $\{w \le \frac{3}{2}\}$, the first inequality in $(ii)$ follows from \eqref{Eq: blow up scal} and \eqref{Eq: w small} if $\zeta$ is sufficiently small. On $\{w > \frac{3}{2}\}$, we use that the other terms on the right hand side of \eqref{Eq: blow up scal} are bounded from below, since $Y$ is compact. Together with \eqref{Eq: w large}, we obtain
\[
\cR_{\tilde g_Y}(\tilde f_Y) \ge w^{-\frac{4}{3}} (cr^{-2}-C) \ge c\,\zeta^{-\frac{4}{3}} r^2(cr^{-2}-C) \ge c\,\zeta^{-\frac{4}{3}} \ge K'
\]
if $\zeta$ is sufficiently small. This proves $(ii)$.

\emph{Step 3. The map.} By Lemma~\ref{Lem: slicing}~$(iii)$, we have $F\neq\pm e$ on the compact set $Y\cap\partial N$. Hence, $\hat F = \mathrm{pr}_e\circ F$ is the restriction of a smooth map which is defined in a neighborhood of $Y\cap\partial N$ in $\partial N$. In particular, its differential is bounded. The image of $\mathcal S\cap\partial N$ under this map is compact and has Hausdorff dimension at most $d-5$. Therefore, there is a point $\tilde e \in S^{d-2}$ outside of this image, and the distance of $\hat F$ to $\tilde e$ is bounded from below by a positive constant near $\mathcal S$. Let $\tilde F_Y := \hat F_\delta$ be the map in Lemma~\ref{Lem: log cutoff} for $\hat e=\tilde e$, where $\delta$ will be chosen in Step 4.

By Lemma~\ref{Lem: log cutoff}~$(i)$, we have $\tilde F_Y=-\tilde e$ outside a compact subset of $\partial Y^{\mathrm{reg}}$. By Lemma~\ref{Lem: log cutoff}~$(iii)$, every 
regular value $y$ sufficiently close to $\tilde e$ has the same number of preimages, counted with sign, under $\tilde F_Y$ and $\hat F$. For almost every $y$, this number is $\pm\deg F$ by Lemma~\ref{Lem: slicing}~$(v)$. Hence, we have $\deg\tilde F_Y=\pm\deg F$, which completes the proof of $(i)$.

\emph{Step 4. Mean curvature.} We first choose $\zeta$ sufficiently small and then $\delta$, depending on $\zeta$, such that $\{r < 2\delta\} \subseteq \{w > \frac{3}{2}\}$. In this step, all trace norms are taken with respect to $g_Y$. Since the trace norm with respect to $\tilde g_Y$ is $w^{-2/3}$ times the one with respect to $g_Y$, we have to show that
\begin{equation}\label{Eq: blow up mean goal}
\tilde H_{\partial Y} + \partial_{\tilde\nu_{\partial Y}} \tilde f_Y \ge w^{-\frac{2}{3}}\lambda'\|d\tilde F_Y\|_{\tr} + \tfrac{1}{2}(\varsigma-q).
\end{equation}

On $\{w \le \frac{3}{2}\}$, we have $\tilde F_Y=\hat F$, and \eqref{Eq: blow up mean} and \eqref{Eq: w small} give
\[
\tilde H_{\partial Y}+\partial_{\tilde\nu_{\partial Y}}\tilde f_Y \ge w^{-\frac{2}{3}}\big( \lambda'\|d\tilde F_Y\|_{\tr}+\varsigma-q-C\zeta \big).
\]
Since $w^{-2/3} \ge \frac{3}{4}$ on this set and $\varsigma-q$ has a positive minimum on the compact set $Y\cap\partial N$, this proves \eqref{Eq: blow up mean goal} if $\zeta$ is sufficiently small.

On $\{w > \frac{3}{2}\}$, \eqref{Eq: blow up mean}, \eqref{Eq: w large}, and $\varsigma>q$ give
\[
\tilde H_{\partial Y}+\partial_{\tilde\nu_{\partial Y}}\tilde f_Y \ge w^{-\frac{2}{3}} \big( \lambda'\|d\hat F\|_{\tr}+cr^{-1} \big).
\]
By Lemma~\ref{Lem: log cutoff}, we have $\|d\tilde F_Y\|_{\tr} \le \|d\hat F\|_{\tr}+C\delta r^{-1}$. If $\delta$ is sufficiently small, then $\lambda'C\delta r^{-1}$ is at most half of the term $cr^{-1}$. Since $w^{-2/3}\ge c\,\zeta^{-2/3}r$ by \eqref{Eq: w large}, we obtain
\[
\tilde H_{\partial Y} + \partial_{\tilde \nu_{\partial Y}} \tilde f_Y \ge w^{-\frac{2}{3}} \lambda'\|d\tilde F_Y\|_{\tr}+c\,\zeta^{-\frac{2}{3}}.
\]
Since $\varsigma-q$ is bounded on $Y\cap\partial N$, this proves \eqref{Eq: blow up mean goal} if $\zeta$ is sufficiently small.
\end{proof}

Lemma~\ref{Lem: blow up slice} shows that the first two of the three properties which we listed at the beginning of Subsection~\ref{Subsec: slicing} are preserved if we replace $g_Y$ by $\tilde g_Y$. The integral bound is also preserved. Indeed, in the next subsection, we will only use the function $\varrho v$ in Lemma~\ref{Lem: slicing}~$(iv)$ on the compact set $\{w\le2\}$. There, we have $g_Y \le \tilde g_Y \le 2^{4/3}g_Y$, so that the area with respect to $\tilde g_Y$ is at most $2^n$ times the area with respect to $g_Y$.

\subsection{The surface at the end of dimension descent}\label{Subsec: surface}

We can now carry out the dimension descent. Namely, starting from the manifold $N_0$ in Lemma~\ref{Lem: cone}, we apply Lemma~\ref{Lem: slicing} and Lemma~\ref{Lem: blow up slice} repeatedly until we arrive at a surface. In the rest of this section, $C \ge 1$ and $c \in (0,1)$ again denote constants that depend only on $n$ and $\sigma$ and may change from line to line.

The next proposition gives the relevant properties of the surface. Here, \ref{Item: P2} and \ref{Item: P3} are the lower bounds for the weighted scalar curvature and for the weighted mean curvature of the boundary, and \ref{Item: P4} is the integral bound which comes from the small cost of our test. Recall that $\beta$ and $\Xi = \chi(\eta)\big( \beta^2+|\nabla\log\beta|^2 \big)$ are the functions on $\Sigma$ in Lemma~\ref{Lem: cut map}, that $\varrho_\Sigma$ is defined in \eqref{Eq: rho Sigma}, and that $\sigma_1 = \frac{\sigma}{16(n-1)^2}$.

\begin{Pro}\label{Pro: surface}
Let $K_0\ge1$. There are a compact, connected, and oriented surface $(P,g_P)$ with nonempty boundary, a smooth map $\Pi: P \to \Sigma$, a function $f \in C^\infty(P)$, positive functions $v_1,\dots,v_{n-2} \in C^\infty(P)$, a smooth map $F_P: \partial P \to S^1$ of nonzero degree, a closed set $\cG \subseteq P$, and a continuous function $\varrho_P: P \to [0,\infty)$ with the following properties. Here, we identify functions on $\Sigma$ with their pullbacks to $P$ under $\Pi$, and the constants $c$ and $C$ do not depend on $K_0$.
\begin{enumerate}[label=\textup{(P\arabic*)}]
    \item\label{Item: P1} We have $|\nabla^P\phi| \le C|\nabla\phi|$ for every $\phi \in C^1(\Sigma)$.
    \item\label{Item: P2} We have
    \begin{align*}
    \cR_P(f) &\ge c\bigg( 1+\sum_{j=1}^{n-2}\frac{\beta}{v_j} \bigg)-C\Xi & &\text{on } \cG \cap \{\eta>0\},\\
    \cR_P(f) &\ge K_0 & &\text{on } P\setminus\cG.
    \end{align*}
    \item\label{Item: P3} We have $\partial P \subset \{\eta>\frac{7}{16}\}$ and
    \[
    k+\partial_\nu f \ge \Big( 1+\frac{\sigma_1}{4} \Big)|dF_P| \quad \text{on } \partial P,
    \]
    where $\nu$ is the outward unit normal and $k$ is the geodesic curvature of $\partial P$ with respect to $\nu$.
    \item\label{Item: P4} We have $\varrho_P = \beta\varrho_\Sigma\prod_{j=1}^{n-2}v_j$ on $\cG$ and $\int_P\varrho_P\,dA \le C\veps$.
\end{enumerate}
\end{Pro}

In the proof, $v_j$ will be the function $v$ which Lemma~\ref{Lem: slicing} gives in the $j$-th step of the descent. At points where some $v_j$ is small, \ref{Item: P4} gives little control on $\varrho_\Sigma$, but the lower bound in \ref{Item: P2} is large there. The set $P\setminus\cG$ is the part of $P$ near the singular sets which we have removed. There, we only need that the weighted scalar curvature is large. If there are no singular sets, then $\cG = P$.

\begin{proof}
We will construct manifolds $N_0, N_1, \dots, N_{n-2}$ and set $P := N_{n-2}$. Here, $N_0 = \Sigma\times[-\ell_0,0]$ is as in Lemma~\ref{Lem: cone}, and $N_j$ is a component of the regular part of the hypersurface which Lemma~\ref{Lem: slicing} gives for $N_{j-1}$, where we change the metric and the weight as in Lemma~\ref{Lem: blow up slice}. We identify functions on $\Sigma$ with their pullbacks to $N_0$ under the projection $N_0 \to \Sigma$, and functions on $N_{j-1}$ with their restrictions to $N_j$.

More precisely, we claim that, for $j=0,\dots,n-2$, there are
\begin{itemize}
    \item[-] a complete, connected, and oriented Riemannian manifold $(N_j,g_j)$ of dimension $n-j$ with nonempty boundary, and a function $f_j \in C^\infty(N_j)$;
    \item[-] a smooth map $F_j: \partial N_j \to S^{n-j-1}$ of nonzero degree and a point $e_j \in S^{n-j-1}$ such that $F_j=-e_j$ outside a compact set;
    \item[-] a compact set $\cG_j \subseteq N_j$, positive functions $v_1,\dots,v_j \in C^\infty(N_j)$, and a continuous function $\varrho_j: N_j \to [0,\infty)$ with compact support,
\end{itemize}
such that the following holds.
\begin{enumerate}[label=(D\arabic*)]
    \item\label{Item: D1} We have
    \begin{align*}
    \cR_{N_j}(f_j) &\ge c\bigg( 1+\sum_{i=1}^j\frac{\beta}{v_i} \bigg)-C\Xi & &\text{on } \cG_j\cap\{\eta>0\},\\
    \cR_{N_j}(f_j) &\ge \hat K_j & &\text{on } N_j\setminus\cG_j.
    \end{align*}
    \item\label{Item: D2} We have $H_{\partial N_j}+\partial_\nu f_j \ge \lambda_j\|dF_j\|_{\tr}+c\beta$ on $\partial N_j$, where $\nu$ is the outward unit normal.
    \item\label{Item: D3} We have $\varrho_j = \beta\varrho_\Sigma\prod_{i=1}^jv_i$ on $\cG_j$ and $\int_{N_j}\varrho_j\,d\V_{g_j} \le C\veps$.
\end{enumerate}
Moreover, if $j\ge1$, then $N_j$ is a hypersurface in $N_{j-1}$ with $\partial N_j \subseteq \partial N_{j-1}$, and $g_j$ is at least the metric induced by $g_{j-1}$. Here, we set
\[
\lambda_j := 1+\frac{\sigma_1}{2}-\frac{j\sigma_1}{4(n-1)}, \quad \hat K_{n-2} := K_0, \quad \hat K_{j-1} := 2\hat K_j+\hat C,
\]
where $\hat C$ is a constant with $\hat C \ge 2+\beta^2+2\varpi^{-1}|\nabla\beta|$ on $N_0$, which exists since $\beta$ and $|\nabla\log\beta|$ are bounded. The constants $\hat K_j$ decrease in $j$, because the lower bound on $N_j\setminus\cG_j$ becomes worse in each step. The constants $c$ and $C$ do not depend on $K_0$.

\emph{Step 1. The first manifold.} Let $w_0$, $F_0$, $g_1$, $f_1$, and $Q_1$ be as in Lemma~\ref{Lem: blow up Sigma}, where $K'$ will be chosen below, and let $g_0$ and $f_0$ be as in Lemma~\ref{Lem: cone}. Since $g_1$ is complete and $\beta$ is bounded, $g_0$ is complete. Let $\chi_4: [1,\infty) \to [0,1]$ be a continuous function with $\chi_4=1$ on $[1, \frac{3}{2}]$ and $\chi_4 = 0$ on $[2,\infty)$, and set
\[
\cG_0 := \{w_0\le\tfrac32\}, \quad \varrho_0 := \chi_4(w_0)\beta\varrho_\Sigma \quad \text{on } N_0.
\]
By Lemma~\ref{Lem: blow up Sigma}~$(i)$, the set $\{w_0\le2\}$ is compact, and hence $\cG_0$ and the support of $\varrho_0$ are compact.

We verify \ref{Item: D1}. By definition, $\cR_{N_0}(f_0)$ is equal to the left hand side of \eqref{Eq: cone scal} plus $a_n|\nabla^{N_0}f_0|^2$. Since $f_0 = f_1+\log\beta$ does not depend on $t$ and $a_n>\frac{1}{n+1}$, we have
\[
\varpi^2a_n|\nabla^{N_0}f_0|^2 = a_n|\nabla(f_1+\log\beta)|_{g_1}^2 \ge \frac{1}{n+1}|\nabla f_1|_{g_1}^2-C|\nabla\log\beta|_{g_1}^2.
\]
Moreover, we have
\begin{equation}\label{Eq: beta Xi}
\beta^2-1+|\nabla\log\beta|^2 \le \Xi \quad \text{on } \Sigma.
\end{equation}
Indeed, if $\eta \in [\frac{5}{16},\frac{13}{16}]$, then the right hand side is equal to $\beta^2+|\nabla\log\beta|^2$ by \eqref{Eq: Xi}, and otherwise $\beta=1$ and $\nabla\beta=0$, so that the left hand side is zero. Together with \eqref{Eq: cone scal}, Lemma~\ref{Lem: blow up Sigma}~$(ii)$, and $g_1 \ge g_\Sigma$, we obtain
\begin{align}
\varpi^2\cR_{N_0}(f_0) &\ge Q_1-\Big( (n-1)(n-2)+\frac\sigma2 \Big)\beta^2-C|\nabla\log\beta|^2 \notag\\
&\ge Q_1-(n-1)(n-2)-\frac\sigma2-C\Xi. \label{Eq: N0 scal}
\end{align}
On $\cG_0\cap\{\eta>0\}$, we have $Q_1 \ge (n-1)(n-2) + \frac{3}{4}\sigma$, so that the right hand side is at least $\frac\sigma4-C\Xi$. Since $c \le \varpi \le C$, this proves the first part of \ref{Item: D1}. On $N_0\setminus\cG_0$, we have $Q_1\ge K'$. Since $\Xi$ is bounded, the second part follows if $K'$ is sufficiently large.

For \ref{Item: D2}, we identify $\Sigma$ with $\Sigma\times\{0\}$, extend $F_0$ to $\partial N_0$ by $F_0 := -p$ on $\Sigma\times\{-\ell_0\}$, and set $e_0 := p$. By Lemma~\ref{Lem: blow up Sigma}~$(i)$, we have $F_0=-p$ outside a compact set, and $F_0$ has nonzero degree. As $\varpi(0)=1$, the metric induced on $\Sigma\times\{0\}$ is $g_1$. Therefore, \eqref{Eq: cone mean} and $\|dF_0\|_{\tr} \le (n-1)\beta$ give
\[
H_{\partial N_0}+\partial_\nu f_0 = (n-1)(1+\sigma_1)\beta \ge \lambda_0\|dF_0\|_{\tr}+\frac{(n-1)\sigma_1}{2}\beta \quad \text{on } \Sigma\times\{0\}.
\]
On $\Sigma\times\{-\ell_0\}$, we have $dF_0=0$ and $H_{\partial N_0}+\partial_\nu f_0 \ge c\beta$ by \eqref{Eq: cone mean}. This proves \ref{Item: D2}.

Finally, the volume element of $g_0$ is $\varpi^n\beta^{-1}dt$ times the volume element of $g_1$, and on $\{w_0\le2\}$, the latter is at most $2^n$ times the volume element of $g_\Sigma$. Hence, \eqref{Eq: rho small} gives
\[
\int_{N_0}\varrho_0\,d\V_{g_0} \le C\int_\Sigma\varrho_\Sigma\,dA \le C\veps,
\]
which proves \ref{Item: D3}.

\emph{Step 2. The induction step.} Let $1 \le j \le n-2$ and suppose that the claim holds for $j-1$. Let $c_1 \in (0,1)$ and $C_1\ge1$ be constants depending only on $n$ and $\sigma$ such that \ref{Item: D1} and \ref{Item: D2} hold for $j-1$ with $c=c_1$ and $C=C_1$. In Lemma~\ref{Lem: slicing}, we will choose $q := \delta_0\beta$ for a small constant $\delta_0 \in (0,1)$. Since $g_{j-1}$ is at least the metric induced by $g_0$ and $g_1 \ge g_\Sigma$, we have
\[
|\nabla^{N_{j-1}}\beta| \le \varpi^{-1}|\nabla\beta| \le C\beta|\nabla\log\beta|.
\]
Hence, \eqref{Eq: beta Xi} shows that, after increasing $C_1$ if necessary,
\begin{equation}\label{Eq: q bound}
q^2+2|\nabla^{N_{j-1}}q| \le C_1\delta_0(1+\Xi),
\end{equation}
where $C_1$ does not depend on $\delta_0$. We now fix $\delta_0 := \frac{c_1}{4C_1}$.

We apply Lemma~\ref{Lem: slicing} to $N_{j-1}$, whose dimension is $d := n-j+1 \ge 3$, with $f=f_{j-1}$, $F=F_{j-1}$, $e=e_{j-1}$, $\varrho=\varrho_{j-1}$, and
\[
\lambda=\lambda_{j-1}, \quad \lambda'=\lambda_j, \quad q=\delta_0\beta, \quad \varsigma=c_1\beta.
\]
For $\cK$, we take a compact set that contains $\cG_{j-1}$ and all points of $\partial N_{j-1}$ where $F_{j-1}\neq-e_{j-1}$. The assumption \eqref{Eq: slicing mean} holds by \ref{Item: D2} for $j-1$ and because $\delta_0<c_1$. We obtain a hypersurface $Y$ in $N_{j-1}$ and a positive function $v_j := v$ on $Y^{\mathrm{reg}}$. Next, we apply Lemma~\ref{Lem: blow up slice} with $\delta_1=\delta_0$ and $K'=\hat K_j$, and we set $w_j := w$. Since $\deg\tilde F_Y = \pm\deg F_{j-1} \neq 0$, there is a component $N_j$ of $Y^{\mathrm{reg}}$ such that the restriction of $\tilde F_Y$ to $\partial N_j$ has nonzero degree. Let $g_j$, $f_j$, and $F_j$ be the restrictions of $\tilde g_Y$, $\tilde f_Y$, and $\tilde F_Y$, let $e_j := \tilde e$, and set
\[
\cG_j := \cG_{j-1}\cap\{w_j\le\tfrac32\}, \quad \varrho_j := \chi_4(w_j)\varrho_{j-1}v_j \quad \text{on } N_j.
\]
By Lemma~\ref{Lem: blow up slice}~$(i)$, $g_j$ is complete and $\{w_j\le2\}$ is compact, so that $\cG_j$ and the support of $\varrho_j$ are compact. Since $w_j\ge1$, $g_j$ is at least the metric induced by $g_{j-1}$.

We verify \ref{Item: D1}. On $\cG_j\cap\{\eta>0\}$, Lemma~\ref{Lem: blow up slice}~$(ii)$, \ref{Item: D1} for $j-1$, and \eqref{Eq: q bound} give
\begin{align*}
w_j^{\frac{4}{3}} \cR_{N_j} (f_j) &\ge \cR_{N_{j-1}}(f_{j-1})-q^2-2|\nabla^{N_{j-1}}q|+\frac{2q}{v_j}-\delta_0\\
&\ge c_1\bigg( 1+\sum_{i=1}^{j-1}\frac{\beta}{v_i} \bigg)+\frac{2\delta_0\beta}{v_j}-2C_1\delta_0-2C_1\Xi\\
&\ge 2\delta_0\bigg( 1+\sum_{i=1}^j\frac{\beta}{v_i} \bigg)-2C_1\Xi,
\end{align*}
where the last inequality holds because $2C_1\delta_0 = \frac{c_1}{2}$ and $2\delta_0 \le \frac{c_1}{2}$. Since $1 \le w_j^{4/3} \le 2$ on this set, this proves the first part of \ref{Item: D1}. For the second part, consider a point in $N_j\setminus\cG_j$. If $w_j > \frac{3}{2}$ at this point, then $\cR_{N_j}(f_j) \ge \hat K_j$ by Lemma~\ref{Lem: blow up slice}~$(ii)$. Otherwise, the point is not contained in $\cG_{j-1}$, and Lemma~\ref{Lem: blow up slice}~$(ii)$, \ref{Item: D1} for $j-1$, and the definition of $\hat C$ give
\[
w_j^{\frac{4}{3}} \cR_{N_j}(f_j) \ge \hat K_{j-1} - 1 - q^2-2| \nabla^{N_{j-1}} q|-\delta_0 \ge \hat K_{j-1}-\hat C = 2\hat K_j.
\]
Since $w_j^{4/3}\le2$ at such a point, we also obtain $\cR_{N_j}(f_j) \ge \hat K_j$.

By Lemma~\ref{Lem: blow up slice}~$(iii)$, we have
\[
H_{\partial N_j} + \partial_\nu f_j \ge \lambda_j \|dF_j\|_{\tr} + \tfrac{1}{2}(c_1-\delta_0)\beta,
\]
which proves \ref{Item: D2}. On $\cG_j$, we have $\chi_4(w_j)=1$, and so the first part of \ref{Item: D3} follows from \ref{Item: D3} for $j-1$. On $\{w_j\le2\}$, the volume element of $g_j$ is at most $2^n$ times the volume element induced by $g_{j-1}$. Hence, Lemma~\ref{Lem: slicing}~$(iv)$ gives
\[
\int_{N_j}\varrho_j\,d\V_{g_j} \le 2^n\int_{Y^{\mathrm{reg}}}\varrho_{j-1}v_j\,dA \le 2^{n+1}\int_{N_{j-1}}\varrho_{j-1}\,d\V_{g_{j-1}} \le C\veps.
\]
This completes the proof of the claim.

\emph{Step 3. Conclusion.} Let $P := N_{n-2}$, and write $g_P$, $f$, $F_P$, $\cG$, and $\varrho_P$ for $g_{n-2}$, $f_{n-2}$, $F_{n-2}$, $\cG_{n-2}$, and $\varrho_{n-2}$. Let $\Pi$ be the restriction of the projection $N_0 \to \Sigma$ to $P$. In the last step of the descent, the dimension of $N_{n-3}$ is $3$. Hence, by Lemma~\ref{Lem: slicing}, the hypersurface $Y \subset N_{n-3}$ is compact and has no singular set, so that $P$ is compact. Since $\hat K_{n-2}=K_0$ and $\lambda_{n-2} \ge 1+\frac{\sigma_1}{4}$, \ref{Item: P2}, \ref{Item: P4}, and the second part of \ref{Item: P3} follow from \ref{Item: D1}--\ref{Item: D3}.

Since $g_P$ is at least the metric induced by $g_0 = \varpi^2(\beta^{-2}dt^2+g_1)$ and $g_1 \ge g_\Sigma$, we have $|\nabla^P\phi| \le \varpi^{-1}|\nabla\phi| \le C|\nabla\phi|$ for every $\phi \in C^1(\Sigma)$, which is \ref{Item: P1}. Finally, Lemma~\ref{Lem: slicing}~$(iii)$ in the first step of the descent shows that $F_0\neq-p$ on $\partial N_1$. As $F_0=-p$ on $\Sigma\times\{-\ell_0\}$ and on $\{\eta\le\frac{7}{16}\}$, we obtain $\partial P \subseteq \partial N_1 \subset \{\eta>\frac{7}{16}\}$, which is the first part of \ref{Item: P3}.
\end{proof}

\subsection{Cutting the surface}\label{Subsec: cutting surface}

In this subsection, we give a technical lemma, which shows how we can cut the surface $P$ in Proposition~\ref{Pro: surface}. We want to cut off the part of $P$ where the cutoff function $\eta$ of our test is close to $0$, because \ref{Item: P2} gives no lower bound at points of $\cG$ where $\eta=0$. Roughly speaking, the lemma says that if the cost of the test is small, then we can do this along closed curves such that the integral of $|k+\partial_\nu f|$ along them is small. Here, $k$ is the geodesic curvature and $f$ is the weight on $P$. We note that it would not be enough to cut along short curves, since the integral of $k$ along a small circle is close to $2\pi$.

\begin{Lem}[Cutting a surface]\label{Lem: cutting surface}
Let $\Xi_\psi := \psi^2+|\nabla\log\psi|^2$, which is a bounded function on $\Sigma$ by Lemma~\ref{Lem: reduction}~$(iv)$. There is a constant $K_1\ge1$ depending only on $n$ and $\sigma$ with the following property. Let $P$ be the surface in Proposition~\ref{Pro: surface} for $K_0 := K_1\sup_\Sigma\Xi_\psi$. Then there is an open set $\Omega \subseteq P$ with
\[
\{\eta\ge\tfrac{3}{16}\} \subseteq \Omega \subseteq \{\eta>\tfrac{1}{16}\}
\]
whose boundary $\Gamma$ in $P$ is a finite union of disjoint smooth closed curves and satisfies
\begin{equation}\label{Eq: cut estimate}
\int_\Gamma |k + \partial_\nu f|\,ds \le C\veps.
\end{equation}
Here, $\nu$ is the unit normal of $\Gamma$ pointing out of $\Omega$, and $k$ is the geodesic curvature of $\Gamma$ with respect to $\nu$.
\end{Lem}

\begin{proof}
Let $\cW := \{\frac{1}{16}<\eta<\frac{3}{16}\} \subseteq P$. On this set, we have $\beta=1$ and $\Xi=0$ by Lemma~\ref{Lem: cut map}, and $\varrho_\Sigma \ge \psi^{-2}\Xi_\psi^n$ by \eqref{Eq: rho Sigma}. Since $|\nabla\eta|\le\psi$, it follows from \ref{Item: P1}, \ref{Item: P2}, and \ref{Item: P4} that there is a constant $K\ge1$ depending only on $n$ and $\sigma$ such that
\begin{align}
|\nabla^P \eta| \le K \psi, \quad |\nabla^P \log \psi|^2 \le K\Xi_\psi \quad &\text{on } \cW, \label{Eq: cut gradient}\\
\cR_P(f) \ge \frac{1}{K} \sum_{j=1}^{n-2}\frac{1}{v_j}, \quad \varrho_P \ge \psi^{-2}\Xi_\psi^n\prod_{j=1}^{n-2}v_j \quad &\text{on } \cW \cap \cG, \label{Eq: cut good}\\
\cR_P(f) \ge K_1\Xi_\psi \quad &\text{on } \cW\setminus\cG. \label{Eq: cut bad}
\end{align}

By \ref{Item: P3}, we have $\eta>\frac{7}{16}$ on $\partial P\neq \emptyset$. If $\eta>\frac{1}{16}$ on all of $P$, then we can choose $\Omega := P$ and $\Gamma=\emptyset$. Since $P$ is connected, we may therefore assume that $\eta$ takes the values $\frac{1}{16}$ and $\frac{3}{16}$.

\emph{Step 1. A family of minimizers.} As in the proof of Lemma~\ref{Lem: slicing}, we consider a family of sets $\Omega_c$ which minimize a weighted version of $\mathcal A_{h_c}$. Here, $c$ varies in the interval $I := (-\frac{5}{32},-\frac{3}{32})$, and $h_c$ is defined on the set
\[
\cW_c := \{|\eta + c|<\tfrac{1}{32}\} \subseteq \cW.
\]
Let $\delta := \frac{1}{4(n+1)(K+1)}$ and set
\[
h_c := \psi\,\Phi(\eta+c) \quad \text{on } \cW_c, \quad \text{where } \Phi(r) := \frac{16\pi}{\delta}\tan(16\pi r) \text{ for } |r|<\tfrac{1}{32}.
\]
Then $h_c$ tends to $\pm\infty$ at $\{\eta+c = \pm\frac{1}{32}\}$, and we have
\begin{equation}\label{Eq: Phi}
\Phi' = \delta\Phi^2+\frac{(16\pi)^2}{\delta}, \quad \text{and in particular } \Phi'\ge1.
\end{equation}

Let $I_0 \subseteq I$ be the set of all $c$ for which $-c$ and $\pm\frac{1}{32}-c$ are regular values of $\eta$. By Sard's theorem, $I_0$ has full measure in $I$. For $c \in I_0$, the closure of $\cW_c$ is a compact surface with smooth boundary $\{\eta + c = \pm \frac{1}{32}\}$, which is disjoint from $\partial P$. We consider the functional
\[
\Omega \longmapsto \int_{\partial^*\Omega\cap\cW_c}e^f\,ds-\int_{\cW_c}\big( \ind_\Omega-\ind_{\{\eta+c>0\}} \big)e^fh_c\,dA
\]
on the class of all sets $\Omega \subseteq P$ of finite perimeter for which there is a $t>0$ with
\[
\{\eta + c \ge \tfrac{1}{32}-t\} \subseteq \Omega \subseteq \{\eta+c > -\tfrac{1}{32}+t\}.
\]
Here, we subtract $\ind_{\{\eta+c>0\}}$ because $h_c$ is not integrable near the boundary of $\cW_c$. Since $h_c$ tends to $\pm\infty$ there, the functional has a minimizer $\Omega_c$. It is an open set, and its boundary $\Gamma_c$ in $P$ is a finite union of disjoint smooth closed curves in $\cW_c$, see \cite[Proposition 12]{CL24}. Let $\nu$ be the unit normal of $\Gamma_c$ pointing out of $\Omega_c$. The first variation gives
\[
k+\partial_\nu f = h_c \quad \text{on } \Gamma_c.
\]

We check the assumptions of Subsection~\ref{Subsec: moving bubbles} for $N=P$, $Y_c=\Gamma_c$, and $\mathcal S_c=\emptyset$. Clearly, (B1) holds. For (B2), we note that $(c,x) \mapsto h_c(x)$ is smooth on the open set of all $(c,x) \in I\times P$ with $x \in \cW_c$, and that
\[
q_c = \partial_ch_c = \psi\,\Phi'(\eta+c) \ge \psi > 0.
\]
There is no condition on $\partial P$, since $\Gamma_c$ does not intersect it. For (B3), let $c<c'$ in $I_0$. The sets $\Omega_c\cap\Omega_{c'}$ and $\Omega_c\cup\Omega_{c'}$ belong to the classes for $c$ and $c'$, respectively. As in the proof of Lemma~\ref{Lem: slicing}, the minimality of $\Omega_c$ and $\Omega_{c'}$ gives
\[
\int_{\Omega_c\setminus\Omega_{c'}}e^f(h_{c'}-h_c)\,dA \le 0.
\]
On $\Omega_c\setminus\Omega_{c'}$, we have $-\frac{1}{32}<\eta+c<\eta+c'<\frac{1}{32}$, so that both functions are defined and $h_c<h_{c'}$. Therefore, this set has measure zero, and hence $\Omega_c \subseteq \Omega_{c'}$, since both sets are open with smooth boundary. Finally, since $h_{c_i}$ converges smoothly to $h_c$ near $\Gamma_c$, (B4) holds because $L^1$-convergence of minimizers implies smooth convergence, as in the proof of Lemma~\ref{Lem: slicing}.

By Lemma~\ref{Lem: moving bubbles}, for almost every $c \in I_0$, there is a positive function $v \in C^\infty(\Gamma_c)$ with
\begin{equation}\label{Eq: cut velocity}
L_fv = (\partial_\nu h_c)v+q_c, \quad q_c \ge \psi,
\end{equation}
and $\int_{\Gamma_c}\varrho_Pv\,ds \le V'(c)$, where $V(c) := \int_{\Omega_c}\varrho_P\,dA$. The function $V$ is nondecreasing by (B3), and its values differ by at most $\int_{\cW}\varrho_P\,dA \le C\veps$, since $\{\eta\ge\frac{3}{16}\} \subseteq \Omega_c \subseteq \{\eta>\frac{1}{16}\}$ for every $c$. Hence, we have $V' \le C\veps$ on a set of positive measure, and we can fix $c$ such that in addition
\begin{equation}\label{Eq: cut coarea}
\int_{\Gamma_c}\varrho_Pv\,ds \le C\veps.
\end{equation}
We set $\Omega := \Omega_c$ and $\Gamma := \Gamma_c$.

\emph{Step 2. An integral estimate.} Let $\gamma$ be a component of $\Gamma$ and set
\[
\mathcal I_\gamma := \int_{\gamma\cap\cG}\psi^{-1}\Xi_\psi\,ds.
\]
In this step, we show that
\begin{equation}\label{Eq: cut energy}
\int_\gamma\psi\Phi^2\,ds+\int_\gamma\psi^{-1}\Xi_\psi\,ds+\int_\gamma\frac{ds}{v}+\sum_{j=1}^{n-2}\int_{\gamma\cap\cG}\frac{ds}{\psi v_j} \le C\mathcal I_\gamma,
\end{equation}
where $\Phi$ is evaluated at $\eta+c$. In Step 3, we will then estimate $\mathcal I_\gamma$ by the integral of $\varrho_Pv$ over $\gamma$.

We apply Lemma~\ref{Lem: weighted slice} with $d=2$ to the curve $\gamma \subset P$, and we set $\varphi := f+\log v$. Since $1-a_1 = \frac{1}{n+1}$, the left hand side of \eqref{Eq: weighted ineq} is equal to $-2\varphi''-\frac{(\varphi')^2}{n+1}$, where the prime denotes the derivative with respect to arclength. By \eqref{Eq: cut velocity}, we obtain
\[
-2\varphi''-\frac{(\varphi')^2}{n+1} \ge \cR_P(f)+\frac{h_c^2}{n+1}+2\partial_\nu h_c+\frac{2\psi}{v}.
\]
We multiply this inequality by $\psi^{-1}$ and integrate over $\gamma$. To estimate the left hand side, we set $\xi := \psi^{-1/2}$. Since $\gamma$ is a closed curve, integration by parts gives
\begin{align*}
\int_\gamma\bigg( -2\varphi''-\frac{(\varphi')^2}{n+1} \bigg)\xi^2\,ds &= \int_\gamma\bigg( 4\varphi'\xi\xi'-\frac{(\varphi')^2\xi^2}{n+1} \bigg)ds\\
&\le 4(n+1)\int_\gamma(\xi')^2\,ds \le C\int_\gamma\psi^{-1}\Xi_\psi\,ds,
\end{align*}
where the last inequality follows from $(\xi')^2 = \frac{1}{4} \psi^{-1}|(\log\psi)'|^2$ and \eqref{Eq: cut gradient}. For the right hand side, we use \eqref{Eq: cut gradient}, \eqref{Eq: Phi}, and Young's inequality to obtain
\begin{align*}
2|\partial_\nu h_c| &\le 2\psi|\Phi|\,|\partial_\nu\log\psi|+2\psi\Phi'\,|\partial_\nu\eta|\\
&\le (1+2K) \delta \psi^2\Phi^2 + C\Xi_\psi \le \frac{\psi^2\Phi^2}{2(n+1)}+C\Xi_\psi.
\end{align*}
Since $h_c=\psi\Phi$, we conclude that there is a constant $C_2\ge1$ depending only on $n$ and $\sigma$ such that
\[
\int_\gamma\psi^{-1}\cR_P(f)\,ds+\frac{1}{2(n+1)}\int_\gamma\psi\Phi^2\,ds+2\int_\gamma\frac{ds}{v} \le C_2\int_\gamma\psi^{-1}\Xi_\psi\,ds.
\]
We now choose $K_1 := C_2+1$. By \eqref{Eq: cut bad}, the part of the right hand side over $\gamma\setminus\cG$ can then be absorbed in the first integral. Together with \eqref{Eq: cut good}, we obtain
\begin{equation*}
\int_{\gamma\setminus\cG}\psi^{-1}\Xi_\psi\,ds + \frac{1}{K} \sum_{j=1}^{n-2} \int_{\gamma\cap\cG} \frac{ds}{\psi v_j}
+ \frac{1}{2(n+1)}\int_\gamma\psi\Phi^2\,ds+2\int_\gamma\frac{ds}{v} \le C_2\mathcal I_\gamma.
\end{equation*}
This implies \eqref{Eq: cut energy}.

\emph{Step 3. Conclusion.} On $\gamma\cap\cG$, the second inequality in \eqref{Eq: cut good} gives
\[
\big( \psi^{-1}\Xi_\psi \big)^n \le \psi^{2-n}\varrho_P \prod_{j=1}^{n-2} \frac{1}{v_j} = \varrho_Pv \cdot\frac{1}{v} \cdot \prod_{j=1}^{n-2}\frac{1}{\psi v_j}.
\]
The right hand side is a product of $n$ factors, and the integrals of all factors except for the first one are bounded by \eqref{Eq: cut energy} (this is the reason for the exponent $2n$ in the definition \eqref{Eq: cost} of the cost). By H\"older's inequality, we obtain
\[
\mathcal I_\gamma \le \bigg( \int_\gamma\varrho_Pv\,ds \bigg)^{\frac{1}{n}}(C\mathcal I_\gamma)^{\frac{n-1}{n}}, \quad \text{and hence} \quad \mathcal I_\gamma \le C\int_\gamma\varrho_Pv\,ds.
\]
Since $k+\partial_\nu f = \psi\Phi$ on $\gamma$ and $\psi \le \psi^{-1}\Xi_\psi$, the Cauchy--Schwarz inequality and \eqref{Eq: cut energy} give
\[
\int_\gamma|k+\partial_\nu f|\,ds \le \bigg( \int_\gamma\psi\Phi^2\,ds \bigg)^{\frac{1}{2}}\bigg( \int_\gamma\psi\,ds \bigg)^{\frac{1}{2}} \le C\mathcal I_\gamma \le C \int_\gamma \varrho_Pv\,ds.
\]
Summing over all components $\gamma$ of $\Gamma$ and using \eqref{Eq: cut coarea}, we obtain \eqref{Eq: cut estimate}.
\end{proof}

\subsection{Proof of \texorpdfstring{Proposition~\ref{Pro: small cost}}{Proposition small cost}}\label{Subsec: dim >= 4}

\begin{proof}[Proof of Proposition~\ref{Pro: small cost}]
We show that the situation in Lemma~\ref{Lem: reduction} is impossible if $\veps$ is sufficiently small, depending only on $n$ and $\sigma$. As before, we assume that $\veps \le \veps_0$. Let $P$ be the surface in Proposition~\ref{Pro: surface} for the constant $K_0$ in Lemma~\ref{Lem: cutting surface}, and let $\Omega \subseteq P$ be the open set with boundary $\Gamma$ given by this lemma. To obtain a contradiction, we apply the Gauss--Bonnet theorem to a suitable component of $\Omega$.

By \ref{Item: P3}, we have $\partial P \subset \{\eta > \frac{7}{16}\} \subset \Omega$. Since $F_P$ has nonzero degree, there is a component $U$ of $\Omega$ such that the restriction of $F_P$ to $\partial P \cap U$ has nonzero degree. Let $P'$ be the closure of $U$ in $P$. Then $P'$ is a compact connected surface whose boundary consists of $\partial P \cap P'$ and some of the curves in $\Gamma$. In particular, we have $\chi(P')\le1$. By \eqref{Eq: weighted scal}, we have $\frac{1}{2} R_P \ge \frac{1}{2} \cR_P(f) + \Delta_Pf$. Therefore, the Gauss--Bonnet theorem and the divergence theorem give
\[
2 \pi \ge 2\pi \chi(P') \ge \frac{1}{2} \int_{P'} \cR_P(f)\,dA + \int_{\partial P\cap P'} (k+\partial_\nu f)\,ds + \int_{\Gamma\cap\partial P'}(k+\partial_\nu f)\,ds,
\]
where $\nu$ is the outward unit normal of $P'$. Since the restriction of $F_P$ to $\partial P \cap P'$ has nonzero degree, \ref{Item: P3} gives
\[
\int_{\partial P\cap P'}(k+\partial_\nu f)\,ds \ge \Big( 1 + \frac{\sigma_1}{4} \Big)\int_{\partial P\cap P'}|dF_P|\,ds \ge 2\pi\Big( 1+\frac{\sigma_1}{4} \Big).
\]
By \eqref{Eq: cut estimate}, the integral over $\Gamma\cap\partial P'$ is at least $-C\veps$, and we obtain
\begin{equation}\label{Eq: final GB}
\int_{P'}\cR_P(f)\,dA+\pi\sigma_1 \le C\veps.
\end{equation}

It remains to estimate the first term from below. We claim that
\begin{equation}\label{Eq: final I}
\cR_P(f) \ge -C\varrho_P \quad \text{on } P'.
\end{equation}
Since $P' \subseteq \{\eta \ge \frac{1}{16}\} \subseteq \{\eta > 0\}$, we can use \ref{Item: P2}. On $P'\setminus\cG$, the claim is clear. On $P' \cap \cG$, let $c$ and $C$ be the constants in \ref{Item: P2}. If $C  \Xi \le \frac{c\beta}{v_j}$ for some $j$, then $\cR_P(f) \ge0$. Otherwise, we have $v_j \ge \frac{c\beta}{C\Xi}$ for every $j$, and \ref{Item: P4} and \eqref{Eq: rho Sigma} give
\[
\varrho_P \ge \beta\bigg( \frac{\Xi}{\beta} \bigg)^{n-1}\prod_{j=1}^{n-2}v_j \ge \Big( \frac cC \Big)^{n-2}\Xi.
\]
Since $\cR_P(f) \ge - C \Xi$ by \ref{Item: P2}, this proves \eqref{Eq: final I}.

By \eqref{Eq: final GB}, \eqref{Eq: final I}, and \ref{Item: P4}, we have $\pi\sigma_1 \le C\veps$ with a constant $C$ depending only on $n$ and $\sigma$. Since $\sigma_1 = \frac{\sigma}{16(n-1)^2}$, this is false if $\veps$ is sufficiently small, depending only on $n$ and $\sigma$.
\end{proof}

\section{Scalar curvature lower bounds on closed integral current spaces}\label{Sec: definition}

In this section, we introduce our notion of scalar curvature bounded from below for closed integral current spaces. Throughout this section, $(X, \dd, T)$ is a closed integral current space of dimension $n \ge 3$, and we write $m = n-1$ and $\mu = \|T\|$.

\subsection{Generalized minimizers of \texorpdfstring{$\mathcal A^T_h$}{ATh}}

In this subsection, we address the first issue discussed at the beginning of Section~\ref{Sec: profile}. Recall that under the convergence of Corollary~\ref{Cor: IF compactness regions}, the perimeter is only lower semicontinuous, and therefore a limit of minimizers need not be a minimizer (see Examples~\ref{Exa: def 1 no stab} and~\ref{Exa: revisited}). On the other hand, the two inequalities in Lemma~\ref{Lem: phase inequalities} do pass to the limit if we replace the boundary mass of the limiting region by the weak limit of the boundary masses in \eqref{Eq: two phases}. This motivates the following definition.

\begin{Def}[Generalized minimizers]\label{Def: gen min}
Let $h \in \Lip(X)$. A \emph{generalized minimizer} for $\mathcal A^T_h$ is a pair $(E,\pi)$ consisting of an integral region $E$ of $T$ and a finite Borel measure $\pi$ on $X$ with $\pi \ge \|C_E\|$, where $C_E := \partial E$, such that for every nonnegative $\phi \in \Lip(X)$, we have
\begin{equation}\label{Eq: phase pair}
\begin{split}
\int_X \phi \, d\pi &\le \int_X (\lip_a \phi + h\phi) \, d\|E\|,\\
\int_X \phi \, d\pi &\le \int_{X} (\lip_a \phi - h\phi) \, d\|T-E\|.
\end{split}
\end{equation}
\end{Def}

By Corollary~\ref{Cor: existence current}, the functional $\mathcal A_h^T$ admits a minimizer $E$ for every $h \in \Lip(X)$, and it follows from Lemma~\ref{Lem: phase inequalities} that $(E,\|C_E\|)$ is a generalized minimizer for $\mathcal A_h^T$. In particular, there is at least one generalized minimizer for every $h$. In general, there may be generalized minimizers which are not of this form, see Example~\ref{Exa: revisited}. The next lemma shows that this does not happen for smooth manifolds.

\begin{Lem}\label{Lem: smooth phase pairs}
Let $(M^n, g)$ be a closed, connected, and oriented Riemannian manifold, equipped with $\dd_g$ and $[\![M]\!]$, and let $h \in C^\infty(M)$. The generalized minimizers of $\mathcal A_h = \mathcal A_h^{[\![M]\!]}$ are precisely the pairs $(E, \|C_E\|)$, where $E$ is a minimizer of $\mathcal A_h$. 
\end{Lem}

\begin{proof}
As already discussed, $(E, \|C_E\|)$ is a generalized minimizer whenever $E$ is a minimizer of $\mathcal A_h$. For the other direction, let $(E, \pi)$ be a generalized minimizer for $\mathcal A_h$. Then $E$ is a set of finite perimeter and $\|C_E\|(M) = P_g(E)$ (see Remark~\ref{Rem: smooth functional}).

Let $F \subseteq M$ be any set of finite perimeter, and approximate $\ind_F$ with functions $u_j \in C^\infty(M)$ such that $0 \le u_j \le 1$ and
\[
u_j \to \ind_F \; \; \text{in $L^1(M)$}, \quad \int_M |\nabla^M u_j| \, d\V_g \to P_g(F).
\]
Since $\lip_a u_j = |\nabla^M u_j|$, applying the first inequality in \eqref{Eq: phase pair} with $\phi = 1-u_j$ and the second one with $\phi = u_j$ gives
\begin{align*}
\int_M (1-u_j) \, d\pi &\le \int_E \big( |\nabla^M u_j| + h(1-u_j) \big) \, d\V_g,\\
\int_M u_j \, d\pi &\le \int_{M\setminus E} \big(|\nabla^M u_j| - hu_j \big) \, d\V_g.
\end{align*}
Adding these two inequalities, we obtain
\[
\pi(M) \le \int_M |\nabla^M u_j| \, d\V_g + \int_E h \, d\V_g - \int_M hu_j \, d\V_g.
\]
Letting $j \to \infty$, we obtain
\[
\pi(M) - \int_E h \, d\V_g \le P_g(F) - \int_F h \, d\V_g = \mathcal A_h(F).
\]

Since $\pi \ge \|C_E\|$, the left hand side is at least $P_g(E) - \int_E h \, d\V_g = \mathcal A_h(E)$. As $F$ was arbitrary, this shows that $E$ is a minimizer of $\mathcal A_h$. Moreover, choosing $F = E$, we obtain $\pi(M) \le P_g(E) = \|C_E\|(M)$. Together with $\pi \ge \|C_E\|$, this implies that $\pi = \|C_E\|$.

\end{proof}

In fact, the argument works for $h \in \Lip(M).$

\subsection{The definition of \texorpdfstring{$\Scal(X, \dd, T) \ge \kappa$} {Scal(X,d,T)>=k}}\label{Subsec: definition}

In this subsection, we extend the notions of Subsection~\ref{Subsec: tests} to closed integral current spaces and generalized minimizers. Let $(E, \pi)$ be a generalized minimizer for $\mathcal A_h^T$. For a function $\eta \in \Lip(X)$ with $0 \le \eta \le 1$, we set
\[
D_\eta := \spt \pi \cap \{\eta > 0\}, \quad U_\eta := \spt \pi \cap\{0 < \eta < 1\}.
\]
Let 
\[
G = (G_1, \dots, G_n) : D_\eta \to S^{n-1} \subset \R^n
\]
be a Lipschitz map. The functions $\eta G_j$, extended by zero, are Lipschitz on $\spt \pi$. Since $B_E = \spt C_E \subseteq \spt \pi$, we may define
\begin{equation}\label{Eq: current cutoff degree}
\deg_{E,\eta}(G) := \frac{1}{|S^m|}\sum_{j=1}^n (-1)^{j-1}C_E \big( \eta G_j, G_1, \dots, \widehat{G_j}, \dots, G_n \big),
\end{equation}
where we extend $G_1, \dots, G_n$ to Lipschitz functions on $X$ and $\widehat{\; \; \cdot \; \; }$ means omission. By locality, the right hand side does not depend on the choice of extensions and so $\deg_{E,\eta}(G)$ is well defined. 

\begin{Rem}\label{Rem: cutoff degree}
The restriction of the form $\sum_j(-1)^{j-1}y_j \, dy_1\wedge\dots\wedge\widehat{dy_j}\wedge\dots\wedge dy_n$ to $S^{n-1}$ is the volume form $\vol_{S^{n-1}}$. Therefore, if the restriction of $\eta$ to $\spt \pi$ is the indicator function of a clopen subset $D$ of $\spt \pi$, then \eqref{Eq: current degree} shows that $\deg_{E,\eta}(G) = \deg_{C_E,D_\eta}(G)$ is the degree in Definition~\ref{Def: current degree}. On the other hand, if $E$ is a minimizer of $\mathcal A_h$ on a smooth manifold and $\pi = \|C_E\|$, then $C_E$ is given by integration over $\Sigma_E$, and \eqref{Eq: current cutoff degree} agrees with \eqref{Eq: cutoff degree}.
\end{Rem}

\begin{Def}[Test and cost]\label{Def: metric test}
Let $(E,\pi)$ be a generalized minimizer for $\mathcal A_h^T$, where $h \in \Lip(X)$. A \emph{test} for $(E,\pi)$ is a triple $(\eta,G,\Lambda)$ consisting of
\begin{enumerate}
    \item[$(i)$] a function $\eta \in \Lip(X)$ with $0 \le \eta \le 1$,
    \item[$(ii)$] a Lipschitz map $G: D_\eta \to S^m$,
    \item[$(iii)$] a number $\Lambda>0$ such that $\tau_G \le \Lambda$ on $D_\eta$,
\end{enumerate}
such that $|\deg_{E, \eta}(G)| > \frac{1}{2}$. The \emph{cost} of the test is defined by
\begin{equation}\label{Eq: metric cost}
\cost_\pi(\eta,\Lambda) := \Lambda^{-(n+1)} \inf_\psi \int_{U_\eta}\big( \psi^{2n} + (\lip_a \log \psi)^{2n} \big) \, d\pi,
\end{equation}
where the infimum is taken over all $\psi \in \Lip(X)$ with $\psi \ge \max\{\Lambda,  \lip_a \eta\}$ on $X$.
\end{Def}

Since $\pi$ is finite and constant functions $\psi$ are allowed, the cost is always finite. On a smooth manifold, Definition~\ref{Def: metric test} agrees with Definitions~\ref{Def: test} and ~\ref{Def: cost} if $\pi = \|C_E\|.$   

We are now ready to give the main definition of the paper. Recall that $\omega_n$ is the minimal profile introduced in Definition~\ref{Def: profile}. For $h \in \Lip(X)$ and $\kappa \in \R$, we set
\begin{equation}\label{Eq: metric Q}
Q_{h, \kappa} := \kappa + \frac{n}{n-1} h^2 - 2\lip_a h.
\end{equation}
This agrees with \eqref{Eq: defect} for smooth $h$ on a Riemannian manifold. 

\begin{Def}[Scalar curvature bounded from below]\label{Def: scal}
Let $\kappa \in \R$. We say that a generalized minimizer $(E, \pi)$ for $\mathcal A_h^T$, where $h \in \Lip(X)$, satisfies the \emph{sphere comparison with bound $\kappa$} if for every test $(\eta, G, \Lambda)$ for $(E, \pi)$, we have
\begin{equation}\label{Eq: metric comparison}
\inf_{D_\eta} Q_{h, \kappa} \le \bigg( \frac{n-2}{n-1} + \omega_n \big( \cost_\pi(\eta, \Lambda) \big) \bigg)\Lambda^2.
\end{equation}
We say that a closed integral current space $(X, \dd, T)$ has \emph{scalar curvature bounded from below by $\kappa$}, and write
\[
\Scal(X, \dd, T) \ge \kappa,
\]
if for every $h \in \Lip(X)$ there exists a generalized minimizer for $\mathcal A_h^T$ which satisfies the sphere comparison with bound $\kappa.$
\end{Def}

We emphasize that the generalized minimizer may depend on $h$, but not on the test. 

\begin{Rem}\label{Rem: exact comparison}
Let $(E, \pi)$ be a generalized minimizer which satisfies the sphere comparison with bound $\kappa$. Let $D$ be a clopen subset of $\spt \pi$ and let $G: D \to S^m$ be a Lipschitz map with $\deg_{C_E, D}(G) \neq 0$. We choose $\eta \in \Lip(X)$ such that its restriction to $\spt \pi$ is the indicator function of $D$. Then $U_\eta = \emptyset $ and the cost is zero. Since $\omega_n(0) = 0$ by Theorem~\ref{Thm: smooth profile}, we conclude that
\[
\inf_D Q_{h, \kappa} \le \frac{n-2}{n-1} \sup_D \tau_G^2.
\]
\end{Rem}

\begin{Rem}\label{Rem: other profiles}
The relevant properties of the minimal profile in the next two sections are that it is nondecreasing and right-continuous, with $\omega_n(0) = 0$, and that \eqref{Eq: profile comparison} holds for closed, connected, and oriented Riemannian manifolds with $R_g \ge \kappa$. Therefore, our results remain true if we replace $\omega_n$ in Definition~\ref{Def: scal} with any nondecreasing and right-continuous $\omega \ge \omega_n$ such that $\omega(0) = 0$. Since $\omega_n$ is the smallest function with these properties by Theorem~\ref{Thm: smooth profile}, we choose it so as to have the strongest condition. 

Similarly, we note that the choice of the cost in Definition~\ref{Def: cost} is not canonical. Roughly, our proofs of Theorems~\ref{Thm: intro smooth} and~\ref{Thm: intro stability} will only use that the cost is zero if nothing is cut off, that a small cost implies a small defect on smooth manifolds with $R_g \ge \kappa$, and that the cost is upper semicontinuous in a suitable sense under volume-preserving intrinsic flat convergence, see Proposition~\ref{Pro: limit gen min}. There are other costs with these properties. For example, one can replace the exponent $2n$ in \eqref{Eq: cost} by a larger exponent, if one also changes the power of $\Lambda$ so that the cost remains invariant under scaling. Each such cost has its own minimal profile and gives a definition for which Theorem~\ref{Thm: intro smooth} and Theorem~\ref{Thm: intro stability} hold. However, it is not clear whether these definitions are equivalent. If they are not, then it is natural to require the comparison for all such costs at the same time. 

\end{Rem}

The definition behaves in the expected manner with respect to rescaling and orientation reversal. 

\begin{Pro}\label{Pro: basic properties}
Suppose that $\Scal(X, \dd, T) \ge \kappa$. Then the following hold:
\begin{enumerate}
    \item[$(i)$] $\Scal(X, \lambda\dd, T) \ge \lambda^{-2}\kappa$ for every $\lambda > 0$;
    \item[$(ii)$] $\Scal(X, \dd, -T) \ge \kappa$. 
\end{enumerate}
\end{Pro}

\begin{proof}
For $(i)$, let $h \in \Lip(X)$ and let $(E, \pi)$ be a generalized minimizer for $\mathcal A_{\lambda h}^T$ on $(X, \dd, T)$ which satisfies the sphere comparison with bound $\kappa$. If we rescale $\dd$ to $\lambda \dd$, then asymptotic Lipschitz constants are multiplied by $\lambda^{-1}$, the measures $\|E\|$ and $\|T-E\|$ are multiplied by $\lambda^n$, and $\|C_E\|$ is multiplied by $\lambda^{n-1}$. Therefore, $(E, \lambda^{n-1}\pi)$ is a generalized minimizer for $\mathcal A_h^T$ on $(X, \lambda \dd, T)$.

Let $(\eta, G, \Lambda)$ be a test for $(E, \lambda^{n-1}\pi)$. Then $(\eta, G, \lambda\Lambda)$ is a test for $(E, \pi)$ with the same cost. Indeed, replacing $\psi$ by $\lambda^{-1} \psi$ in \eqref{Eq: metric cost}, we obtain the factor $\lambda^{(n+1)-2n+(n-1)} = 1$. Multiplying \eqref{Eq: metric comparison} for $(\eta, G, \lambda\Lambda)$ by $\lambda^{-2}$, we obtain the same inequality for $(\eta, G, \Lambda)$ with $\lambda^{-2} \kappa$ in place of $\kappa$. 

For $(ii)$, let $(E, \pi)$ be a generalized minimizer for $\mathcal A_h^T$ which satisfies the sphere comparison with bound $\kappa$. Then $(-E, \pi)$ is a generalized minimizer for $\mathcal A_h^{-T}$, since \eqref{Eq: phase pair} only depends on the measures $\|E\|$ and $\|T-E\|$. Moreover, we have $\deg_{-E, \eta}(G) = -\deg_{E, \eta}(G)$, so that both pairs have the same tests with the same costs. 
\end{proof}

\section{Stability under volume-preserving intrinsic flat convergence}\label{Sec: stab}
In this section, we prove Theorem~\ref{Thm: intro stability}. We first show that a map to the sphere can be extended to a neighborhood without increasing its trace norm by much. We then show that generalized minimizers and the sphere comparison pass to limits. Together with Lemma~\ref{Lem: IF compact realization}, this gives the theorem. 

\subsection{Extensions of maps to the sphere}

In the proof of stability, we have to transfer a test on the limit space to the spaces $X_i$. For the functions $h, \eta,$ and $\psi$, we can use the following result of Di Marino, Gigli, and Pratelli \cite[Theorem 1.1]{DGP20}: Let $D$ be a subset of a metric space $Z$ and let $u \in \Lip(D)$. Then there exists a function $\tilde u \in \Lip(Z)$ such that
\begin{equation}\label{Eq: DGP extension}
\tilde u|_D = u, \quad \lip_a \tilde u = \lip_a u \; \; \text{ on $D$}.
\end{equation}
If $u$ takes values in a closed interval, then, by truncating if necessary, we may assume that $\tilde u$ also takes values in this closed interval.

For maps to the sphere, we have the following extension lemma.

\begin{Lem}\label{Lem: sphere extension}
Let $Z$ be a compact metric space, let $K \subseteq Z$ be a nonempty compact subset and let $\lambda > 0$. Let $G: K \to S^{n-1} \subset \R^n$ be a Lipschitz map with $\tau_G < \lambda$ on $K$. Then there exist a Lipschitz map $\Phi: Z \to \R^n$ with $\Phi|_K = G$ and an open neighborhood $V$ of $K$ in $Z$ such that
\[
|\Phi| = 1, \; \; \tau_\Phi < \lambda \quad \text{on $V$.}
\]
\end{Lem}

\begin{proof}
Let $z \in K$. By the definitions of $\tau_G$ and $\lip_a$, there are an open neighborhood $U$ of $z$ in $Z$ and a representation $G = v_0 + \sum_l v_l u_l$ on $U \cap K$ such that
\[
\sum_l |v_l|\Lip(u_l |_{U \cap K}) < \lambda.
\]
By McShane's extension theorem, we may extend each $u_l|_{U \cap K}$ to a function on $Z$ with the same Lipschitz constant. By compactness of $K$, we obtain open sets $U_1, \dots, U_N \subseteq Z$ covering $K$, Lipschitz maps $A_1, \dots, A_N: Z \to \R^n$, and a number $b< \lambda$ such that
\[
A_j = G \; \; \text{on $U_j  \cap K$}, \quad \tau_{A_j} \le b \; \; \text{on $Z$}.
\]

Let $\chi_1, \dots, \chi_N: Z \to [0,1]$ be Lipschitz functions with $\spt \chi_j \subseteq U_j$ and $\sum_j \chi_j = 1$ on a neighborhood of $K$, and set 
\[
A:= \sum_{j} \chi_j A_j.
\]
Then $A$ is Lipschitz and $A = G$ on $K$. 

We claim that $\tau_A \le b$ on $K$. Let $z \in K$. Then
\[
A = \sum_j \chi_j(z) A_j + \sum_j(\chi_j - \chi_j(z))(A_j - G(z))
\]
near $z$. If $z \notin \spt \chi_j$, then the $j$-th term of the second sum vanishes near $z$. Otherwise, we have $z \in U_j \cap K$ and $A_j(z) = G(z)$, so this term is a product of two Lipschitz maps which vanish at $z$. In both cases, the asymptotic Lipschitz constants of its coordinate functions vanish at $z$. By the definition of the metric trace norm, it follows that 
\[
\tau_A(z) \le \sum_j \chi_j(z) \tau_{A_j}(z) \le b,
\]
which proves the claim. 

We then obtain the desired extension by projecting onto the sphere. Set
\[
\Phi := \frac{A}{\max\{\frac{1}{2}, |A|\}}.
\]
Then $\Phi$ is Lipschitz, $\Phi = G$ on $K$ and $|\Phi| = 1 $ near $K$. Let $z \in K$ and $p := G(z)$. Near $p$, the map $y \mapsto y/|y|$ is smooth, and its differential at $p$ is the orthogonal projection $\Pi$ onto the tangent space of the sphere at $p$, identified with the hyperplane orthogonal to $p$ in $\R^n$. Therefore,
\[
\Phi = p + \Pi(A-p) + R \circ A
\]
near $z$, where $R$ is a smooth map near $p$ whose differential vanishes at $p$. In particular, the asymptotic Lipschitz constants of the coordinate functions of $R \circ A$ vanish at $z$. Since $|\Pi v| \le |v|$ for every $v \in \R^n$, we obtain
\[
\tau_\Phi(z) \le \tau_A(z) \le b < \lambda.
\]
Since $\tau_\Phi$ is upper semicontinuous, the inequality $\tau_\Phi < \lambda$ also holds in a neighborhood of $K$.
\end{proof}

\subsection{Limits of generalized minimizers} In this subsection, we prove Proposition~\ref{Pro: limit gen min}, which is the main step in the proof of Theorem~\ref{Thm: intro stability}. We will also use the same proposition in the proof of Theorem~\ref{Thm: intro smooth} to pass from smooth functions $h$ to Lipschitz functions. 

\begin{Pro}\label{Pro: limit gen min}
Let $(X_i,\dd_i,T_i)_{i\in\N}$ and $(X,\dd,T)$ be closed integral current spaces of dimension $n \ge 3$. Let $(Z,\dd_Z)$ be a compact metric space containing $X$ isometrically and let $F_i: X_i \to Z$ be $1$-Lipschitz maps such that
\[
F_{i\#}T_i \rightharpoonup T, \quad F_{i\#}\mu_i \rightharpoonup \mu.
\]
Let $H \in \Lip(Z)$ and $h := H|_X$, and suppose that $\lip_aH = \lip_ah$ on $X$. Let $h_i \in \Lip(X_i)$ be functions such that
\begin{enumerate}
    \item[$(a)$] $\sup_{X_i}|h_i-H\circ F_i| \to 0$,
    \item[$(b)$] if $x_i \in X_i$ and $F_i(x_i) \to z \in Z$ along a subsequence, then
    \[
    \limsup_{i\to\infty}\lip_ah_i(x_i) \le \lip_aH(z)
    \]
    along this subsequence.
\end{enumerate}
Let $(E_i,\pi_i)$ be a generalized minimizer for $\mathcal A_{h_i}^{T_i}$ for every $i$. Then, after passing to a subsequence, there exists a generalized minimizer $(E,\pi)$ for $\mathcal A_h^T$ such that
\[
F_{i\#}\|E_i\| \rightharpoonup \|E\|, \quad F_{i\#}C_{E_i} \rightharpoonup C_E, \quad F_{i\#}\pi_i \rightharpoonup \pi.
\]
Moreover, if $\kappa_i \to \kappa$ and $(E_i,\pi_i)$ satisfies the sphere comparison with bound $\kappa_i$ for every $i$, then $(E,\pi)$ satisfies the sphere comparison with bound $\kappa$.
\end{Pro}

\begin{Rem}
Once we have shown that the limit $(E,\pi)$ is a generalized minimizer, we prove the second part of the proposition by contradiction. Namely, we assume that there is a test for $(E,\pi)$ which fails, i.e., which violates \eqref{Eq: metric comparison}. We then extend the functions in this test to $Z$ and pull them back to $X_i$ to obtain approximating tests for $(E_i,\pi_i)$ which also fail if $i$ is sufficiently large.

The proof follows a simple heuristic: asymptotic Lipschitz constants are upper semicontinuous, and they always appear with the right sign in the relevant definitions. More precisely, they appear with a negative sign in $Q_{h,\kappa}$ and with a positive sign in the cost. Since $\omega_n$ is nondecreasing and right-continuous, this means that if we choose our approximating tests carefully, then, up to small errors, the left hand side of \eqref{Eq: metric comparison} can only increase and the right hand side can only decrease when we pass from $(E,\pi)$ to $(E_i,\pi_i)$.
\end{Rem}

\begin{proof}
We will repeatedly use the following two facts:
\begin{enumerate}
    \item Let $\nu_i$ and $\nu$ be finite Borel measures on $Z$ with $\nu_i \rightharpoonup \nu$. If $J: Z \to \R$ is bounded and upper semicontinuous, then
        \begin{equation}\label{Eq: usc limit}
            \limsup_{i \to \infty} \int_{Z} J \, d\nu_i \le \int_Z J\, d\nu.
        \end{equation}
    \item Since $F_i$ is $1$-Lipschitz, we have $\lip_a(\Psi \circ F_i) \le \lip_a(\Psi) \circ F_i$ for every $\Psi \in \Lip(Z).$
\end{enumerate}

\emph{Step 1. The limit is a generalized minimizer.} Applying \eqref{Eq: phase pair} with $\phi \equiv 1$, we obtain
\[
P_{T_i}(E_i) \le \pi_i(X_i) \le \sup_{X_i} |h_i|\mu_i(X_i),
\]
which is uniformly bounded by $(a)$ and the fact that $\mu_i(X_i) = F_{i\#}\mu_i(Z) \to \mu(Z) = \mu(X).$ This allows us to apply both Lemma~\ref{Lem: compactness integral regions} and the weak compactness of measures and thus, after passing to a subsequence, there exists an integral region $E$ of $T$ and a finite Borel measure $\pi$ on $Z$ such that 
\[
F_{i\#}\|E_i\| \rightharpoonup \|E\|, \quad F_{i\#}E_i \rightharpoonup E, \quad F_{i\#}C_{E_i} \rightharpoonup C_E, \quad F_{i\#} \pi_i \rightharpoonup \pi.
\]
Since $F_{i\#} \mu_i \rightharpoonup \mu$, we also have
\[
F_{i\#}\|T_i - E_i\| \rightharpoonup \|T-E\|.
\]
Let $\Psi \in \Lip(Z)$ be nonnegative. By \eqref{Eq: mass lsc} and \eqref{Eq: pushforward mass and spt}, we have
\[
\int_Z \Psi \, d\|C_E\| \le \liminf_{i \to \infty} \int_Z \Psi \, d\|F_{i\#} C_{E_i}\| \le \liminf_{i \to \infty} \int_{X_i}\Psi \circ F_i\, d\pi_i = \int_{Z} \Psi \, d\pi.
\]
In particular, $\pi \ge \|C_E\|$. 

Inserting $\Psi\circ F_i$ into \eqref{Eq: phase pair} for $(E_i, \pi_i)$ and using $(a)$ and \eqref{Eq: usc limit} for the bounded and upper semicontinuous functions $\lip_a\Psi \pm H\Psi$, we obtain
\begin{equation}\label{Eq: limit phase}
\begin{split}
\int_Z\Psi \, d\pi &\le \int_X(\lip_a\Psi+h\Psi) \, d\|E\|,\\
\int_Z\Psi \, d\pi &\le \int_X(\lip_a\Psi-h\Psi) \, d\|T-E\|,
\end{split}
\end{equation}
where $\lip_a\Psi$ is computed on $Z$. For $\delta>0$, the function $\Psi = (\dd_Z(\cdot,X)-\delta)^+$ vanishes in a neighborhood of $X$, and \eqref{Eq: limit phase} gives $\pi(\{\dd_Z(\cdot,X)>\delta\})=0$. Since $\delta$ is arbitrary, it follows that $\spt\pi \subseteq X$. Finally, let $\phi \in \Lip(X)$ be nonnegative and let $\Psi \in \Lip(Z)$ be a nonnegative extension of $\phi$ as in \eqref{Eq: DGP extension}. Then \eqref{Eq: limit phase} is \eqref{Eq: phase pair} for $\phi$. This shows that $(E,\pi)$ is a generalized minimizer for $\mathcal A_h^T$.

\emph{Step 2. Perturbing a failing test.} From now on, we assume that the pairs $(E_i,\pi_i)$ satisfy the sphere comparison with bound $\kappa_i$, where $\kappa_i \to \kappa$. Suppose that there is a test $(\eta, G, \Lambda)$ for $(E,\pi)$ which violates \eqref{Eq: metric comparison}. Since $\omega_n$ is right-continuous, there exist numbers $a > \cost_\pi(\eta,\Lambda)$ and $q \in \R$ such that
\begin{equation}\label{Eq: failing test}
\inf_{D_\eta}Q_{h, \kappa} > q > b\Lambda^2, \quad \text{where } b := \frac{n-2}{n-1} + \omega_n(a).
\end{equation}
Choose $\psi \in \Lip(X)$ with $\psi \ge \max\{\Lambda, \lip_a \eta\}$ and
\begin{equation}\label{Eq: failing cost}
\Lambda^{-(n+1)}\int_{U_\eta}\big( \psi^{2n}+(\lip_a\log\psi)^{2n} \big) \, d\pi < a.
\end{equation}

In the next steps, we will want to transfer this test to the spaces $X_i$ by extending $\eta$, $\psi$, and $G$ to $Z$ and composing with $F_i$ to obtain a contradiction. However, $G$ is only defined on $\{\eta > 0\}$ and the cost only involves $\{0<\eta<1\}$, and these sets can be quite sensitive to approximations of $\eta$. Therefore, after extending $\eta$ to $Z$, we will compose it with a function $\zeta_\sigma: [0,1] \to [0,1]$ which is equal to $0$ on $[0,\sigma]$ and equal to $1$ on $[1-\sigma, 1]$ for some small $\sigma > 0$. We will also replace $\Lambda$ by a slightly larger constant $\Lambda'$, since extending $G$ may increase its trace norm slightly. Accordingly, we will multiply $\psi$ by a constant $\vartheta > 1$ close to $1$, so that $\vartheta\psi \ge \max\{\Lambda', \lip_a(\zeta_\sigma\circ\eta)\}$. Before extending, we check that these changes do not affect the contradiction. Namely, if they are small enough, then $(\zeta_\sigma\circ\eta, G, \Lambda')$ is still a test for $(E,\pi)$ which violates \eqref{Eq: metric comparison}, where $G$ is understood as its restriction to $\spt \pi \cap \{\zeta_\sigma \circ \eta > 0\} = \spt \pi \cap \{\eta > \sigma\}$. 

More precisely, for $\sigma \in (0,\frac{1}{4})$ and $\delta > 0$, we set
\[
\zeta_\sigma(s) := \min \bigg\{ 1, \frac{(s - \sigma)^+}{1 - 2\sigma} \bigg\}, \quad \Lambda' := \Lambda + \delta, \quad \vartheta := \bigg(\frac{1+\delta}{1-2\sigma} \bigg) \bigg(\frac{\Lambda+\delta}{\Lambda}\bigg).
\]
Since $\psi \ge \max\{\Lambda, \lip_a\eta\}$ and $\Lip(\zeta_\sigma) = \frac{1}{1-2\sigma}$, we indeed have $\vartheta\psi \ge \max\{\Lambda', \lip_a(\zeta_\sigma\circ\eta)\}$. Moreover, $\zeta_\sigma\circ\eta \to \eta$ uniformly as $\sigma \to 0$, and therefore $\deg_{E,\zeta_\sigma\circ\eta}(G) \to \deg_{E,\eta}(G)$ by \eqref{Eq: current cutoff degree}. Hence, we can fix $\sigma$ and then $\delta$ so small that the following hold:
\begin{enumerate}
\item $|\deg_{E,\zeta_\sigma\circ\eta}(G)| > \frac{1}{2}$;
\item the inequality \eqref{Eq: failing cost} still holds with $\vartheta\psi$ in place of $\psi$;
\item $q > b(\Lambda')^2$.
\end{enumerate}
Thus, $(\zeta_\sigma \circ \eta, G, \Lambda')$ is a test for $(E,\pi)$ by (1), its cost is less than $a$ by (2), and it violates \eqref{Eq: metric comparison} by (3).

Finally, we set
\[
K_\sigma := \spt \pi \cap \{\eta \ge \sigma\}.
\]
This is a compact subset of $D_\eta$, and $\zeta_\sigma \circ \eta$ vanishes on $\spt \pi \setminus K_\sigma$. Therefore, the new test only involves $G$ on $K_\sigma$, and we will only have to extend $G$ from this compact set. We note that $K_\sigma$ is not empty by (1), since otherwise $\zeta_\sigma \circ \eta$ would vanish on $\spt \pi$.

\emph{Step 3. Extending a failing test to $Z$.} Let $\tilde \eta$ and $\tilde \psi$ be extensions of $\eta$ and $\psi$ to $Z$ as in \eqref{Eq: DGP extension}. By truncation we may assume that $0 \le \tilde \eta \le 1$ and $\tilde \psi \ge \Lambda$. Since $\tau_G \le \Lambda < \Lambda'$ on $K_\sigma$, Lemma~\ref{Lem: sphere extension} gives a Lipschitz map $\Phi: Z \to \R^n$ and an open neighborhood $V$ of $K_\sigma$ such that 
\[
\Phi = G \; \; \text{on $K_\sigma$}, \quad \quad  |\Phi| = 1 \; \text{and}\; \tau_\Phi < \Lambda' \; \; \text{on $V$}.
\]
The function
\[
Q_H := \kappa + \frac{n}{n-1} H^2 - 2\lip_a H
\]
is lower semicontinuous on $Z$ and equal to $Q_{h, \kappa}$ on $X$ by our assumption that $\lip_a H = \lip_a h$ on $X$. By \eqref{Eq: failing test}, the set $\{Q_H > q\}$ is an open neighborhood of $K_\sigma$. Therefore, we can choose $\rho>0$ such that
\begin{equation}\label{Eq: neighborhood}
\{\dd_Z(\cdot,K_\sigma)\le\rho\} \subseteq V\cap\{Q_H>q\}.
\end{equation}
Let $\chi: Z \to [0,1]$ be a Lipschitz cutoff function satisfying
\[
\chi(z) =
\begin{cases}
1, & \dd_Z(z, K_\sigma) \le\frac{\rho}{3},\\
0, & \dd_Z(z, K_\sigma) \ge \frac{2\rho}{3},
\end{cases}
\]
and set
\[
\hat \eta := \chi \cdot (\zeta_\sigma \circ  \tilde\eta), \quad A := \{\tilde \eta \ge \sigma\}\cap\big\{ \tfrac{\rho}{3} \le \dd_Z(\cdot,K_\sigma) \le \tfrac{2\rho}3 \big\}.
\]
Since $\zeta_\sigma\circ\eta$ vanishes on $\spt \pi \setminus K_\sigma$ and $\chi=1$ on $K_\sigma$, we have $\hat\eta = \zeta_\sigma \circ \eta$ on $\spt\pi$. The compact set $A$ is disjoint from $\spt\pi$, because $\spt\pi\cap\{\tilde\eta\ge\sigma\} = K_\sigma$. Moreover, every point in $Z\setminus A$ has a neighborhood on which $\hat\eta$ is equal to $0$ or to $\zeta_\sigma\circ\tilde\eta$. Consequently,
\[
\lip_a \hat \eta \le \frac{1}{1-2\sigma} \lip_a \tilde \eta \quad \text{on } Z \setminus A.
\]

Next, we construct a corresponding function $\hat\psi$. On $X$, we have 
\[\lip_a \tilde \eta = \lip_a \eta \le \psi = \tilde \psi.
\]
Since $\lip_a \tilde \eta$ is upper semicontinuous, the set 
\[
O := \{\lip_a \tilde \eta < (1+\delta) \tilde \psi\}
\]
is open and contains $X$. In particular, $A \cup (Z\setminus O)$ is a compact set which is disjoint from $\spt \pi$. Let $\theta: Z \to [0,1]$ be a Lipschitz function which is equal to $1$ on this set and equal to $0$ in a neighborhood of $\spt\pi$, and let
\[
\hat\psi := \vartheta\,\tilde\psi\,e^{t\theta}
\]
for some constant $t\ge0$. Since $\vartheta \tilde \psi \ge \Lambda'$, we have $\hat \psi\ge\Lambda'$ on $Z$. Observe now that
\[
\lip_a \hat \eta \le \frac{ 1 + \delta}{1 - 2\sigma}\tilde\psi \le \hat \psi \; \; \text{on $O \setminus A$}, \quad \quad \hat \psi \ge \Lambda'e^t \; \; \text{on $A \cup (Z \setminus O)$}.
\]
Since $\hat \eta$ is Lipschitz, it follows that if we choose $t$ sufficiently large so that $\Lambda' e^t \ge \Lip(\hat \eta)$, then
\[
\hat\psi \ge \max\{\Lambda',\lip_a\hat\eta\} \quad \text{on } Z.
\]

\emph{Step 4. Tests for $(E_i,\pi_i)$.} For each $i$, set
\[
\eta_i := \hat \eta \circ F_i, \quad \psi_i := \hat \psi \circ F_i, \quad G_i := \Phi \circ F_i|_{D_{\eta_i}},
\]
where $D_{\eta_i} = \spt\pi_i\cap\{\eta_i>0\}$. Since $\{\hat\eta>0\} \subseteq \{\dd_Z(\cdot, K_\sigma)\le\rho\}$, it follows from \eqref{Eq: neighborhood} that $G_i$ takes values in $S^{n-1}$ and that $\tau_{G_i} \le \tau_\Phi \circ F_i < \Lambda'$. Moreover, we have $\psi_i \ge \max\{\Lambda',  \lip_a\eta_i\}$ on $X_i$. We claim that, for all sufficiently large $i$, the triple $(\eta_i, G_i, \Lambda')$ is a test for $(E_i, \pi_i)$ with cost less than $a$.

We first estimate the cost. The set $\{0 < \hat \eta < 1\}$ is contained in the compact set
\[
U^* := \{\sigma \le \tilde \eta \le 1 - \sigma\} \cup A.
\]
Let $J := \hat \psi^{2n}+(\lip_a \log \hat\psi)^{2n}$. Then $\ind_{U^*} J$ is bounded and upper semicontinuous, and \eqref{Eq: usc limit} gives
\[
\limsup_{i\to\infty} \int_{U_{\eta_i}} \big( \psi_i^{2n}+(\lip_a \log \psi_i)^{2n} \big) \, d\pi_i \le \limsup_{i\to\infty}\int_{U^*}J \, dF_{i\#} \pi_i \le \int_{U^*}J \, d\pi.
\]
Since $A$ is disjoint from $\spt\pi$, we have $\spt\pi\cap U^* \subseteq U_\eta$. Since $\theta=0$ near $\spt\pi$, we also have
\[
J = (\vartheta\psi)^{2n}+(\lip_a\log(\vartheta\psi))^{2n} \quad \text{on } \spt\pi.
\]
As $\Lambda' \ge \Lambda$, it follows from (2) in Step 2 that $\cost_{\pi_i}(\eta_i, \Lambda')<a$ for all sufficiently large $i$.

Next, we consider the degree. The argument is similar to the proof of Lemma~\ref{lem:degree}. By \eqref{Eq: current cutoff degree} and the weak convergence of $F_{i\#}C_{E_i}$ to $C_E$, we have
\begin{align*}
|S^{n-1}| \deg_{E_i, \eta_i}(G_i) &= \sum_{j=1}^n (-1)^{j-1} (F_{i\#} C_{E_i})\big( \hat \eta\Phi_j, \Phi_1, \dots, \widehat{\Phi_j}, \dots, \Phi_n \big)\\
&\to \sum_{j=1}^n(-1)^{j-1}C_E\big(\hat \eta\Phi_j,\Phi_1,\dots,\widehat{\Phi_j},\dots, \Phi_n \big) = |S^{n-1}| \deg_{E, \zeta_\sigma \circ \eta}(G).
\end{align*}
In the last step, we used that $\hat\eta = \zeta_\sigma\circ\eta$ on $\spt\pi$ and that $\Phi=G$ on $K_\sigma$. By (1) in Step 2, it follows that $|\deg_{E_i,\eta_i}(G_i)|>\frac{1}{2}$ for all sufficiently large $i$, which proves the claim.

\emph{Step 5. Conclusion.} Since $\omega_n$ is nondecreasing, the sphere comparison for $(E_i,\pi_i)$ with bound $\kappa_i$ and the previous step show that, for all sufficiently large $i$, there is a point $x_i \in D_{\eta_i}$ with
\[
Q_{h_i, \kappa_i}(x_i) \le b(\Lambda')^2+\frac{1}{i}.
\]
Since $\hat\eta(F_i(x_i)) = \eta_i(x_i) > 0$, we have $\dd_Z(F_i(x_i),K_\sigma) < \frac{2\rho}{3}$ by the definition of $\chi$. After passing to a subsequence, we have $F_i(x_i) \to z$ for some $z \in Z$ with $\dd_Z(z,K_\sigma) \le \rho$. 

By $(a)$ and the continuity of $H$, we have $h_i(x_i) \to H(z)$, and by $(b)$, we have $\limsup_{i\to\infty} \lip_a h_i(x_i) \le \lip_a H(z)$. Since $\kappa_i \to \kappa$, it follows that
\begin{align*}
\liminf_{i\to\infty} Q_{h_i, \kappa_i}(x_i) &= \liminf_{i\to\infty} \bigg( \kappa_i + \frac{n}{n-1} h_i(x_i)^2 - 2 \lip_a h_i(x_i) \bigg)\\
& \ge \kappa + \frac{n}{n-1} H(z)^2 - 2\lip_a H(z) = Q_H(z).
\end{align*}
Since $\dd_Z(z, K_\sigma) \le \rho$, we have $Q_H(z) > q$ by \eqref{Eq: neighborhood}. On the other hand, the left hand side is at most $b (\Lambda')^2$ by our choice of $x_i$. Thus, we obtain $b(\Lambda')^2 > q$, which contradicts (3) in Step 2.
\end{proof}

\subsection{Proof of stability}

\begin{proof}[Proof of Theorem~\ref{Thm: intro stability}]
By Lemma~\ref{Lem: IF compact realization}, there exist a compact metric space $Z$ containing $X$ isometrically and $1$-Lipschitz maps $F_i: X_i \to Z$ with
\[
F_{i\#}T_i \rightharpoonup T, \quad \quad F_{i\#}\mu_i \rightharpoonup \mu.
\]

Let $h \in \Lip(X)$ and let $H \in \Lip(Z)$ be an extension of $h$ as in \eqref{Eq: DGP extension}. Set $h_i := H \circ F_i \in \Lip(X_i)$. Then condition $(a)$ in Proposition~\ref{Pro: limit gen min} is immediate. Since $F_i$ is $1$-Lipschitz, we have $\lip_a h_i \le (\lip_a H) \circ F_i$, and so the upper semicontinuity of $\lip_a H$ gives condition $(b)$. By the definition of $\Scal(X_i,\dd_i,T_i) \ge \kappa_i$, there exists a generalized minimizer $(E_i,\pi_i)$ for $\mathcal A_{h_i}^{T_i}$ which satisfies the sphere comparison with bound $\kappa_i$. Applying Proposition~\ref{Pro: limit gen min}, we obtain a generalized minimizer for $\mathcal A_h^T$ which satisfies the sphere comparison with bound $\kappa$. Since $h \in \Lip(X)$ is arbitrary, this proves that $\Scal(X,\dd,T) \ge \kappa$.
\end{proof}

A similar argument shows that our condition is preserved under mass-preserving, current-preserving metric contractions. 

\begin{Cor}\label{Cor: contraction}
Let $(Y,\dd_Y,S)$ and $(X,\dd,T)$ be closed integral current spaces of dimension $n \ge 3$, and let $\Phi: Y \to X$ be a $1$-Lipschitz map such that $\Phi_\# S = T$ and $\mathbf M(S) = \mathbf M(T)$. If $\Scal(Y, \dd_Y, S) \ge \kappa$, then $\Scal(X, \dd, T) \ge \kappa$.
\end{Cor}

\begin{proof}
By \eqref{Eq: pushforward mass and spt}, we have $\|T\| \le \Phi_\#\|S\|$. Since both measures have the same total mass, they are equal. Let $h \in \Lip(X)$. By assumption, there exists a generalized minimizer $(E,\pi)$ for $\mathcal A_{h \circ \Phi}^S$ which satisfies the sphere comparison with bound $\kappa$. We apply Proposition~\ref{Pro: limit gen min} with $Z = X$, $H = h$, and the constant sequences
\[
X_i = Y, \quad F_i = \Phi, \quad h_i = h \circ \Phi, \quad (E_i,\pi_i) = (E,\pi), \quad \kappa_i = \kappa.
\]
As in the proof of Theorem~\ref{Thm: intro stability}, the conditions $(a)$ and $(b)$ are satisfied. Hence, there exists a generalized minimizer for $\mathcal A_h^T$ which satisfies the sphere comparison with bound $\kappa$.
\end{proof}

\begin{Rem}
The previous corollary is not surprising for a stable notion. Indeed, Krandel and Sweeney \cite[Theorem B and 5.1]{KS24} show that given a metric space $(X, \dd)$, a closed oriented Riemannian manifold $(M,g)$ with $R_g \ge \kappa$, and a strictly distance-decreasing bilipschitz map $F: (M, \dd_g) \to (X, \dd)$, there exist closed oriented Riemannian manifolds $(M_i, g_i)$ with $R_{g_i} \ge \kappa - 1/i$ such that
\[
(M_i, \dd_{g_i}, [\![M_i]\!]) \xrightarrow{\mathcal F} (X, \dd, F_{\#}([\![M]\!])).
\]
Moreover, their proof shows that this convergence can be made to be volume-preserving if the map is mass preserving. 
\end{Rem}

\section{Smooth compatibility}

\begin{proof}[Proof of Theorem~\ref{Thm: intro smooth}]
Suppose first that $\Scal(M,  \dd_g, [\![M]\!]) \ge \kappa$. Let $h \in C^\infty(M)$. By Definition~\ref{Def: scal} and Lemma~\ref{Lem: smooth phase pairs}, there exists a minimizer $E$ of $\mathcal A_h$ such that $(E,\|C_E\|)$ satisfies the sphere comparison with bound $\kappa$ (recall that $\mathcal A_h^{[\![M]\!]} = \mathcal A_h$ for every $h \in C^\infty(M)$ by Remark~\ref{Rem: smooth functional}). In other words, \eqref{Eq: profile comparison} holds for every test for $E$. Since $\omega_n(0)=0$ by Theorem~\ref{Thm: smooth profile}, the assumption of Lemma~\ref{Lem: profile implies scal} is satisfied, and it follows that $R_g \ge \kappa$.

Conversely, suppose that $R_g \ge \kappa$. If $h \in C^\infty(M)$ and $E$ is a minimizer of $\mathcal A_h$, then the generalized minimizer $(E,\|C_E\|)$ satisfies the sphere comparison with bound $\kappa$ by Theorem~\ref{Thm: smooth profile}. For general $h  \in \Lip(M)$, we use an approximation argument. 

Let $h \in \Lip(M)$. We claim that there exist functions $h_i \in C^\infty(M)$ converging to $h$ uniformly such that
\begin{equation}\label{Eq: smooth approximation}
\limsup_{i\to\infty} |\nabla^Mh_i|(x_i) \le \lip_ah(x) \quad \text{whenever } x_i \to x \in M.
\end{equation}

Let $(U_l, \varphi_l)$ be a finite atlas of $M$ and let $(\chi_l)$ be a smooth partition of unity subordinate to this atlas. Let $\rho_\veps$ be a standard mollifier on $\R^n$ supported in the ball of radius $\veps$, and set
\[
h_{l, i} = \big( (h \circ \varphi_l^{-1}) * \rho_{1/i} \big) \circ \varphi_l, \quad h_i :=  \sum_l \chi_l h_{l,i}.
\]
If $i$ is sufficiently large, then $h_{l,i}$ is defined and smooth in a neighborhood of $\spt \chi_l$, and so $h_i \in C^\infty( M)$ and $h_i \to h $ uniformly.  Since $\sum_l\nabla^M\chi_l=0$, we have
\[
\nabla^M h_i = \sum_l \chi_l \nabla^M h_{l, i} + \sum_l(h_{l,i} - h) \nabla^M \chi_l,
\]
where the second sum converges to zero uniformly. Let $x \in M$ and $r>0$. Since $|\nabla^M h| \le \Lip(h|_{B_r(x)})$ almost everywhere in $B_r(x)$, we have
\[
|\nabla^M h_{l, i}| \le (1+o(1))\Lip(h|_{B_r(x)}) \quad \text{on } B_{r/2}(x) \cap \spt \chi_l
\]
as $i\to\infty$. Letting $i\to\infty$ and then $r\to0$, we obtain \eqref{Eq: smooth approximation}.

Let $E_i$ be a minimizer of $\mathcal A_{h_i}$. It follows from Lemma~\ref{Lem: phase inequalities} and Theorem~\ref{Thm: smooth profile} that $(E_i, \|C_{E_i}\|)$ is a generalized minimizer for $\mathcal A_{h_i}^{[\![M]\!]}$ which satisfies the sphere comparison with bound $\kappa$. We apply Proposition~\ref{Pro: limit gen min} with
\[
X_i = X = Z = M, \quad F_i = \operatorname{id}_M, \quad H = h, \quad \kappa_i = \kappa.
\]
The conditions $(a)$ and $(b)$ are satisfied by the choice of $h_i$, and so there exists a generalized minimizer for $\mathcal A^{[\![M]\!]}_h$ which satisfies the sphere comparison with bound $\kappa$. This proves that $\Scal(M,\dd_g,[\![M]\!]) \ge \kappa$.
\end{proof}

\begin{proof}[Proof of Corollary~\ref{Cor: intro smooth stability}]
By Theorem~\ref{Thm: intro smooth}, we have $\Scal(M_i,\dd_{g_i},[\![M_i]\!]) \ge \kappa_i$ for every $i$. Hence, Theorem~\ref{Thm: intro stability} gives $\Scal(M,\dd_g,[\![M]\!]) \ge \kappa$, and Theorem~\ref{Thm: intro smooth} shows that $R_g \ge \kappa$.
\end{proof}

\begin{Cor}[{cf. \cite[Theorem 1]{MY26}}]
Let $(M_i^n , g_i)$ and $(M^n, g)$ be closed, connected, and oriented Riemannian manifolds of dimension $n \ge 3$. Suppose that there are surjective maps $F_i: M_i \to M$ with Lipschitz constants $\lambda_i \to 1$ and that $\Vol_{g_i}(M_i) \to \Vol_g(M)$. If $R_{g_i} \ge \kappa_i$ and $\kappa_i \to \kappa$, then $R_g \ge \kappa$.
\end{Cor}

\begin{proof}
We may assume that $\lambda_i=1$ after multiplying $g_i$ by constants which converge to one. Since $F_i$ is surjective, the area formula and the convergence of volumes imply that every point in $M$ outside a set whose volume goes to zero as $i \to \infty$ has exactly one preimage under $F_i$. In particular, $F_i$ has degree $\pm 1$ for large $i$. After reversing the orientation of $M_i$ if necessary, we have $F_{i\#}[\![M_i]\!] = [\![M]\!]$. By \eqref{Eq: pushforward mass and spt}, it follows that $F_{i\#}\|[\![M_i]\!]\| \ge \|[\![M]\!]\|$, and the convergence of the volumes implies that $F_{i\#}\|[\![M_i]\!]\| \rightharpoonup \|[\![M]\!]\|$. Therefore, the proofs of Theorem~\ref{Thm: intro stability} and Corollary~\ref{Cor: intro smooth stability} apply with $Z = M$ and the given maps $F_i$.
\end{proof}

\begin{Exa}[Example~\ref{Exa: def 1 no stab} revisited]\label{Exa: revisited}
Let $(M,g_i)$ and $(M,\dd_\alpha,T)$ be as in Example~\ref{Exa: def 1 no stab}. Since $R_{g_i} \ge -\frac{1}{i}$ by \eqref{Eq: KX metric estimate}, it follows from Theorem~\ref{Thm: intro smooth} and Theorem~\ref{Thm: intro stability} that
\[
\Scal(M,\dd_\alpha,T) \ge 0.
\]
We now describe the generalized minimizers which arise in the limit. Let $h \in C^\infty(M)$ and let $E_i$ be a minimizer of $\mathcal A_h$ on $(M,g_i)$. After passing to a subsequence, we may assume that $\ind_{E_i} \to \ind_E$ in $L^1$. Recall that $g_i=g_0$ outside of $U_i$. By \eqref{Eq: tube vol estimate} and by comparing $E_i$ with sets of the form $ F\setminus U_i$, we see that $E$ minimizes the functional
\begin{equation}\label{Eq: flat functional}
F \longmapsto P_{g_0}(F) - \int_F h \, d\mu,
\end{equation}
and that the boundary masses of $E_i$ with respect to $g_i$ converge weakly to the perimeter measure $|D\chi_E|_{g_0}$. Hence, the limiting generalized minimizer is $(E,|D\chi_E|_{g_0})$. On $\Sigma$, the measure $|D\chi_E|_{g_0}$ is larger than $\|C_E\|$ by the factor $\alpha^{-2}$, and $E$ is in general not a minimizer of $\mathcal A_h^T$.

As an example, let $h(t) = v'(t) + \veps \sin^3(2\pi t)$ be the function in Example~\ref{Exa: def 1 no stab}, where we additionally require that $v > -1$. For sufficiently small $\veps$, the vector field
\[
\bigg( v(t) - \veps\int_t^{1/2} \sin^3(2\pi s) \, ds \bigg)\partial_t
\]
has divergence $h$. Its length is at most $1$, and it is equal to $1$ only on $\{t = \frac{1}{2}\}$, where the vector field is $\partial_t$. By the divergence theorem, the functional \eqref{Eq: flat functional} is nonnegative, and its only minimizers are $\emptyset$ and $M$. Therefore, the limiting generalized minimizer is $(\emptyset,0)$ or $(M,0)$, and there are no tests for these pairs. In contrast, for the unique minimizer $E = \{0 < t < \frac{1}{2}\}$ of $\mathcal A_h^T$, the generalized minimizer $(E,\|C_E\|)$ does not satisfy the sphere comparison with bound $\kappa$ if $H$ is sufficiently large depending on $\kappa$.
\end{Exa}

\end{document}